\pdfoutput=1
\documentclass[a4paper,UKenglish,numberwithinsect]{lipics-v2021}
\usepackage{tikz-cd}
\allowdisplaybreaks
\hideLIPIcs
\nolinenumbers
\AtBeginDocument{\hypersetup{pdfsubject={Preprint}}}

\title{Network Satisfaction for Normal Symmetric Relation Algebras: a Complexity Trichotomy}
\titlerunning{Network Satisfaction for Normal Symmetric Relation Algebras}
\author{Manuel Bodirsky}
  {Institut f\"ur Algebra, TU Dresden, Germany}
  {manuel.bodirsky@tu-dresden.de}{https://orcid.org/0000-0001-8228-3611}{}
\author{Mat\v{e}j Kone\v{c}n\'y}
  {Department of Applied Mathematics, Faculty of Mathematics and Physics, Charles University, Prague, Czech Republic}
  {matej@kam.mff.cuni.cz}{https://orcid.org/0000-0001-7391-3247}{}
\author{Paul Winkler}
  {Institut f\"ur Algebra, TU Dresden, Germany}
  {paul.winkler1@tu-dresden.de}{https://orcid.org/0009-0002-7080-4875}{}
\authorrunning{M. Bodirsky, M. Kone\v{c}n\'y, and P. Winkler}
\Copyright{Manuel Bodirsky, Mat\v{e}j Kone\v{c}n\'y, and Paul Winkler}
\funding{This work received funding from the European Research Council (ERC), grant agreement no.~101071674 (POCOCOP). The views and opinions expressed in this article are those of the authors and do not necessarily reflect those of the European Union or the European Research Council Executive Agency.}

\def\N{\mathbb{N}}
\def\fA{\mathfrak{A}}
\def\fB{\mathfrak{B}}
\def\fC{\mathfrak{C}}
\def\fD{\mathfrak{D}}
\def\bA{\mathbf{A}}

\def\bC{\mathbf{C}}
\def\bD{\mathbf{D}}
\newcommand{\Ptime}{\mathbf{P}}
\newcommand{\Logspace}{\mathbf{L}}
\newcommand{\NP}{\mathbf{NP}}
\DeclareMathOperator{\NAE}{NAE}
\DeclareMathOperator{\Aut}{Aut}
\DeclareMathOperator{\CSP}{CSP}
\DeclareMathOperator{\NSP}{NSP}
\DeclareMathOperator{\Pol}{Pol}
\DeclareMathOperator{\Cy}{Cy}
\newcommand{\id}{\mathrm{Id}}

\begin{document}
\raggedbottom
\maketitle
\begin{abstract}
We classify the computational complexity of all constraint satisfaction problems of $3$-bounded homogeneous structures $\fB$ whose basic relations are all unions of a finite partition of $B^2$ into symmetric binary relations (whose relation symbols we call \emph{colours}), one of which is equality: they are $\NP$-complete, $\Ptime$-complete, or in $\Logspace$. Path consistency solves the last two cases. In the first case, $\fB$ pp-constructs the not-all-equal structure $(\{0,1\}; \NAE)$. For countable homogeneous $\fB$, path consistency solves $\CSP(\fB)$ if and only if $\fB$ has a ternary pseudo weak near-unanimity polymorphism. Our result has the following consequence in the theory of relation algebras: the network satisfaction problem for a finite symmetric relation algebra with a normal representation is either solved by path consistency or $\NP$-complete.
\end{abstract}

\section{Introduction}
The \emph{constraint satisfaction problem} of a relational structure $\fB$ is the computational problem of deciding whether a given finite structure $\mathfrak V$ of the same signature has a homomorphism to $\fB$, and is denoted by $\CSP(\fB)$. The study of the computational complexity of this problem in dependence on the structure $\fB$ has many links with current research in universal algebra, model theory and combinatorics.

If the structure $\fB$ is finite, then $\CSP(\fB)$ is in $\NP$, and in fact in $\Ptime$ or $\NP$-complete~\cite{Zhuk}; this has been announced independently by~\cite{Bulatov} and~\cite{ZhukFVConjecture}. Both authors fundamentally rely on tools and results from universal algebra. For general $\fB$, the CSP can attain many other complexities: in fact, for every decision problem there exists a structure $\fB$ such that $\CSP(\fB)$ is polynomial-time Turing equivalent to this problem~\cite[Theorem~1]{BodirskyGrohe}.

Under certain model-theoretic assumptions on the structure $\fB$, the universal-algebraic approach can also be applied to study the complexity of $\CSP(\fB)$ if $\fB$ is infinite. One of the central open questions in this context is the complexity dichotomy for CSPs of \emph{first-order reducts of finitely bounded homogeneous structures}: it has been conjectured that every such problem in a finite relational signature is $\NP$-complete or in $\Ptime$~\cite{BPP-projective-homomorphisms,PRSSW26}. This class of structures subsumes many classes that have been studied in constraint satisfaction~\cite[Chapters~5, 7, and~12]{BookCSP}, and even contains every structure with a first-order interpretation in $(\mathbb Q;<)$~\cite[Corollary~2.18]{BodirskyBodorMarimon}.

Here, we call a structure \emph{homogeneous} if every isomorphism between finite substructures can be extended to an automorphism of the structure (such structures are also called \emph{ultrahomogeneous} in the literature, see, e.g.,~\cite[Section~2.3]{BookCSP}). \emph{Finitely bounded} means \emph{$n$-bounded for some $n \geq 2$}: a finite structure $\mathfrak V$ embeds into $\fB$ if and only if all of its substructures of size at most $n$ embed into $\fB$. Many other model-theoretic restrictions on the class of infinite-domain structures are not strong enough for complexity classification: there is for instance a non-dichotomy result for homogeneous (but not necessarily finitely bounded) digraphs~\cite{BodirskyGrohe} and for stable $\omega$-categorical structures~\cite{BBHS26}.

For first-order reducts $\fB$ of finitely bounded homogeneous structures, a more concrete conjecture has been made as to which of them have a CSP in $\Ptime$ and which of them have an $\NP$-complete CSP. It is known that if $\fB$ admits a \emph{pp-construction} of the not-all-equal structure $(\{0,1\};\NAE)$ (for a formal definition, see Section~\ref{sec:colours}), then $\CSP(\fB)$ is $\NP$-complete. Bodirsky and Pinsker conjectured that otherwise $\CSP(\fB)$ is in $\Ptime$ (see~\cite[Conjecture~1.2]{BPP-projective-homomorphisms} for the original formulation and~\cite[Conjecture~1.4]{PRSSW26} for an equivalent formulation in terms of pp-constructions).

We prove this conjecture for the normal representations of finite symmetric relation algebras (cf.~\cite[Conjecture~1.3]{Bodirsky2025RA}). They fully fall into the setting of the complexity dichotomy conjecture mentioned above.

We first explain how the CSPs studied in this paper arise in the theory of relation algebras. Readers interested only in the CSP classification may skip ahead to \hyperlink{intro:graphs}{\emph{Homogeneous $n$-graphs}}. The formal definitions and further results on relation algebras can be found in Appendix~\ref{app:relation-algebras}, which is not needed for the proofs in the main text.

\medskip
\noindent\textsf{\textbf{Network satisfaction problems.}}
A \emph{relation algebra} is a Boolean algebra equipped with a binary operation $\circ$ (composition), a unary operation $a\mapsto\breve a$ (converse) and a constant $\id$ (identity), satisfying the axioms in~\cite{Maddux2006-dp}. A \emph{representation} $\fB$ of a relation algebra $\bA$ assigns distinct binary relations on a common domain $B$ to distinct elements of $\bA$ and preserves the Boolean operations, composition, converse and identity. The \emph{atoms} of $\bA$ are the minimal non-zero elements of the underlying Boolean algebra. If $\bA$ is finite, then every element of $\bA$ is a union of atoms.

Let $\bA$ be a fixed finite relation algebra. An instance of the \emph{network satisfaction problem} for $\bA$, denoted by $\NSP(\bA)$, consists of a finite set $V$ of variables and a function $f$ assigning to each pair $(x,y)\in V^2$ an element of $\bA$. Such a pair $(V,f)$ is called a \emph{network}. The task is to decide whether there exist a representation $\fB$ of $\bA$ and a function $s\colon V\to B$ such that $(s(x),s(y))\in f(x,y)^\fB$ for all $x,y\in V$.

Already in 1994, Ladkin and Maddux~\cite{LadkinMaddux1994} studied path consistency for binary constraints over relation algebras. In his 1996 paper, Hirsch~\cite{Hirsch} asked for a classification of the finite relation algebras $\bA$ for which $\NSP(\bA)$ is in $\Ptime$. He called this the \emph{Really Big Complexity Problem}. In 1999, Hirsch~\cite{Hirsch1999} constructed a finite relation algebra whose network satisfaction problem is undecidable. Bodirsky and Kn{\"a}uer~\cite[Theorem~25]{BodirskyKnaeuerICALP2023} proved that there is no algorithm that decides for a given finite relation algebra $\bA$ whether $\NSP(\bA)$ is in $\Ptime$.

\medskip
\noindent\textsf{\textbf{Normal representations.}}
An important subclass of the finite relation algebras consists of those that have a \emph{normal representation}~\cite{Hirsch}. If $\fB$ is a normal representation of $\bA$, then every network that is satisfiable in some representation of $\bA$ is satisfiable in $\fB$. Hence, $\NSP(\bA)$ and $\CSP(\fB)$ are the same problem up to the encoding of instances~\cite[Theorem~2.9]{BodirskyKnaeJAIR}. Moreover, $\fB$ is homogeneous and $3$-bounded~\cite[Proposition~2.10]{BodirskyKnaeJAIR}, so the Bodirsky--Pinsker conjecture applies.

Let $\fB$ be a normal representation of $\bA$. If $f(x,y)$ is an atom for all $x,y\in V$, then $(V,f)$ is satisfiable in $\fB$ if and only if its restriction to every set of at most three variables is satisfiable in $\fB$. Thus, an arbitrary network $(V,f)$ is satisfiable if and only if there is a function $g$ assigning to each $(x,y)\in V^2$ an atom $g(x,y)\leq f(x,y)$ such that the restriction of $(V,g)$ to every set of at most three variables is satisfiable in $\fB$.

A relation algebra is called \emph{symmetric} if each of its elements is equal to its converse. Bodirsky and Kn{\"a}uer~\cite[Theorem~1.1]{BodirskyKnaeJAIR} proved that $\NSP(\bA)$ is in $\Ptime$ or $\NP$-complete for every finite symmetric representable relation algebra $\bA$ with a \hyperlink{intro:flexible}{flexible atom}.

One can also restrict the number of atoms without any assumptions on symmetry or representability. Cristani and Hirsch~\cite{HirschCristiani} proved that $\NSP(\bA)$ is in $\Ptime$ or $\NP$-complete for every relation algebra $\bA$ with at most three atoms. Together with Moritz Jahn and Simon Kn{\"a}uer, we recently extended this result to all relation algebras with at most four atoms~\cite[Theorem~1.4]{Bodirsky2025RA}.

In this paper we obtain a complexity trichotomy for all finite symmetric relation algebras $\bA$ with a normal representation. We show that $\NSP(\bA)$ is $\NP$-complete, $\Ptime$-complete, or in $\Logspace$, and that path consistency solves $\NSP(\bA)$ in the latter two cases.

\medskip
\noindent\textsf{\textbf{\hypertarget{intro:graphs}{Homogeneous $n$-graphs.}}}
We formulate our result in terms of $n$-graphs, i.e., structures $\fB$ whose basic relations form a finite partition of $B^2$ into symmetric binary relations, one of which is equality. We call the relation symbols corresponding to the classes of this partition the \emph{colours} of $\fB$ and all colours whose interpretation is not equality \emph{diversity colours}.\footnote{Several classes of homogeneous structures for restricted signatures have been classified in model theory, e.g., all countable homogeneous digraphs~\cite{Cherlin1998}. However, no model-theoretic classification is known for the class of homogeneous $n$-graphs. The classification is already open if these structures $\fB$ are $3$-bounded.}

Let $\fB$ be a $3$-bounded homogeneous $n$-graph expanded by all unions of its basic relations. From a model-theoretic perspective, the assumption that all unions are basic relations is mild, because an $n$-graph and its expansion by all unions of its basic relations are quantifier-free interdefinable. However, in the context of constraint satisfaction, this assumption is very strong. For every pair of variables, we can prescribe an arbitrary set of possible colours. If we introduce a variable for the colour of each pair, these constraints become arbitrary unary constraints, as in the study of \emph{conservative} finite-domain CSPs~\cite{Bulatov2003} (see also~\cite[Section~1.1]{BookCSP}).

We call a triple $(a,b,c)$ of colours \emph{allowed} if there exist $x,y,z\in B$, not necessarily distinct, such that
\begin{align*}
    (x,y)\in a^\fB,\qquad (y,z)\in b^\fB,\qquad (x,z)\in c^\fB.
\end{align*}
The \emph{colour structure} of $\fB$ is the relational structure whose domain is the set of colours of $\fB$ and whose basic relations are all unary relations on this set and the ternary relation of allowed triples.

\medskip
\noindent\textsf{\textbf{Path consistency.}}
The \emph{path-consistency procedure} has been studied extensively both for network satisfaction problems~\cite{LadkinMaddux1994,HirschJacksonKowalski2019,BodirskyKnaeuerDatalog26,Bodirsky2025RA} and for binary CSPs~\cite{Mackworth1977,MohrHenderson1986}. For more general consistency algorithms for finite-domain CSPs, see, e.g.,~\cite{Barto2016,Kozik2021}.

For each pair $(x,y)$ of variables, let $f(x,y)$ be the intersection of the sets of colours permitted by the constraints on $(x,y)$ and $(y,x)$. For every variable $x$, we also intersect $f(x,x)$ with $\{\id\}$, where $\id$ denotes equality. The procedure removes a colour $a$ from $f(x,y)$ and $f(y,x)$ if, for some variable $z$, there are no $b\in f(y,z)$ and $c\in f(x,z)$ such that $(a,b,c)$ is allowed. This is repeated until no further colour can be removed. The procedure rejects the instance if one of the sets becomes empty.

\medskip
\noindent\textsf{\textbf{The main result.}}
Does every instance of $\CSP(\fB)$ accepted by path consistency have a solution? We show that if this is not the case, then $\fB$ pp-constructs $(\{0,1\};\NAE)$. For countable $\fB$, we characterise when path consistency solves $\CSP(\fB)$ in terms of the polymorphisms of $\fB$ itself (see Section~\ref{sect:polymorphisms} for the definitions of polymorphisms and weak near-unanimity operations). A ternary polymorphism $F$ of $\fB$ is a \emph{pseudo weak near-unanimity polymorphism} if there are unary polymorphisms $e_1,e_2,e_3$ of $\fB$ such that
\begin{align}\tag{pWNU}\label{eq:point-pwnu}
    e_1(F(y,x,x))=e_2(F(x,y,x))=e_3(F(x,x,y))\qquad\text{for all }x,y\in B.
\end{align}

For the complexity classification we can weaken the homogeneity assumption on $\fB$. A structure is called \emph{$3$-homogeneous} if every isomorphism between induced substructures of size at most three extends to an automorphism of the structure.

\begin{thm}[Complexity trichotomy]\label{thm:trichotomy}
Let $\fB$ be a nonempty, $3$-bounded, $3$-homogeneous structure whose basic relations are all unions of a finite partition of $B^2$ into symmetric binary relations, one of which is equality. Then exactly one of the following holds.
\begin{enumerate}
    \item $\fB$ pp-constructs $(\{0,1\}; \NAE)$ and $\CSP(\fB)$ is $\NP$-complete.
    \item The colour structure of $\fB$ has a symmetric ternary weak near-unanimity polymorphism, and path consistency solves $\CSP(\fB)$. If there are two distinct diversity colours $r,b$ such that $(r,r,b)$ and $(r,b,b)$ are both allowed triples, then the problem is $\Ptime$-complete under first-order reductions. Otherwise it is in $\Logspace$, and is $\Logspace$-complete under first-order reductions whenever there is at least one diversity colour.
\end{enumerate}
If $\fB$ is countable and homogeneous, then~(2) holds if and only if $\fB$ has a ternary pseudo weak near-unanimity polymorphism.
\end{thm}

\begin{example}\label{ex:three-graphs}
We illustrate all three cases of Theorem~\ref{thm:trichotomy} with structures having only two diversity colours. Consider the following three graphs.
\begin{enumerate}
    \item The countable random graph, i.e., the countably infinite homogeneous graph into which every finite graph embeds~\cite[Example~3.8]{BodirskyKnaeJAIR}.
    \item The triangle-free Henson graph, i.e., the countably infinite homogeneous triangle-free graph into which every finite triangle-free graph embeds~\cite[Example~3.9]{BodirskyKnaeJAIR}.
    \item The disjoint union of a countably infinite number of countably infinite cliques.
\end{enumerate}
In each case, let $\id$, $r$ and $b$ be the relation symbols for equality, adjacency and non-adjacency of distinct vertices, respectively, and let $\fB$ be the expansion of the graph by all unions of these three relations.

\begin{table}[htbp]
    \caption{The forbidden triples in $\{r,b\}^3$ (up to permutation) and the complexity of $\CSP(\fB)$ for the three structures in Example~\ref{ex:three-graphs}.}\label{tab:three-graphs}
    \centering
    \renewcommand{\arraystretch}{1.2}
    \begin{tabular*}{\linewidth}{@{\extracolsep{\fill}}lcc@{}}
        \hline
        Graph & Forbidden triples & $\CSP(\fB)$ \\
        \hline
        Random graph & none & $\Ptime$-complete \\
        Triangle-free Henson graph & $(r,r,r)$ & $\NP$-complete \\
        Disjoint union of cliques & $(r,r,b)$ & $\Logspace$-complete \\
        \hline
    \end{tabular*}
\end{table}

For the random graph and the disjoint union of cliques in Table~\ref{tab:three-graphs}, the minimum with respect to $b<r<\id$ preserves the allowed triples. We will show that path consistency solves $\CSP(\fB)$ whenever such a minimum exists. In the random graph, $(r,r,b)$ and $(r,b,b)$ are both allowed, whereas in the disjoint union of cliques $(r,r,b)$ is forbidden. For the triangle-free Henson graph, $(r,r,r)$ is forbidden and $(r,r,b)$ is allowed. As we will see, this already implies $\NP$-hardness.
\end{example}

More generally, in case~(2) of Theorem~\ref{thm:trichotomy}, if $(a,a,a)$ is allowed for every colour $a$, then the minimum of some linear order on the colours is a polymorphism of the colour structure.

\medskip
\noindent\textsf{\textbf{Consequences for network satisfaction.}}
The normal representations of finite symmetric relation algebras on nonempty domains are precisely the expansions of $3$-bounded homogeneous $n$-graphs by all unions of their basic relations (Appendix~\ref{app:relation-algebras}). The colours correspond to the atoms of the relation algebra, and the diversity colours to its \emph{diversity atoms}, i.e., the atoms distinct from $\id$. For atoms $a,b,c$, the triple $(a,b,c)$ is allowed if and only if $c\leq a\circ b$.

Let $\bA$ be a finite symmetric relation algebra with a normal representation $\fB$ on a nonempty domain. We apply path consistency to a network $(V,f)$ over $\bA$ by identifying each $f(x,y)$ with the set of atoms $a\leq f(x,y)$. Thus path consistency solves $\NSP(\bA)$ if and only if it solves $\CSP(\fB)$ (cf.~\cite[Remark~2.22]{BodirskyKnaeuerDatalog26}). Suppose that path consistency solves $\NSP(\bA)$. By Theorem~\ref{thm:trichotomy}\,(2), $\NSP(\bA)$ is $\Ptime$-complete under first-order reductions if there are two distinct diversity atoms $a,b$ of $\bA$ such that
\begin{align*}
    a\leq b\circ b \qquad\text{and}\qquad b\leq a\circ a,
\end{align*}
and is in $\Logspace$ otherwise.

Our proof also resolves a conjecture of Bodirsky and Kn{\"a}uer~\cite[Conjecture~43]{BodirskyKnaeuerICALP2023} on the power of $k$-consistency for network satisfaction problems (see Corollary~\ref{cor:bk-consistency}).

Suppose now that $\bA$ has a \hypertarget{intro:flexible}{\emph{flexible atom}} $s$, i.e., a diversity atom $s$ such that $(s,u,v)$ is allowed for all diversity atoms $u,v$~\cite[Definition~3.1]{BodirskyKnaeJAIR}. Theorem~\ref{thm:trichotomy} refines the dichotomy of Bodirsky and Kn{\"a}uer~\cite[Theorem~9.1]{BodirskyKnaeJAIR} (see~\cite[Proposition~3.5]{BodirskyKnaeJAIR} for the existence of a normal representation). In particular, we can replace $(4,6)$-consistency by path consistency in~\cite[Corollary~5.3]{BodirskyKnaeuerDatalog26}, answering the question at the end of~\cite[Section~7]{BodirskyKnaeuerDatalog26}.

If $u\ne s$ is a diversity atom, then in particular $(s,s,u)$ and $(s,u,u)$ are both allowed, so in case~(2) of Theorem~\ref{thm:trichotomy}, $\NSP(\bA)$ is $\Ptime$-complete under first-order reductions. If $s$ is the only diversity atom, then~(2) holds by Theorem~\ref{thm:main} and $\NSP(\bA)$ is $\Logspace$-complete under first-order reductions.

We have also obtained a complexity dichotomy for the network satisfaction problem for arbitrary (i.e., not necessarily symmetric) finite relation algebras with a normal representation and have formalised the proof in Lean.\footnote{\url{https://github.com/shulda/lean_nsp}} This stronger result builds on the present work. We will give a proof in a separate paper.

\section{Preliminaries}\label{sec:colours}

\subsection{Binary relations and allowed triples}
\begin{center}
\fbox{\begin{minipage}{.96\linewidth}
    \textbf{Standing assumptions.} Throughout the main text, $\fB$ is a $3$-bounded, $3$-homogeneous structure with nonempty domain $B$. Its basic relations are all unions of the classes of a finite partition of $B^2$ into symmetric binary relations. We call the relation symbols corresponding to the classes of this partition the \emph{colours} of $\fB$ and denote their set by $A_0$. One of the colours, denoted by $\id$, is interpreted as equality; all other colours are called \emph{diversity colours}. The structure $\fA_0$ is the colour structure of $\fB$ defined in Definition~\ref{def:colour-structure} below.
\end{minipage}}
\end{center}

For $u,v\subseteq A_0$, we write $u\leq v$ if $u\subseteq v$. We set $0:=\varnothing$ and $1:=A_0$. For each $u\subseteq A_0$, we also write $u$ for the binary relation symbol with interpretation $u^\fB:=\bigcup_{a\in u}a^\fB$. We identify each colour $a$ with $\{a\}$.

For $x,y\in B$, we denote by $\lambda_{\fB}(x,y)$ or simply $\lambda(x,y)$ the unique $a\in A_0$ such that $(x,y)\in a^\fB$. Thus $u^\fB(x,y)$ holds if and only if $\lambda(x,y)\leq u$. We also write $u(x,y)$ instead of $u^\fB(x,y)$. A sequence $x_0,\ldots,x_n\in B$ is a \emph{$u$-walk} of length $n$ if $u(x_{i-1},x_i)$ for all $i\in\{1,\ldots,n\}$.

\begin{definition}\label{def:colour-structure}
For $x,y,z\in B$, we say that $x,y,z$ \emph{realise} the triple $(\lambda(x,y),\lambda(y,z),\lambda(x,z))$. The \emph{colour structure} of $\fB$ is the finite relational structure $\fA_0$ with domain $A_0$ whose basic relations are all unary relations on $A_0$ and the ternary relation $\Cy^{\fA_0}$ of all triples realised in $\fB$. A triple in $\Cy^{\fA_0}$ is called an \emph{allowed triple} of $\fB$; all other triples of colours are called \emph{forbidden}.
\end{definition}
We write $\Cy$ for $\Cy^{\fA_0}$ if the structure is clear from the context. Since $a^\fB$ is symmetric for every $a\in A_0$, the set of allowed triples is closed under all permutations. Since $\id^\fB$ is equality, $(\id,a,b)$ is allowed if and only if $a=b$. A triple of the form $(a,a,a)$ is called \emph{monochromatic}.

We view a finite complete graph with edge colours in $A_0\setminus\{\id\}$ as a structure in the signature of $\fB$ by giving all loops colour $\id$ and interpreting each $u\subseteq A_0$ as the set of all ordered pairs of vertices whose colour belongs to $u$. A finite structure in this signature is of this form if and only if all its substructures of size at most two embed into $\fB$.

\begin{obs}\label{obs:realise-over}
Let $G$ be a finite complete graph with edge colours in $A_0\setminus\{\id\}$ such that the colours on every triangle form an allowed triple. Then $G$ embeds into $\fB$. Moreover, for every $U\subseteq V(G)$ with $|U|\leq 3$, every embedding of the subgraph induced by $U$ into $\fB$ extends to an embedding of $G$ into $\fB$. In particular, for every $x\in B$ and every $a\in A_0$ there exists $y\in B$ such that $\lambda(x,y)=a$.
\end{obs}
\begin{proof}
By the preceding paragraph, the first assertion is equivalent to $3$-boundedness. Let $f$ be an embedding of $G$ into $\fB$. Let $U\subseteq V(G)$ with $|U|\leq 3$ and let $g$ be an embedding of the subgraph induced by $U$ into $\fB$. Then the map $f(u)\mapsto g(u)$ for $u\in U$ extends to an automorphism $\alpha$ of $\fB$ by $3$-homogeneity. Thus $\alpha\circ f$ extends $g$. For the last assertion, take $y=x$ if $a=\id$. Otherwise, apply the second assertion to a single edge of colour $a$, mapping one endpoint to $x$.
\end{proof}

For $u,v\subseteq A_0$, we define the \emph{product} of $u$ and $v$ by
\begin{align*}
    u\circ v:=\{c\in A_0\mid\text{there exist }a\in u,\ b\in v\text{ such that }(a,b,c)\in\Cy\}.
\end{align*}
We write $u^2:=u\circ u$. Then $(u\circ v)^\fB=u^\fB\circ v^\fB$, where $\circ$ on the right-hand side denotes composition of binary relations. Let $(x,z)\in(u\circ v)^\fB$ and let $x',y',z'\in B$ be such that $\lambda(x',y')\leq u$, $\lambda(y',z')\leq v$ and $\lambda(x',z')=\lambda(x,z)$. By $3$-homogeneity, there exists an automorphism $\alpha$ of $\fB$ such that $\alpha(x')=x$ and $\alpha(z')=z$, so $(x,\alpha(y'))\in u^\fB$ and $(\alpha(y'),z)\in v^\fB$. The converse inclusion follows from the definition of $u\circ v$. Hence $\circ$ is associative and distributes over unions, and by symmetry of $\Cy$ it is commutative. For all $a,b\in A_0$, we have $a\circ b\neq 0$ by Observation~\ref{obs:realise-over}.

\subsection{Constraint satisfaction problems and polymorphisms}\label{sect:polymorphisms}
Unless stated otherwise, we write $B$ for the domain of $\fB$, $V$ for the domain of $\mathfrak V$, $X$ for the domain of $\mathfrak X$, etc.

Let $\mathfrak X$ be an arbitrary structure with finite relational signature $\tau$. The \emph{constraint satisfaction problem} $\CSP(\mathfrak X)$ is the problem of deciding for a given finite $\tau$-structure $\mathfrak V$ whether there exists a homomorphism from $\mathfrak V$ to $\mathfrak X$, i.e., a map $h\colon V\to X$ such that $h(t)\in R^{\mathfrak X}$ for all $R\in\tau$ and all $t\in R^{\mathfrak V}$, where $h$ is applied coordinatewise. We write $R(v_1,\ldots,v_m)$ for the constraint corresponding to a tuple $(v_1,\ldots,v_m)\in R^{\mathfrak V}$. Two $\tau$-structures are called \emph{homomorphically equivalent} if there exist homomorphisms in both directions between them.

Let $k\geq 1$. An operation $f\colon X^k\to X$ \emph{preserves} a relation $R\subseteq X^m$ if for all $t_1,\ldots,t_k\in R$ we have $f(t_1,\ldots,t_k)\in R$, where $f$ is applied coordinatewise. We say that $f$ \emph{preserves} a family $\mathcal R$ of relations on $X$, or that $f$ is a \emph{polymorphism of $\mathcal R$}, if $f$ preserves every $R\in\mathcal R$. We call $f$ a \emph{$k$-ary polymorphism} of $\mathfrak X$ if it preserves every basic relation of $\mathfrak X$. We write $\Pol(\mathfrak X)$ for the set of all polymorphisms of $\mathfrak X$ and $\Pol^{(k)}(\mathfrak X)$ for the set of its $k$-ary polymorphisms.

An operation $f\colon X^k\to X$ is called \emph{conservative} if for all $x_1,\ldots,x_k\in X$ it holds that $f(x_1,\ldots,x_k)\in\{x_1,\ldots,x_k\}$. Equivalently, $f$ preserves all unary relations on $X$. In particular, every polymorphism of $\fA_0$ is conservative. For $E\subseteq X$, we write $R|_E:=R\cap E^m$ for $R\subseteq X^m$ and denote by $f|_E$ the restriction of $f$ to $E^k$. We say that $f$ \emph{restricts to a projection on $E$} if there exists an $i\in\{1,\ldots,k\}$ such that $f(x_1,\ldots,x_k)=x_i$ for all $x_1,\ldots,x_k\in E$.

A set of operations on $X$ is called a \emph{clone} if it contains all projections and is closed under composition. A clone is called \emph{Boolean} if $|X|=2$ and \emph{idempotent} if $f(x,\ldots,x)=x$ for every operation $f$ in the clone and every $x\in X$.

An operation $f\colon X^k\to X$ is called \emph{symmetric} if it is invariant under all permutations of its arguments. For $E\subseteq X$, a binary operation $f$ on $X$ is called \emph{commutative on $E$} if $f(x,y)=f(y,x)$ for all $x,y\in E$, and \emph{commutative} if this holds for $E=X$. A ternary operation $f$ on $X$ is called a \emph{weak near-unanimity} (WNU) operation if for all $x,y\in X$ we have
\begin{align*}
    f(x,x,x)=x\quad\text{and}\quad f(x,x,y)=f(x,y,x)=f(y,x,x).
\end{align*}

Let $E\subseteq X$. We say that $f\colon X^3\to X$ \emph{acts as majority on $E$} if $f(x,x,y)=f(x,y,x)=f(y,x,x)=x$ for all $x,y\in E$, and that $f$ \emph{acts as minority on $E$} if $f(x,x,y)=f(x,y,x)=f(y,x,x)=y$ for all $x,y\in E$. If $E=X$, we call $f$ a \emph{majority operation} or a \emph{minority operation}, respectively.

\subsection{Primitive positive formulas and pp-constructions}
A \emph{primitive positive} (pp) formula is an existentially quantified conjunction of atomic formulas, which may include equalities. A relation $R\subseteq X^m$ is \emph{pp-definable} in $\mathfrak X$ if there exists a pp-formula $\varphi(x_1,\ldots,x_m)$ over $\tau$ such that
\begin{align*}
    R=\{(x_1,\ldots,x_m)\in X^m\mid\mathfrak X\models\varphi(x_1,\ldots,x_m)\}.
\end{align*}
Every polymorphism of $\mathfrak X$ preserves every relation pp-definable in $\mathfrak X$~\cite[Proposition~6.1.3]{BookCSP}.

Let $d\geq 1$. A structure $\mathfrak P$ with domain $X^d$ is called a \emph{$d$-dimensional pp-power} of $\mathfrak X$ if every $k$-ary basic relation of $\mathfrak P$, viewed as a $dk$-ary relation on $X$, is pp-definable in $\mathfrak X$. We say that $\mathfrak X$ \emph{pp-constructs} $\mathfrak U$ if $\mathfrak U$ is homomorphically equivalent to a pp-power of $\mathfrak X$. By~\cite[Theorem~3.6.2]{BookCSP}, pp-constructions are transitive, i.e., if $\mathfrak X$ pp-constructs $\mathfrak U$ and $\mathfrak U$ pp-constructs $\mathfrak Z$, then $\mathfrak X$ pp-constructs $\mathfrak Z$.

Let $\varnothing\neq D\subseteq X$ and let $R\subseteq D^k$ be pp-definable in $\mathfrak X$. Then $\mathfrak X$ pp-constructs $(D;R)$, since the pp-power $(X;R)$ of $\mathfrak X$ is homomorphically equivalent to $(D;R)$.

We write
\begin{align*}
    \NAE:=\{0,1\}^3\setminus\{(0,0,0),(1,1,1)\}
\end{align*}
for the not-all-equal relation on $\{0,1\}$. The structure $(\{0,1\};\NAE)$ pp-constructs every nonempty finite structure~\cite[Theorem~3.2.2]{BookCSP}.

Let $\tau$ and $\sigma$ be finite relational signatures. A many-one reduction from a problem on finite $\tau$-structures to a problem on finite $\sigma$-structures is called a \emph{first-order reduction} if there exist a finite set $I$, integers $d_i\geq 0$ for $i\in I$, and first-order formulas $\delta_i(\bar x)$ and $\varphi_{R,i_1,\ldots,i_k}(\bar x_1,\ldots,\bar x_k)$ over $\tau\cup\{<\}$ such that for every finite $\tau$-structure $\mathfrak U$ equipped with a linear order $<$, the image $\mathfrak V$ of $(\mathfrak U;<)$ under the reduction is given by
\begin{align*}
    &V:= \{(i,\bar u)\mid i\in I,\ \bar u\in U^{d_i},\ (\mathfrak U;<)\models\delta_i(\bar u)\},\\*
    &((i_1,\bar u_1),\ldots,(i_k,\bar u_k))\in R^{\mathfrak V}
    \quad\Longleftrightarrow\quad (\mathfrak U;<)\models\varphi_{R,i_1,\ldots,i_k}(\bar u_1,\ldots,\bar u_k)
\end{align*}
for all $k$-ary $R\in\sigma$ and all $(i_1,\bar u_1),\ldots,(i_k,\bar u_k)\in V$.

\begin{prop}[{\cite[Corollary~3.5]{BartoOprsalPinsker2018}, cf.~\cite[proofs of Lemmas~13 and~21\,(1)]{AtseriasBulatovDawar2009}, \cite{GareyJohnson}}]\label{prop:pp-interpretation-implies-logspace-reducible}
Let $\mathfrak X$ and $\mathfrak U$ be structures with finite relational signatures. If $\mathfrak X$ pp-constructs $\mathfrak U$, then $\CSP(\mathfrak U)$ reduces to $\CSP(\mathfrak X)$ in logarithmic space. If, in addition, equality is a basic relation of $\mathfrak X$, then there is a first-order reduction from $\CSP(\mathfrak U)$ to $\CSP(\mathfrak X)$. In particular, if $\mathfrak X$ pp-constructs $(\{0,1\}; \NAE)$, then $\CSP(\mathfrak X)$ is $\NP$-hard.
\end{prop}
The proofs of~\cite[Lemmas~13 and~21\,(1)]{AtseriasBulatovDawar2009} also apply to infinite structures. Since equality is a basic relation of $\mathfrak X$, equalities in the pp-definitions need not be eliminated by identifying variables.

\subsection{Networks and path consistency}\label{sect:PC}
We write instances of $\CSP(\fB)$ as networks. A \emph{network} $N=(V,f)$ over $\fB$ consists of a finite set of variables $V$ and a function $f\colon V^2\to\mathcal P(A_0)$. A \emph{solution} of $N$ is a function $s\colon V\to B$ such that for all $x,y\in V$ we have $\lambda(s(x),s(y))\leq f(x,y)$. We call $N$ \emph{satisfiable} if it has a solution.

Let $\mathfrak V$ be an instance of $\CSP(\fB)$ with domain $V$. For all $x,y\in V$, let
\begin{align*}
    f(x,y):=\bigcap\{u\subseteq A_0\mid (x,y)\in u^{\mathfrak V}\},
\end{align*}
where the empty intersection is $A_0$. Then a function $s\colon V\to B$ is a homomorphism from $\mathfrak V$ to $\fB$ if and only if $s$ is a solution of $(V,f)$. Conversely, for each pair $x,y\in V$ of a network $(V,f)$ we impose the constraint $u(x,y)$ with $u=f(x,y)$.

A network $(V,f)$ is called \emph{atomic} if $f(x,y)\in A_0$ for all $x,y\in V$. A network $(V,g)$ is a \emph{refinement} of $(V,f)$ if $g(x,y)\leq f(x,y)$ for all $x,y\in V$.

\begin{definition}
A network $(V,f)$ is called \emph{path-consistent} if for all $x,y,z\in V$ we have
\begin{align*}
    f(x,x)\leq\id,\qquad f(x,y)=f(y,x),\qquad f(x,y)\leq f(x,z)\circ f(z,y).
\end{align*}
An atomic network is called \emph{consistent} if it is path-consistent.
\end{definition}

The \emph{path-consistency procedure} on a network $(V,f)$ is defined as follows.

\smallskip
\noindent\fbox{\begin{minipage}{\dimexpr\linewidth-2\fboxsep-2\fboxrule\relax}
\begin{tabular}{@{}l@{}}
$\mathsf{PC}(V,f)$:\\
\quad\textbf{for each} $x\in V$:\\
\quad\quad$f(x,x):=f(x,x)\cap\id$\\
\quad\textbf{for each} $(x,y)\in V^2$:\\
\quad\quad$f(x,y):=f(x,y)\cap f(y,x)$\\
\quad\textbf{while} the following loop changes $f$:\\
\quad\quad\textbf{for each} $(x,y,z)\in V^3$:\\
\quad\quad\quad$f(x,y):=f(x,y)\cap(f(x,z)\circ f(z,y))$\\
\quad\quad\quad$f(y,x):=f(x,y)$\\
\quad\textbf{return} $f(x,y)\neq 0$ for all $x,y\in V$
\end{tabular}
\end{minipage}}\par
\smallskip

None of these intersections changes the set of solutions. When the algorithm terminates, $(V,f)$ is path-consistent. We say that \emph{path consistency solves $\CSP(\fB)$} if every path-consistent network $(V,f)$ with $f(x,y)\neq 0$ for all $x,y\in V$ is satisfiable.

\begin{lemma}\label{lem:atomic-refinement}
A network $(V,f)$ over $\fB$ is satisfiable if and only if it has a consistent atomic refinement. In particular, $\CSP(\fB)$ is in $\NP$.
\end{lemma}
\begin{proof}
For a solution $s$ of $(V,f)$, the function $g(x,y):=\lambda(s(x),s(y))$ gives such a refinement.

Conversely, let $(V,g)$ be a consistent atomic refinement of $(V,f)$. Since $(V,g)$ is consistent and $\id\circ\id=\id$, the relation $\sim$ defined by $x\sim y$ if and only if $g(x,y)=\id$ is an equivalence relation on $V$. For all $x,y,z\in V$ with $x\sim y$, we have $g(x,z)\leq\id\circ g(y,z)=g(y,z)$, so $g(x,z)=g(y,z)$. Thus we can colour each edge $\{[x]_\sim,[y]_\sim\}$ between distinct classes by $g(x,y)$. Since $(V,g)$ is consistent, Observation~\ref{obs:realise-over} gives an embedding $h$ of this graph into $\fB$. Hence $x\mapsto h([x]_\sim)$ is a solution of $(V,f)$.

For the last assertion, we guess a colour $g(x,y)\leq f(x,y)$ for each $x,y\in V$ and check in polynomial time whether $(V,g)$ is consistent.
\end{proof}

\begin{lemma}\label{lem:min-pc}
Let $<$ be a linear order on $A_0$ such that its minimum preserves $\Cy$. Then $\id$ is the greatest element of $A_0$ with respect to $<$. Moreover, for every path-consistent network $N=(V,f)$ with $f(x,y)\neq 0$ for all $x,y\in V$, the network $(V,g)$ given by $g(x,y):=\min f(x,y)$ is a consistent atomic refinement of $(V,f)$. In particular, path consistency solves $\CSP(\fB)$.
\end{lemma}
\begin{proof}
Let $a\in A_0\setminus\{\id\}$. If $\min\{a,\id\}=\id$, then applying the minimum to the allowed triples $(a,\id,a)$ and $(\id,a,a)$ gives the forbidden triple $(\id,\id,a)$.

Clearly, $g(x,x)=\id$ and $g(x,y)=g(y,x)$ for all $x,y\in V$. Let $x,y,z\in V$. Applying path consistency to $g(x,y)\leq f(x,y)$, $g(y,z)\leq f(y,z)$ and $g(x,z)\leq f(x,z)$, respectively, we obtain colours $a_2,a_3\leq f(x,y)$, $b_1,b_3\leq f(y,z)$ and $c_1,c_2\leq f(x,z)$ such that
\begin{align*}
    (g(x,y),b_1,c_1),\quad (a_2,g(y,z),c_2),\quad (a_3,b_3,g(x,z))\in\Cy.
\end{align*}
Taking the minimum of these three triples coordinatewise gives $(g(x,y),g(y,z),g(x,z))\in\Cy$. Thus $(V,g)$ is a consistent atomic refinement of $N$.
\end{proof}

\section{A forbidden monochromatic triple}\label{sect:reduction-all-one}
Let $a$ be a diversity colour such that $(a,a,a)$ is forbidden. We will show that if $(a,b,c)$ is allowed for some distinct diversity colours $b,c$, then $\fB$ pp-constructs $(\{0,1\};\NAE)$. Otherwise, the $a$-edges form a matching and we can factor it out by identifying the endpoints of each $a$-edge.

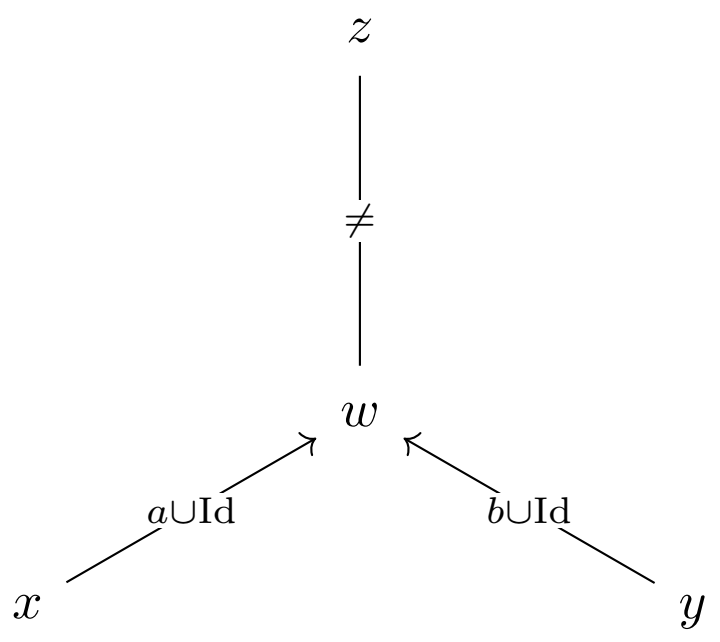
\begin{figure}
    \centering
    \pgfmathsetlengthmacro{\trianglecolsep}{2.2cm}
    \pgfmathsetlengthmacro{\trianglerowsep}{\trianglecolsep*sqrt(3)/3}
    \begin{align*}
    \begin{tikzcd}[ampersand replacement=\&, column sep={\trianglecolsep, between origins}, row sep={\trianglerowsep, between origins}]
        \& {\mathstrut z} \& \\
        \& \& \\
        \& {\mathstrut w} \& \\
        {\mathstrut x} \&\& {\mathstrut y}
        \arrow["a \cup \id"{description, fill=white, inner sep=.8pt}, from=4-1, to=3-2]
        \arrow["b \cup \id"{description, fill=white, inner sep=.8pt}, from=4-3, to=3-2]
        \arrow["\ne"{description, fill=white, inner sep=.8pt}, no head, from=1-2, to=3-2]
    \end{tikzcd}
    \end{align*}
\caption{The relation $T$ defined by~\eqref{eq:two-point-T} (cf.~\cite[Figures~12 and~14]{Bodirsky2025RA}).}
\label{fig:gadget_T-in_h1}
\end{figure}
\begin{lemma}\label{lem:two-point-nae}
Let $s$ be a diversity colour and let $a,b$ be distinct diversity colours such that $(s,a,b)$ is allowed. Suppose there is a pp-formula $\delta(o,d,x)$ over the signature of $\fB$ such that for every $(o,d)\in s^{\fB}$ and every $x\in B$ we have
\begin{align*}
    \fB\models \delta(o,d,x)\quad\Longleftrightarrow\quad
    x=o \text{\quad or\quad} x=d.
\end{align*}
Then $\fB$ pp-constructs $(\{0,1\}; \NAE)$.
\end{lemma}
\begin{proof}
On $B$ define the ternary relation $T$ by
\begin{align}\label{eq:two-point-T}
    T(x,y,z)\quad:\Longleftrightarrow\quad
    \exists w\ \bigl((a\cup\id)(x,w)\land
                    (b\cup\id)(y,w)\land
                    z\neq w\bigr)
\end{align}
(see Figure~\ref{fig:gadget_T-in_h1}). Since disequality is $(1\setminus\id)^\fB$, this is a pp-formula in the signature of $\fB$.

Fix $(o,d)\in s^{\fB}$ and take $x,y,z\in\{o,d\}$. We show that the restriction of $T$ to these two points is the not-all-equal relation, i.e.,
\begin{align*}
    T \cap \{o,d\}^3 = \{o,d\}^3\setminus \{(o,o,o), (d,d,d)\}.
\end{align*}
If $x=y$, disjointness of $a^\fB$ and $b^\fB$ forces $w=x$, so $T(x,x,z)$ holds exactly when $z\neq x$. If $x\neq y$, then $(x,y)$ is either $(o,d)$ or $(d,o)$, so $s(x,y)$ by symmetry. Since $(s,a,b)$ is allowed, Observation~\ref{obs:realise-over} gives a point $w\in B$ such that $a(x,w)$ and $b(y,w)$. Moreover, $w$ is distinct from both $x$ and $y$, and hence also from $z\in\{x,y\}$. This proves the claimed restriction.

We construct a $2$-dimensional pp-power of $\fB$ that is a disjoint union of copies of $(\{0,1\}; \NAE)$ and isolated points. Define a ternary relation on $B^2$ by
\begin{align*}
    \widehat T\bigl((o,d),(x_1,x_2),(y_1,y_2)\bigr)
    \quad:\Longleftrightarrow\quad
         &s(o,d)\land s(x_1,x_2)\land s(y_1,y_2)\\
         &{}\land \delta(o,d,x_1)\land \delta(o,d,x_2)
            \land \delta(o,d,y_1)\land \delta(o,d,y_2)\\
         &{}\land T(o, x_1, y_1).
\end{align*}
Hence
\begin{align*}
    \widehat T
    =\bigcup_{\substack{o,d \in B \\ s(o,d)}}
    \left(\{(o,d), (d,o)\}^3 \setminus
    \bigl\{\bigl((o,d),(o,d),(o,d)\bigr),
           \bigl((d,o),(d,o),(d,o)\bigr)\bigr\}\right).
\end{align*}
Since $s^\fB$ is nonempty, at least one pair $\{o,d\}$ with $s(o,d)$ exists. We get a homomorphism from $(\{0,1\}; \NAE)$ to $(B^2;\widehat T)$ by fixing one such pair $(o,d)$ and mapping $0$ to $(o,d)$ and $1$ to $(d,o)$; a homomorphism in the reverse direction can be obtained by mapping $\{(o,d), (d,o)\}$ bijectively to $\{0,1\}$ for every pair $\{o,d\}$ with $s(o,d)$, and the remaining pairs to $0$.
\end{proof}

The following proposition generalises~\cite[Proposition~5.20]{Bodirsky2025RA}.

\begin{prop}\label{prop:h1}
Suppose that $(a,a,a)$ is forbidden and $(a,u,v)$ is allowed for colours $a,u,v\neq\id$ with $u\neq v$. Then $\fB$ pp-constructs $(\{0,1\}; \NAE)$ and $\CSP(\fB)$ is $\NP$-complete. If the $a$-edges form a matching, the pp-power can be taken to be one-dimensional.
\end{prop}
\begin{proof}
Fix a pair $(o,d)\in B^2$ such that $a(o,d)$. The formula
\begin{align*}
    \delta(o,d,x) := (\id\cup a)(o,x)\land(\id\cup a)(d,x)
\end{align*}
defines $\{o,d\}$, since $(a,a,a)$ is forbidden. Moreover, $a\leq u\circ v$ by assumption. The first claim now follows from Lemma~\ref{lem:two-point-nae} with $s=a$ and the two colours $u,v$. Proposition~\ref{prop:pp-interpretation-implies-logspace-reducible} gives $\NP$-hardness, and Lemma~\ref{lem:atomic-refinement} gives membership in $\NP$.

If the $a$-edges form a matching, $e := (\id\cup a)^\fB$ is an equivalence relation with two-element classes, since every point has an $a$-neighbour by Observation~\ref{obs:realise-over}. Let $T$ be the relation given by~\eqref{eq:two-point-T} with $u,v$ in place of $a,b$, respectively. Then the structure with domain $B$ and ternary relation defined by
\begin{align*}
    e(x,y)\land e(x,z)\land T(x,y,z)
\end{align*}
is the disjoint union of copies of $(\{0,1\}; \NAE)$ on the classes of $e$.
\end{proof}

\begin{lemma}[Factoring out a matching]\label{lem:matching-lift}
Let $\id,a,b_1,\ldots,b_k$ be an injective enumeration of $A_0$. Assume that $k\geq 0$, that $(a,a,a)$ is forbidden and that for every allowed triple $(a,b,c)$ with $b,c\neq\id$ we have $b=c$.
\begin{enumerate}
    \item[(i)] Up to permutation, the allowed triples containing $a$ are $(\id,a,a)$ and $(a,b,b)$ for $b\in\{b_1,\ldots,b_k\}$. The relation $e := (\id\cup a)^{\fB}$ is an equivalence relation with two-element classes, and all edges between any two distinct classes have the same colour. Let $\fC := \fB/e$ be the \emph{quotient}
    of $\fB$ by $e$, i.e., the structure with domain $C:=\{[x]_e\mid x\in B\}$, colour set $C_0 := A_0\setminus\{a\}$ and basic relations
    \begin{align*}
        u^\fC &:= \{([x]_e,[y]_e)\mid (x,y)\in u^{\fB}\}
    \end{align*}
    for all $u\subseteq C_0$. Then $\fC$ is $3$-bounded and $3$-homogeneous, and $\fB$ pp-constructs $\fC$. A triple in $C_0^3$ is allowed in $\fC$ if and only if it is allowed in $\fB$.
    \item[(ii)] If the minimum of a linear order on $C_0$ preserves the allowed triples of $\fC$, then path consistency solves $\CSP(\fB)$ and $\fA_0$ has a symmetric ternary WNU polymorphism $w$ such that $w(b,b,c)=w(c,c,b)$ for all distinct diversity colours $b,c$.
\end{enumerate}
\end{lemma}
\begin{proof}
\smallskip
\noindent\emph{The quotient.} It follows directly from the assumptions that every allowed triple containing $a$ is, up to permutation, either $(\id,a,a)$ or $(a,b,b)$ for some $b \in \{b_1, \ldots, b_k\}$. For every $x \in B$, there is some $x' \in B$ such that $a(x,x')$ by Observation~\ref{obs:realise-over}. For every $z\in B\setminus\{x,x'\}$, the triple $(a,\lambda(x',z),\lambda(x,z))$ is allowed, so $\lambda(x',z)=\lambda(x,z)\neq a$ by the two assumptions. Thus $x'$ is the unique $a$-neighbour of $x$. For each $b\in\{b_1,\ldots,b_k\}$, Observation~\ref{obs:realise-over} gives a point $z\in B$ with $\lambda(x,z)=b$. Then $z\notin\{x,x'\}$ and $\lambda(x',z)=b$, so $(a,b,b)$ is allowed.

Hence, $e$ is an equivalence relation with $[x]_e=\{x,x'\}$ for all $x\in B$. If $\{x,x'\}$ and $\{y,y'\}$ are distinct classes, then $y,y'\notin\{x,x'\}$ and $x,x'\notin\{y,y'\}$, so $\lambda(x,y)=\lambda(x',y)=\lambda(x',y')=\lambda(x,y')$; thus, all edges between any two distinct classes have the same colour.

Let $\pi\colon A_0\to C_0$ be defined by $\pi(a) = \id$ and $\pi(x) = x$ for all $x \in C_0$. For all $x,y\in B$, the definition of $\fC$ gives
\begin{align}\label{eq:matching-class-colour}
    \lambda_{\fC}([x]_e,[y]_e) &= \pi(\lambda(x,y)).
\end{align}

For each $E\in C$, choose a representative $x_E\in E$. For all $E,F\in C$ we have $\lambda(x_E,x_F)=\lambda_{\fC}(E,F)$. Thus, if $E,F,G\in C$ realise a triple in $\fC$, the points $x_E,x_F,x_G$ realise the same triple in $\fB$. Conversely, if $x,y,z\in B$ realise $(p,q,r)$ in $\fB$, then $[x]_e,[y]_e,[z]_e$ realise $(\pi(p),\pi(q),\pi(r))$ in $\fC$ by~\eqref{eq:matching-class-colour}; since $(\pi(p),\pi(q),\pi(r)) = (p,q,r)$ for all $p,q,r\in C_0$, this shows that a triple in $C_0^3$ is allowed in $\fC$ if and only if it is allowed in $\fB$.

Let $H$ be a finite complete graph with edge colours in $\{b_1,\ldots,b_k\}$ such that the colours on every triangle form an allowed triple in $\fC$. These triples are allowed in $\fB$, so Observation~\ref{obs:realise-over} gives an embedding $h\colon H\to\fB$. For distinct vertices $u,v$ of $H$, we have $\lambda(h(u),h(v)) \in \{b_1, \ldots, b_k\}$, so $[h(u)]_e\neq[h(v)]_e$. By~\eqref{eq:matching-class-colour}, the map $u\mapsto[h(u)]_e$ preserves every edge colour and hence embeds $H$ in $\fC$; thus, $\fC$ is $3$-bounded.

Let $h$ be a partial isomorphism of $\fC$ with domain $\{E_1,\ldots,E_m\}$, where $m\leq 3$. Since $\lambda(x_E,x_F)=\lambda_{\fC}(E,F)$ for all $E,F\in C$, the map $x_{E_i}\mapsto x_{h(E_i)}$ is a partial isomorphism of $\fB$. By $3$-homogeneity it extends to an automorphism $\alpha$ of $\fB$. Since $\alpha$ preserves $e$, the map $[x]_e\mapsto[\alpha(x)]_e$ is an automorphism of $\fC$ extending $h$; thus, $\fC$ is $3$-homogeneous.

For each $u\subseteq C_0$, take $u^{\fB}$ as the corresponding relation of the one-dimensional pp-power on $B$. By the definition of $u^\fC$, the map $x\mapsto[x]_e$ is a homomorphism from this pp-power to $\fC$. The map $E\mapsto x_E$ is a homomorphism in the other direction, since $\lambda(x_E,x_F)=\lambda_{\fC}(E,F)$ for all $E,F\in C$.

\smallskip
\noindent\emph{Path consistency.} For~(ii), fix a linear order on $C_0$ whose minimum preserves the allowed triples of $\fC$. Let $N=(V,f)$ be a path-consistent network with $f(x,y)\neq 0$ for all $x,y\in V$. We can assume without loss of generality that $f(x,y) = \id$ implies $x = y$ (otherwise, the binary relation $\sim$ on $V$ defined by $x\sim y$ if and only if $f(x,y)=\id$ is an equivalence relation on $V$ since $(V,f)$ is path-consistent, and the network $(V/{\sim},\bar f)$ given by $\bar f([x]_\sim,[y]_\sim):=f(x,y)$ is well-defined and has a consistent atomic refinement if and only if $(V,f)$ has one).

Let $f'(x,y):=\pi(f(x,y))$ for all $x,y\in V$, i.e., we replace $a$ by $\id$ in each $f(x,y)$ containing $a$. We claim that $(V,f')$ is path-consistent over $\fC$. Obviously, $f'(x,y)=f'(y,x)$ and $f'(x,x) = \id$ for all $x,y \in V$. Let $x,y,z\in V$, let $d'\leq f'(x,y)$ be a colour and let $d\leq f(x,y)$ be a colour with $\pi(d)=d'$. Since $N$ is path-consistent, there exist colours $p\leq f(x,z)$ and $q\leq f(z,y)$ such that $(d,p,q)$ is allowed in $\fB$. By~\eqref{eq:matching-class-colour}, $(\pi(d),\pi(p),\pi(q))$ is allowed in $\fC$. Since $\pi(d)=d'$, $\pi(p)\leq f'(x,z)$ and $\pi(q)\leq f'(z,y)$, this proves the claim.

By Lemma~\ref{lem:min-pc}, $g'(x,y):=\min f'(x,y)$ is a consistent atomic refinement of $f'$ over $\fC$. The pairs $(x,y)$ with $f(x,y) = a$ form a matching, since $f(x,y)=f(y,z)=a$ implies $f(x,z)\leq a^2=\id$ and hence $x=z$. For each unordered pair $\{x,y\}$ with $f(x,y) = a$, choose either $x$ or $y$. Set $\varepsilon(x):=1$ if $x$ is a chosen vertex and $\varepsilon(x):=0$ otherwise. Define
\begin{align*}
    g(x,y) &:=
    \begin{cases}
        a & \text{if } f(x,y) \leq \id\cup a \text{ and } \varepsilon(x)\neq\varepsilon(y),\\
        g'(x,y) & \text{otherwise}.
    \end{cases}
\end{align*}
We claim that $g$ is a consistent atomic refinement of $f$. For this, we first show that it is indeed a refinement; this is trivial in the first case. If $f(x,y)\not\leq\id\cup a$, then $b_i \leq f'(x,y)$ for some $i \in \{1,\ldots, k\}$. Since $\id$ is the greatest element of $C_0$ by Lemma~\ref{lem:min-pc}, $g'(x,y)=\min f'(x,y) \neq \id$, so $g'(x,y)$ is one of the colours $b_j$ in $f'(x,y)$, and $b_j$ also belongs to $f(x,y)$ by the definition of $f'$.

Since the pairs $(x,y)$ with $f(x,y) = a$ form a matching, $f(x,y)=a$ implies $\varepsilon(x)\neq\varepsilon(y)$. Hence, for $x \neq y$, if $f(x,y) \leq \id \cup a $ and $\varepsilon(x) = \varepsilon(y)$, then $f(x,y) = \id \cup a$. It follows that $f'(x,y) = \id$ and thus $g'(x,y) = \id \leq f(x,y)$ as well in this case, which concludes the proof that $g$ refines $f$.

It remains to show that $(V,g)$ is consistent. Since $g$ is symmetric and $g(x,x)=\id$ for every $x\in V$, it suffices to show that $g(x,z) \leq g(x,y) \circ g(y,z)$ for all $x,y,z \in V$. This holds if $g$ and $g'$ coincide on $(x,y)$, $(y,z)$, $(x,z)$, since $g'$ is a consistent atomic refinement of $f'$ and every triple in $C_0^3$ allowed in $\fC$ is also allowed in $\fB$ by~(i). Otherwise, by symmetry, we can assume without loss of generality that $g(x,y)=a$.

Then $g'(x,y)=\id$ and $\varepsilon(x)\neq\varepsilon(y)$. By consistency of $g'$, the triple $(\id,g'(y,z),g'(x,z))$ is allowed in $\fC$, so $g'(x,z)=g'(y,z)$. If $g'(x,z)=g'(y,z)=b_i$ for some $i$, then $g(x,z)=g(y,z)=b_i$, and $(g(x,y), g(y,z), g(x,z)) = (a,b_i,b_i)$ is allowed by~(i).

Otherwise $g'(x,z)=g'(y,z)=\id$. Since $\id$ is the greatest element of $C_0$, this implies $f'(x,z) = f'(y,z) = \id$ and thus $f(x,z),f(y,z)\leq\id\cup a$. Now $\varepsilon(z)$ is equal to exactly one of $\varepsilon(x)$ and $\varepsilon(y)$, so one of $g(x,z),g(y,z)$ is $\id$ and the other is $a$ by the definition of $g$. Thus, $(g(x,y), g(y,z), g(x,z))$ is a permutation of $(\id,a,a)$, which is also allowed. This proves that $g$ is a consistent atomic refinement of $f$.

\smallskip
\noindent\emph{The ternary polymorphism.} If we identify $\id$ with $0$ and $a$ with $1$, then a triple $(x,y,z) \in \{\id,a\}^3$ is allowed if and only if $x+y+z = 0 \pmod 2$. With this convention, define
\begin{align*}
    w(x,y,z) &:=
    \begin{cases}
        x+y+z\pmod 2 & \text{if }x,y,z\in\{\id,a\},\\
        \min\{\pi(x),\pi(y),\pi(z)\} & \text{otherwise}.
    \end{cases}
\end{align*}
It remains to show that $w$ is conservative, symmetric, and preserves the set of allowed triples. Clearly, $w$ is symmetric. We first claim that
\begin{align}\label{eq:property_of_w}
    \pi(w(x,y,z)) = \min \{\pi(x), \pi(y), \pi(z)\}
\end{align}
for all $x,y,z$. This follows immediately in the second case of the definition of $w$ since $\pi$ is idempotent. If, however, $x,y,z \in \{\id, a\}$, then $\pi(x) = \pi(y) = \pi(z) = \id$ and thus $\min \{\pi(x), \pi(y), \pi(z)\} = \id$; moreover, $w(x,y,z) \in \{\id, a\}$ since we are in the first clause of the definition of $w$, so also $\pi(w(x,y,z)) = \id$, which proves the claim.

If $x,y,z \in \{\id, a\}$, then $w(x,y,z) \in \{\id, a\}$ by the definition of $w$, and $w$ is the ternary sum modulo $2$ on $\{\id, a\}$, which is conservative. Otherwise, at least one of $\pi(x)$, $\pi(y)$, $\pi(z)$ is in $\{b_1, \ldots, b_k\}$, and thus $\min\{\pi(x),\pi(y),\pi(z)\}$ is one of $\{x,y,z\}$ since $\id$ is the largest element of $C_0$ by Lemma~\ref{lem:min-pc}. Thus, $w$ is conservative.

Let $\fC_0$ be the colour structure of $\fC$. Let $\overline{x}, \overline{y}, \overline{z} \in \Cy^{\fA_0}$; we have to show that $w(\overline{x}, \overline{y}, \overline{z}) \in \Cy^{\fA_0}$. Note that if $\overline{x} = (x_1,x_2,x_3)$ is allowed in $\fB$, then also $(\pi(x_1), \pi(x_2), \pi(x_3))$ is allowed in $\fC$ by~\eqref{eq:matching-class-colour}; hence,
\begin{align*}
    (\pi(x_1), \pi(x_2), \pi(x_3)), (\pi(y_1), \pi(y_2), \pi(y_3)), (\pi(z_1), \pi(z_2), \pi(z_3)) \in \Cy^{\fC_0}.
\end{align*}
By~\eqref{eq:property_of_w}, applying $\min$ coordinatewise to these three triples gives
\begin{align*}
    \xi := (\pi(w(x_1, y_1, z_1)), \pi(w(x_2, y_2, z_2)), \pi(w(x_3, y_3, z_3))) \in \Cy^{\fC_0}.
\end{align*}

We distinguish three cases. If $\xi \in \{b_1, \ldots, b_k\}^3$, then $\xi = w(\overline{x}, \overline{y}, \overline{z})$ since $\pi(a)=\pi(\id)=\id$ and $\pi$ is the identity on $\{b_1, \ldots, b_k\}$; this proves the claim in this case since $\xi \in \Cy^{\fC_0} \subseteq\Cy^{\fA_0}$.

If $\xi = (\id, \id, \id)$, then $w(\overline{x}, \overline{y}, \overline{z}) \in \{\id, a\}^3$ by the definition of $\pi$, so $\overline{x}, \overline{y}, \overline{z} \in \{\id, a\}^3$ by the definition of $w$ and the maximality of $\id$, and hence $w(\overline{x}, \overline{y}, \overline{z}) \in \Cy^{\fA_0}$ since $w$ preserves the allowed triples in $\{\id, a\}^3$.

Finally, if $\xi = (\id, b, b)$ up to permutation for some $b \in \{b_1, \ldots, b_k\}$, then $w(\overline{x}, \overline{y}, \overline{z})$ is a permutation of either $(a, b, b)$ or $(\id, b, b)$, which are both allowed, which proves that $w$ preserves the set of allowed triples.

Thus, $w$ is a symmetric ternary WNU polymorphism of $\fA_0$. For distinct diversity colours $b,c$, at least one of them lies outside $\{\id,a\}$, so $w(b,b,c)=\min\{\pi(b),\pi(c)\}=w(c,c,b)$.
\end{proof}

\section{The pair digraph}\label{sect:pair-digraph}
Let $X$ be a finite set and $\mathcal R$ be a family of symmetric binary relations on $X$. We will characterise the pairs of distinct elements $a,b\in X$ for which there exists a conservative binary polymorphism $f$ of $\mathcal R$ with $f(a,b)=f(b,a)$.

The vertices of the \emph{pair digraph} $\mathcal D(\mathcal R)$ of $\mathcal R$ (cf. Hell and Rafiey~\cite[Section~3]{HellRafieySODA}) are the elements $(a,b)$ of $X^2$ with $a\neq b$, and there is an edge $(a,b) \to (c,d)$ if there is some $R \in \mathcal R$ such that
\begin{align*}
    R(a,c),\quad R(b,d),\quad\text{and}\quad\neg R(a,d).
\end{align*}
In this case, we say that $R$ \emph{witnesses} the edge $(a,b) \to (c,d)$. We write $(a,b) \rightsquigarrow (c,d)$ if there is a path from $(a,b)$ to $(c,d)$ in $\mathcal D(\mathcal R)$. By symmetry, if $(a,b) \to (c,d)$, then also $(d,c) \to (b,a)$; inductively, we get that $(a,b) \rightsquigarrow (c,d)$ implies $(d,c) \rightsquigarrow (b,a)$.

\begin{definition}[{\cite[Section~3]{HellRafieySODA}}]
A pair $\{a,b\}$ is called \emph{invertible} if $(a,b)$ and $(b,a)$ belong to the same strong component of $\mathcal D(\mathcal R)$; in this case, we also say that the component contains the invertible pair $\{a,b\}$.
\end{definition}
If one pair in a strong component is invertible, then every pair in that component is invertible: Suppose $(c,d)$ is in the strong component of some invertible pair $\{a,b\}$, i.e., $(c,d) \rightsquigarrow (a,b)$ and $(a,b) \rightsquigarrow (c,d)$, then $(b,a) \rightsquigarrow (d,c)$ and $(d,c) \rightsquigarrow (b,a)$ by symmetry; hence, $(c,d) \rightsquigarrow (a,b) \rightsquigarrow (b,a) \rightsquigarrow (d,c)$ and $(d,c) \rightsquigarrow (b,a) \rightsquigarrow (a,b) \rightsquigarrow (c,d)$, which proves the claim.

Suppose that $R$ witnesses an edge $(x,y)\to(z,t)$. If $R(x,x)$ and $R(t,t)$, then $R$ also witnesses $(x,y)\to(x,t)\to(z,t)$, omitting repeated vertices. In particular, if every relation in $\mathcal R$ is reflexive, the edges that change only one entry give the same reachability relation as $\mathcal D(\mathcal R)$.

The following lemma adapts two results of Hell and Rafiey on conservative binary polymorphisms of a digraph~\cite[Proposition~4.1 and Lemma~5.1]{HellRafieySODA} to a family of symmetric binary relations. In the first part of Lemma~\ref{lem:projection-criterion}, we use their argument~\cite[Theorem~3.1]{HellRafieySODA} to show that if a conservative ternary polymorphism acts as majority or minority on one invertible pair, then it acts as majority or minority, respectively, on every pair in the same strong component.

\begin{lemma}\label{lem:pair-operation}
Let $\mathcal R$ be a family of symmetric binary relations on a finite set $X$. There is a conservative binary polymorphism $h$ of $\mathcal R$ that is commutative on every non-invertible pair and the second projection on every invertible pair. Any conservative binary polymorphism $f$ of $\mathcal R$ cannot be commutative on any invertible pair.
\end{lemma}
\begin{proof}
First, observe that if $f$ is any conservative binary polymorphism of $\mathcal R$ and $(a,b) \to (c,d)$, then $f(a,b)=a$ implies $f(c,d)=c$: Let $R\in\mathcal R$ witness this edge and assume towards a contradiction that $f(c,d)=d$. Then applying $f$ to $R(a,c)$ and $R(b,d)$ gives $R(a,d)$, a contradiction. Inductively, if $(a,b) \rightsquigarrow (c,d)$ and $f(a,b)=a$, then $f(c,d)=c$. Hence, if $\{a,b\}$ is invertible, then $f(a,b) = a$ implies $f(b,a) = b$ and vice versa, so $f$ is not commutative on $\{a,b\}$.

For the construction of $h$, order the strong components topologically and denote by $\nu(a,b)$ the number of the component of $(a,b)$. Set $h(a,a) := a$ for all $a \in X$. For $a \neq b$, set $h(a,b) := a$ if $\nu(b,a) < \nu(a,b)$, and $h(a,b) := b$ otherwise. We claim that if $(a,b) \to (c,d)$ and $h(a,b) = a$, then $h(c,d) = c$. Indeed, $(a,b) \to (c,d)$ implies $(d,c) \to (b,a)$ and we get
\begin{align*}
    \nu(d,c) \leq \nu(b,a) < \nu(a,b) \leq \nu(c,d),
\end{align*}
which proves the claim.

For showing that $h$ is a polymorphism of $\mathcal R$, assume $R(a,c)$, $R(b,d)$ for some $a,b,c,d \in X$ and $R \in \mathcal R$. If $(h(a,b), h(c,d)) \in \{(a,c), (b,d)\}$, we are done. Assume that $(h(a,b), h(c,d)) = (a,d) \notin R$. Then $(a,b) \to (c,d)$ by the definition of $\mathcal D(\mathcal R)$, so $h(a,b)=a$ implies $h(c,d)=c$, a contradiction to $(h(a,b), h(c,d)) = (a,d)$. Analogously, if $(h(a,b), h(c,d)) = (b,c) \notin R$, then $(c,d) \to (a,b)$ by symmetry, so $h(c,d)=c$ implies $h(a,b)=a$, again a contradiction.
\end{proof}

\begin{lemma}\label{lem:projection-criterion}
Let $\mathcal R$ be a family of symmetric binary relations on a finite set $X$, and let $\mathfrak X := (X;(R)_{R\in\mathcal R},(U)_{U\subseteq X})$. Let $E=\{s,t\}$ be an invertible pair in $\mathcal D(\mathcal R)$, and let $K$ be the strong component containing $(s,t)$ and $(t,s)$.

If a ternary polymorphism of $\mathfrak X$ acts as majority on $E$, then it acts as majority on $\{a,b\}$ for every $(a,b)\in K$. The same holds for minority.

If no ternary polymorphism of $\mathfrak X$ acts as majority or minority on $E$, then every polymorphism of $\mathfrak X$ restricts to a projection on $E$, and the relation
\begin{align*}
    \NAE_E := E^3\setminus\{(s,s,s),(t,t,t)\}
\end{align*}
is pp-definable in $\mathfrak X$.
\end{lemma}
\begin{proof}
The polymorphisms of $\mathfrak X$ are precisely the conservative polymorphisms of $\mathcal R$ since there is a unary relation for every subset of $X$. For a ternary polymorphism $f$ of $\mathfrak X$, consider the three binary operations $g_1(x,y) := f(x,x,y)$, $g_2(x,y) := f(x,y,x)$, and $g_3(x,y) := f(y,x,x)$. Each either returns $x$ for every $(x,y)\in K$ or returns $y$ for every $(x,y)\in K$: If $g_i(s,t) = s$, it follows like in the proof of Lemma~\ref{lem:pair-operation} from $(s,t) \rightsquigarrow (x,y)$ that $g_i(x,y) = x$, and if $g_i(s,t) = t$, it follows from $(x,y) \rightsquigarrow (s,t)$ that $g_i(x,y) = y$. If $f$ restricted to $E$ is a majority operation, all three select $x$, and for minority on $E$ all three select $y$. Since $K$ is closed under exchanging coordinates, this proves the first claim.

The restrictions of the polymorphisms of $\mathfrak X$ to $E$ form an idempotent Boolean clone. By Post's theorem, if it contains a nonprojection, it contains a commutative binary, ternary majority or ternary minority operation~\cite[Section~6.2]{BookCSP}. Lemma~\ref{lem:pair-operation} excludes a commutative binary operation. If majority and minority are also excluded on $E$, only projections remain. Thus every polymorphism of $\mathfrak X$ preserves $\NAE_E$. Since $X$ is finite, $\NAE_E$ is pp-definable in $\mathfrak X$ by the Pol--Inv theorem~\cite[Section~6.1]{BookCSP}.
\end{proof}

\section{Commutative operations and chains of reflexive relations}\label{sect:nested-graphs}
Let $\mathcal R$ be a family of reflexive symmetric binary relations on a finite set $X$. We first show that if $\mathcal R$ has a conservative commutative binary polymorphism, then the minimum of some linear order on $X$ preserves every $R\in\mathcal R$. If $\mathcal R$ is a chain under inclusion, we show that every conservative polymorphism of $\mathcal R$ restricts to a projection on every invertible pair.

\subsection{A common minimum for reflexive relations}

Let $X$ be an arbitrary set. Then the conservative commutative binary operations $f$ on $X$ exactly correspond to the tournaments on $X$ via
\begin{align*}
    x \to y \iff x \neq y \text{ and } f(x,y)=x.
\end{align*}
We will use this correspondence throughout this section, and say that a tournament $T$ \emph{preserves} a relation $R$ if its corresponding conservative commutative binary operation preserves $R$.

\begin{lemma}[{cf.~\cite[Lemma~5\,(1)]{Palfy2007}, \cite[Lemma~2.2]{FederHellHuangRafiey2012}}]\label{lem:preservation-of-refl-symm-relation}
Let $R$ be a reflexive symmetric binary relation on a set $X$ and let $f$ be a conservative commutative binary operation on $X$. Then $f$ preserves $R$ if and only if
\begin{align}\label{eq:min-tournament-test}
    (x \to y \land y\to z \land R(x,z)) \quad\Longrightarrow\quad R(x,y)
\end{align}
for all $x,y,z \in X$.
\end{lemma}
\begin{proof}
If $f$ preserves $R$, then applying it to $(x,z) \in R$ and $(y,y) \in R$ yields $(x,y)$ in $R$, since $f(x,y) = x$ and $f(z,y) = y$.

Conversely, assume towards a contradiction that~\eqref{eq:min-tournament-test} holds but $f$ does not preserve $R$, then there are tuples $(a,b), (c,d) \in R$ such that $(f(a,c), f(b,d)) \notin R$. Since $f$ is conservative and $R$ is symmetric, we can assume without loss of generality that $(f(a,c), f(b,d)) = (a,d)$. If $a \to d$, then $a \to d \to b$;~\eqref{eq:min-tournament-test} together with $R(a,b)$ implies $R(a,d)$, a contradiction. Hence, $d \to a \to c$, but from the symmetry of $R$ we get $R(d,c)$ and thus $R(d,a)$ again by~\eqref{eq:min-tournament-test}; by symmetry, $R(a,d)$, a contradiction as well.
\end{proof}

For a single reflexive symmetric binary relation $R$ on a finite set $X$, it follows from a theorem of Feder, Hell, Huang, and Rafiey~\cite[Theorem~3.2]{FederHellHuangRafiey2012} that the minimum of some linear order on $X$ preserves $R$ if and only if $\mathcal D(\{R\})$ has no invertible pair. For a family $\mathcal R$ of reflexive symmetric relations, Lemma~\ref{lem:pair-operation} and the following lemma give a \emph{single} order whose minimum preserves every relation in the family whenever $\mathcal D(\mathcal R)$ has no invertible pair. Given a conservative commutative binary polymorphism $f$ of the family, we can moreover choose the order so that $x<y$ for every edge $x\to y$ between distinct strong components of the tournament of $f$.

\begin{lemma}\label{lem:common-min-tolerances}
Let $X$ be a finite set, let $\mathcal R$ be a family of reflexive symmetric binary relations on $X$, and let $f$ be a conservative commutative binary operation on $X$ that preserves $\mathcal R$. Then there exists a linear order on $X$ whose minimum preserves $\mathcal R$. This order can be chosen such that it respects the edges between strong components of the tournament $T$ corresponding to $f$.
\end{lemma}
\begin{proof}
Let $R \in \mathcal R$. First, note that if one edge of a directed triangle in $T$ belongs to $R$, then all three edges of that directed triangle belong to $R$~\cite[Lemma~5\,(2)]{Palfy2007}. This follows by applying~\eqref{eq:min-tournament-test} twice, using the fact that $R$ is symmetric.

If $T$ contains no directed triangle, then its edges induce a linear order given by $x < y$ if $x \to y$, i.e., if $x\neq y$ and $f(x,y)=x$. So $f$ is the minimum with respect to $<$ and it preserves $\mathcal R$ by assumption.

So suppose that $T$ contains at least one directed triangle, and let $p$ be a fixed vertex of this triangle. We will construct a new tournament $T'$ from $T$ that does not have this triangle, has no new directed triangles, and still preserves $\mathcal R$. Iterating this construction then yields a tournament with no directed triangle that preserves $\mathcal R$ and thus a linear order whose minimum preserves $\mathcal R$.

Let $A := \{x \in X\mid x \to p\}$ and $B := \{x \in X\mid p \to x\}$. Let $T'$ be the tournament obtained from $T$ by directing all edges between $A$ and $B$ from $A$ to $B$. This removes all directed triangles containing $p$ as a vertex. Suppose towards a contradiction that a new directed triangle arises. Then one of its edges $x \to' y$ must be new, i.e., $x \in A$ and $y \in B$. Since no edge in $T'$ goes out of $B$ by construction, $x$ and $y$ cannot be part of a directed triangle, a contradiction.

We have to show that $T'$ preserves $R$. We will verify that $T'$ satisfies~\eqref{eq:min-tournament-test}. Suppose that $x \to' y \to' z$ and $R(x,z)$. If $x \to y \to z$, there is nothing to be shown, so suppose that either $y \to x$ or $z \to y$.

We distinguish two cases. If $y \to x$, then $x \in A$ and $y \in B$ since $x \to' y$. Since $y \to' z$ and no edge in $T'$ leaves $B$, we get $z \in B$. Now $x \to p \to z$, and this together with $R(x,z)$ implies $R(x,p)$ by~\eqref{eq:min-tournament-test}. Hence, $x \to p \to y \to x$ is a directed triangle with one edge (namely $(x,p)$) in $R$, and hence all of its edges are in $R$. In particular, $R(x,y)$ holds.

For the second case, suppose that $z \to y$. Then $y \in A$ and $z \in B$. Since no edge in $T'$ enters $A$ from outside $A$ and $x \to' y$, this implies $x \in A$. Hence again $x \to p \to z$, and thus $R(x,p)$ by~\eqref{eq:min-tournament-test}. Moreover, $x \to y \to p$ and thus $R(x,y)$ again by~\eqref{eq:min-tournament-test}.

It remains to show that the final tournament respects the edges between strong components of $T$. Let $x, y$ be in distinct strong components of $T$ and suppose that $x \to y$. If the direction of the edge between $x$ and $y$ was reversed at some stage, then $x$ and $y$ belong to a directed triangle with the vertex $p$ immediately before that step. Since no new directed triangles are created at any stage, this triangle already exists in $T$, a contradiction to the assumption that $x$ and $y$ were in different strong components.
\end{proof}

\subsection{Not-all-equal on an invertible pair}

Suppose that $\mathcal R$ is a chain under inclusion, i.e., for all $R, S \in \mathcal R$ we have $R \subseteq S$ or $S \subseteq R$. We will show that for every invertible pair $E$ in $\mathcal D(\mathcal R)$, the relation $\NAE_E$ has a pp-definition using only relations in $\mathcal R$ and unary relations on $X$. For a set $J$, let $\Delta_J:=\{(x,x)\mid x\in J\}$.

\begin{lemma}\label{lem:maximal-connected-relation}
Let $X$ be a finite set and $\mathcal P$ be a family of binary relations on $X$ that is closed under composition and contains $\Delta_J$ for all $J \subseteq X$. Suppose $G \in \mathcal P$ is connected and inclusion-maximal among the proper reflexive symmetric relations in $\mathcal P$. Then the set
\begin{align*}
    U := \{x \in X \mid \forall y \in X\colon G(x,y)\}
\end{align*}
is nonempty, and $G \cap (X\setminus U)^2$ is an equivalence relation with at least two classes.
\end{lemma}
\begin{proof}
First, note that $G\circ G \in \mathcal P$ strictly contains $G$, since otherwise $G = G \circ G$ would be an equivalence relation and hence equal to $X^2$ by the connectedness of $G$, a contradiction to $G$ being a proper subset of $X^2$. Hence, $G \circ G = X^2$ by the maximality of $G$.

Since $G \neq X^2$, there is some pair $(a,b) \in X^2\setminus G$. Let $S := \{z \in X \mid G(a,z) \land G(z,b)\}$ be its set of common neighbours and let
\begin{align*}
    Q := \{(x,y) \in X^2 \mid \exists z \in X\setminus S\colon G(x,z) \land G(z,y)\} = G \circ \Delta_{X\setminus S} \circ G \in \mathcal P.
\end{align*}
By the definition of $S$, we get $(a,b) \notin Q$. We claim that $G \subseteq Q$: Let $(x,y) \in G$. If $x \notin S$, then $z := x$ witnesses $(x,y) \in Q$; if $y \notin S$, then $z := y$ does, and if $x,y \in S$, then $z := a$ works since $a \notin S$ because $(a,b)\notin G$. By a similar argument, $Q$ is reflexive, and it is obviously symmetric. Since $(a,b) \notin Q$, we have $Q \neq X^2$ and hence $Q = G$ by the maximality of $G$.

Suppose $(x,y) \notin G = Q$. If $G(x,z)$ and $G(z,y)$ hold for some $z$, then $z \in S$ by the definition of $Q$. Hence, all non-edges have the same set $S$ of common neighbours. Now $S \neq \varnothing$, because $X^2 = G\circ G$ and thus at least $(a,b)$ has some common neighbour. Moreover, $S = U$, for suppose that $\neg G(x,y)$ for some $x \in S$ and $y \in X$, then $x$ is not a common neighbour of the non-edge $(x,y)$, a contradiction to $x \in S$.

Finally, suppose that $G(x,y)$ and $G(y,z)$ hold for some $x,y,z \in X\setminus U$. If $\neg G(x,z)$, then $y$ would be a common neighbour of the non-edge $(x,z)$, so $y \in U$, a contradiction. Hence $G(x,z)$, so $G\cap (X\setminus U)^2$ is transitive and thus an equivalence relation. It has at least two classes since $(a,b)\in (X\setminus U)^2\setminus G$.
\end{proof}

\newcounter{inverseprojectsclaim}
\newcommand{\ipclaim}[2]{\par\smallskip\noindent\refstepcounter{inverseprojectsclaim}\label{#1}\textbf{Claim~\theinverseprojectsclaim.} \emph{#2}\par\nobreak}
\begin{prop}\label{prop:inverse-projects}
Let $\mathcal R$ be a family of reflexive symmetric binary relations on a finite set $X$. Suppose that $\mathcal R$ is a chain under inclusion, i.e., $R\subseteq S$ or $S\subseteq R$ for all $R,S\in\mathcal R$. Let $E$ be any invertible pair in $\mathcal D(\mathcal R)$. Then every conservative polymorphism of $\mathcal R$ restricts to a projection on $E$. Consequently, the relation $\NAE_E$ is pp-definable in the structure $\mathfrak X := (X;(R)_{R\in\mathcal R},(U)_{U\subseteq X})$.
\end{prop}
\begin{proof}
Let $\{c,d\}$ be an invertible pair in $\mathcal D(\mathcal R)$, and let $f$ be a conservative ternary polymorphism of $\mathcal R$. By Lemma~\ref{lem:projection-criterion}, it suffices to show that the restriction of $f$ to $\{c,d\}^3$ is neither a majority nor a minority operation. Suppose towards a contradiction that it is one of these.

Let $K$ be the strong component of $(c,d)$ in $\mathcal D(\mathcal R)$, and let $X'\subseteq X$ be the set of all entries of pairs in $K$. Denote by $\mathcal R':=\mathcal R|_{X'}$ the chain obtained by restricting each relation in $\mathcal R$ to $X'$. By conservativity, the restriction of $f$ to $(X')^3$ is a polymorphism of $\mathcal R'$.

Every edge in $K$ in $\mathcal D(\mathcal R)$ is also an edge in $\mathcal D(\mathcal R')$, since all four entries involved lie in $X'$; thus, this also holds for paths. Since there is a path $(c,d) \rightsquigarrow (d,c)$ in $K$ and $c \neq d$, there is at least one edge in $\mathcal D(\mathcal R')$; in particular, by the definition of the edge relation in $\mathcal D(\mathcal R')$, $\mathcal R'$ contains a proper relation. Let $R_0$ be the largest proper relation of $\mathcal R'$. Choose $G$ maximal among the proper reflexive symmetric relations on $X'$ that contain $R_0$ and are preserved by $f$. Every proper relation of $\mathcal R'$ is therefore contained in $R_0\subseteq G$.

Let $\mathcal R'' := \mathcal R'\cup\{G\}$, and let $K''$ be the strong component of $(c,d)$ in $\mathcal D(\mathcal R'')$. Since paths in $K$ are also paths in $\mathcal D(\mathcal R'')$, we have $K\subseteq K''$; in particular, since $(c,d), (d,c) \in K$, the pair $\{c,d\}$ is still invertible. By Lemma~\ref{lem:projection-criterion}, $f$ acts as majority on every pair in $K''$ or as minority on every pair in $K''$, according to how it acts on $\{c,d\}$.

\ipclaim{clm:ip-connected}{$G$ is connected.}
If a relation $R \in \mathcal R''$ witnesses an edge $(x,y) \to (z,t)$, we have $R(x,z)$ and $\neg R(x,t)$; in particular, $R$ is a proper relation, so $R \subseteq G$.

Since $K$ and $K''$ both contain $(c,d)$ and $(d,c)$, both are closed under exchanging the entries by Section~\ref{sect:pair-digraph}. By the definition of $X'$, every point of $X'$ occurs as a first entry in $K$, and hence in $K''$. For arbitrary $x,z\in X'$, choose $y,t\in X'$ such that $(x,y),(z,t)\in K''$. Projecting a path in $K''$ from $(x,y)$ to $(z,t)$ onto its first coordinate gives a $G$-walk from $x$ to $z$. Hence, $G$ is connected, which proves Claim~\ref{clm:ip-connected}.

The binary relations on $X'$ preserved by $f$ are closed under composition and contain $\Delta_J$ for every $J \subseteq X'$. By Lemma~\ref{lem:maximal-connected-relation} and Claim~\ref{clm:ip-connected}, the set $U := \{x \in X'\mid \forall y \in X'\colon G(x,y)\}$ of universal vertices of $G$ is nonempty, and $G \cap (X' \setminus U)^2$ is an equivalence relation on $X'\setminus U$ with at least two classes. Let $D := X'\setminus U$.

\ipclaim{clm:ip-one-coordinate}{Whenever there is a path in $K''$ between two pairs, there is also a path such that on every edge of the path, the two pairs incident to that edge differ in exactly one coordinate.}
Indeed, if $R$ witnesses $(p,q)\to(r,s)$ where $p \neq r$ and $q \neq s$, reflexivity gives $R(p,p)$ and $R(s,s)$ and thus $(p,q)\to(p,s)\to(r,s)$; since $K''$ is a strong component, $(p,q) \in K''$ and $(r,s) \in K''$ imply $(p,s) \in K''$. In particular, $R(p, r)$ and $R(q,s)$ imply $G(p,r)$ and $G(q,s)$. Here $p\neq s$ since $\neg R(p,s)$. Replacing every such edge gives a directed walk with the required property. Deleting closed subwalks gives the desired path.

\ipclaim{clm:ip-distinct}{There are distinct classes $A,B$ of $G$ on $D$ such that $A\times B\subseteq K''$.}
The undirected graph $(X'; E)$ with $E(x,y)$ if $(x,y)\in K''$ is connected: For arbitrary distinct $x, z \in X'$, there are $y, t \in X'$ such that $(x, y), (z, t) \in K \subseteq K''$ by the definition of $X'$ and the fact that $K$ is closed under exchanging coordinates. Choose a path $(x, y)\rightsquigarrow (z, t)$ in $K''$ as constructed above (Claim~\ref{clm:ip-one-coordinate}) where exactly one entry changes per edge. If an edge $(p,s)\to(r,s)$ changes the first entry, then $(p,s),(r,s)\in K''$, so $p,s,r$ is an $E$-path from $p$ to $r$; if it changes the second entry, the first entry remains the same. Thus, we get an $E$-walk from $x$ to $z$ along the first entries of the path.

If no pair in $K''$ has entries in distinct classes of $G \cap (X' \setminus U)^2$, then every class $C$ has an edge to $U$: Choose $p \in C$, $u \in U$ arbitrary, then there is an $E$-path from $p$ to $u$ since $(X'; E)$ is connected; since this path cannot intersect any class except $C$ before it first reaches $U$, there is an edge $E(p', u')$ for some $p' \in C, u' \in U$, i.e., $(p', u') \in K''$. For two such distinct classes $C_1,C_2$, take $(p,u),(v,q)\in K''$ with $p\in C_1$, $q\in C_2$ and $u,v\in U$, exchanging entries if necessary. Then $G$ witnesses $(p,u)\to(p,q)\to(v,q)$ since $G$ is reflexive, $u$ and $v$ are universal, and $\neg G(p,q)$; since $(p,u)$ and $(v,q)$ are in the same strong component $K''$, so is $(p,q)$, a contradiction to our assumption that no pair in $K''$ has entries in distinct classes.

Hence, there exists a pair $(a,b)\in K''$ with $a \in A, b \in B$ for distinct classes $A,B$. For every $(a',b')\in A\times B$ different from $(a,b)$, $G$ witnesses an edge in both directions between the two pairs. Thus $A\times B\subseteq K''$.

\ipclaim{clm:ip-majority}{$f$ acts as majority on every pair in $K''$.}
Suppose that $f$ acts as minority on every pair in $K''$. By Claim~\ref{clm:ip-distinct} and closure of $K''$ under exchanging entries, $(a,b)$ and $(b,a)$ belong to $K''$. On a path from $(a,b)$ to $(b,a)$ as in Claim~\ref{clm:ip-one-coordinate}, the first step out of $A\times B$ has to be of the form $(a', b')\to(a', u)$ or $(a', b')\to (u, b')$ for some $u \in U$, $b'\in B$ and $a' \in A$, since the witnessing relations are contained in $G$ and $a,b$ are in different $G$-classes. On each side of this edge, $f$ acts as minority on the pair of entries.

Consider the case $(a', b')\to(a', u)$. Applying minority to the three $G$-edges $(a',a')$, $(b',u)$, $(a',u)$ yields $G(b',a')$, a contradiction. In the case $(a', b')\to (u, b')$, applying minority to the three $G$-edges $(a',u)$, $(b',b')$, $(b',u)$ yields $G(a',b')$, a contradiction as well. Thus $f$ acts as majority on every pair in $K''$.

\ipclaim{clm:ip-outside}{Let $M\subsetneq X'$ be such that for all $R \in \mathcal R''$, every point outside $M$ is $R$-adjacent to all or none of $M$. Then $K'' \cap M^2 = \varnothing$.}
Otherwise take a path in $K''$ leaving $M^2$ where exactly one entry changes per edge. Such a path exists by Claim~\ref{clm:ip-one-coordinate}, since $M\subsetneq X'$ and every point of $X'$ occurs as a first entry in $K''$. Its first edge out must be of the form $(p,q)\to(z,q)$ with $p,q \in M$, $z\notin M$, since an edge of the form $(p,q)\to(p,r)$ with $r \notin M$ would imply $R(q,r)$ and $\neg R(p,r)$ for some $R \in \mathcal R''$, contrary to the assumption that $r$ is adjacent to all or none of $M$. So denote the first edge leaving $M^2$ by $(p,q)\to(z,q)$ and let $Q \in \mathcal R''$ be the relation witnessing this edge, i.e., $Q(p,z)$ and $\neg Q(p,q)$. Moreover, from $Q(p,z)$ and $q \in M$ we get $Q(q,z)$.

Set $h(x) := f(p,q,x)$. Since $f$ preserves $\mathcal R''$ and all relations from $\mathcal R''$ are reflexive (and thus contain $(p,p)$ and $(q,q)$), $h$ preserves $\mathcal R''$ as well. We have $h(p) = p$ and $h(q) = q$ since $f$ acts as majority on $\{p,q\}$ (Claim~\ref{clm:ip-majority}). Suppose that $h(z) = p$, then applying $h$ to $Q(q,z)$ would yield $Q(q,p)$, a contradiction; similarly, $h(z) \neq q$. By conservativity, $h(z) = z$.

From $(z,q)$ onwards, every pair $(x,y)$ on any path in $K''$ that starts there and changes one entry at a time satisfies $x\notin M$, $h(x)=x$ and $y\in M$. We have just verified these properties for $(x,y) = (z,q)$ and proceed inductively: Assume that $(x,y)$ is on this path with these properties; we distinguish two cases. If $(x,y)\to (x',y)$, then $R(x,x')$ and $\neg R(x,y)$ for some $R \in \mathcal R''$; in particular, $\neg R(x,w)$ for all $w \in M$ by the property of $M$, so $x'\notin M$. Moreover, applying $h$ to $R(x,x')$ yields $R(x,h(x'))$, in particular $h(x') \notin M$; thus, $h(x') = x'$ by conservativity of $f$, since $h(x')\in\{p,q,x'\}$ and $p,q\in M$.

If $(x,y)\to (x,y')$, then $R(y,y')$ and $\neg R(x,y')$ for some $R \in \mathcal R''$. Suppose that $y' \notin M$, then $R(w,y')$ for all $w \in M$ by the property of $M$; in particular, $R(p, y')$ and $R(q, y')$. Applying $f$ to these two constraints and $R(x,x)$ yields $R(f(p,q,x),f(y',y',x))$. Now $f(p,q,x) = h(x) = x$ and $f(y',y',x) = y'$ since $(x,y') \in K''$ and $f$ acts as majority on every pair in $K''$ (Claim~\ref{clm:ip-majority}). Hence, $R(x,y')$, a contradiction. Thus $y'\in M$, and all three properties still hold for $(x,y')$.

In particular, the first entry cannot return to $M$. But $(z,q)$ and $(p,q)$ belong to the same strong component, so there is a path from $(z,q)$ back to $(p,q)$ that changes one entry at a time (Claim~\ref{clm:ip-one-coordinate}); this is a contradiction.

\ipclaim{clm:ip-maximality}{Suppose that $\varnothing \neq S\subsetneq D$ and that $f$ preserves
\begin{align*}
    P := G\cup (S\times X').
\end{align*}
Then $S$ and $D\setminus S$ are the two classes of $G$ on $D$.}
To see this, consider the relations
\begin{align*}
    T_1 &:= \bigl\{(x,y) \in (X')^2 \mid P(x,y)\,\land\,P(y,x)\bigr\},\\
    T_2 &:= \bigl\{(x,y) \in (X')^2 \mid \exists t\in D\;\bigl(P(x,t)\,\land\,P(y,t)\bigr)\bigr\}.
\end{align*}
Both are symmetric, contain $G$, and are preserved by $f$: For $T_1$, this is obvious; to see that $G\subseteq T_2$, let $(x,y)\in G$. If $x\in D$, take $t := x$, then $G(x,x)$ and $G(y,x)$ hold by reflexivity and symmetry, and if $y\in D$, we can similarly take $t := y$. If $x,y\in U$, then $G(x,t)$ and $G(y,t)$ hold for every $t\in D$. In each case, $P(x,t)$ and $P(y,t)$ hold since $G\subseteq P$. Preservation of $T_2$ follows since $f$ is conservative.

Let $x,y$ be points in different classes, i.e., $\neg G(x,y)$, then
\begin{align}\label{eq:T1T2}
    T_1(x,y) \iff x \in S \land y \in S
    \qquad\text{and}\qquad
    T_2(x,y) \iff x \in S \lor y \in S.
\end{align}
The first statement follows since $(x,y), (y,x)\notin G$. For the latter, if $x \in S$, we can choose $t := y$, and if $y \in S$, we can choose $t := x$. Conversely, suppose that $P(x,t)\land P(y,t)$ with $t\in D$ and $x, y \notin S$. Then $G(x, t)$ and $G(y, t)$, so $x$ and $y$ are in the same $G$-class, contrary to our assumption.

Since $S\neq D$ and $S\neq \varnothing$ there is some $x_0 \in D\setminus S$ and $y_0 \in D$ in a different $G$-class than $x_0$ (there are at least two classes); now $(x_0, y_0) \notin T_1$ by~\eqref{eq:T1T2}, so $T_1 \neq (X')^2$. Hence, $T_1 = G$ by the maximality of $G$. Moreover, since $S\neq\varnothing$, there is some $s_0 \in S$ and some $t_0$ in a different class of $G$ on $D$ than $s_0$, so $(s_0, t_0) \in T_2\setminus G$. Hence, $T_2$ strictly contains $G$, so $T_2 = (X')^2$ again by the maximality of $G$.

Now assume that $\neg G(x,y)$ for some $x, y\in X'$. From $T_1 = G$, we get $\neg T_1(x,y)$ and hence $x \notin S \lor y \notin S$ by~\eqref{eq:T1T2}. From $T_2 = (X')^2$, we get $T_2(x,y)$ and hence $x \in S \lor y \in S$ by~\eqref{eq:T1T2}. By contraposition, if $x,y \in D\setminus S$ or $x,y \in S$ for some $x, y\in X'$, then $G(x,y)$. Thus each of $S$ and $D\setminus S$ lies in a single class of $G$ on $D$. Since $G \cap D^2$ has at least two classes and $D = S \cup (D\setminus S)$, there cannot be a $G$-edge between $S$ and $D\setminus S$; thus, they are both equivalence classes, and in fact the only two classes since they cover all of $D$.

\ipclaim{clm:ip-two}{$A$ and $B$ are the only classes of $G$ on $D$.}
Since $(a,b)\in D^2\cap K''$ by Claim~\ref{clm:ip-distinct}, we have $D^2\cap K''\neq\varnothing$. Hence, by Claim~\ref{clm:ip-outside} applied to $M=D$, there exist some $u_*\in U$ and some relation $R_*\in\mathcal R''$ such that $R_*(u_*,d_0)$ and $\neg R_*(u_*,d_1)$ for some $d_0,d_1\in D$. We can assume that $d_0$ and $d_1$ lie in different classes: If $d_0$ and $d_1$ lie in the same class, choose a point $e\in D$ in a different class; now if $R_*(u_*,e)$ holds, replace $d_0$ by $e$, and if $\neg R_*(u_*,e)$ holds, replace $d_1$ by $e$.

Choose a set $T$ of class representatives containing both $d_0$ and $d_1$, and denote the representative of the class of any $x \in D$ by $t_x$. Let $S_T$ be the union of the classes whose representative $t\in T$ satisfies $R_*(t,u_*)$. Since $R_*$ is symmetric, the class of $d_0$ lies in $S_T$ and the class of $d_1$ lies outside $S_T$; thus $\varnothing\neq S_T\subsetneq D$.

We show that
\begin{align*}
    (x,y) \in G\cup(S_T\times X') \iff
    \exists t\in T\;\exists z\in T\cup\{u_*\}\;
      \bigl(G(x,t)\land R_*(t,z)\land G(z,y)\bigr)
\end{align*}
for $x,y \in X'$.

If $x\in U$, then $(x,y)\in G$, so the left-hand side holds. If $y\in D$, take $(t,z) := (t_y,t_y)$; if $y\in U$, take $t=z$ to be any element of $T$. In either case, $G(x,t)$ holds since $x\in U$, $R_*(t,z)$ holds by reflexivity, and $G(z,y)$ holds by the choice of $z$. Thus the right-hand side holds as well.

Now suppose that $x\in D$. Then $G(x,t)$ holds for $t\in T$ exactly when $t=t_x$. Since $\neg R_*(u_*,d_1)$, $R_*$ is proper; hence, $R_*\subseteq G$ by the choice of $R_0$ and $G$. Therefore and by the reflexivity of $R_*$, it holds for $z \in T$ that $R_*(t_x,z)$ if and only if $z = t_x$. Thus, any witnesses on the right-hand side satisfy $t = t_x$ and $z \in \{t_x, u_*\}$.

The choice $z=t_x$ satisfies the right-hand side exactly when $G(t_x,y)$ holds. This is equivalent to $G(x,y)$, since $t_x$ and $x$ have the same $G$-neighbours, namely the points of their class and the points of $U$.

The choice $z=u_*$ satisfies the formula exactly when $R_*(t_x,u_*)$ holds, since $G(u_*,y)$ holds for every $y\in X'$. By the definition of $S_T$, this is equivalent to $x\in S_T$.

Thus the right-hand side holds exactly when $G(x,y)$ holds or $x\in S_T$, which is precisely $(x,y)\in G\cup(S_T\times X')$.

The relation is preserved by $f$ because $f$ preserves $G$ and $R_*$, and it also preserves $T$ and $T \cup \{u_*\}$ since it is conservative. By Claim~\ref{clm:ip-maximality}, $S_T$ and $D\setminus S_T$ are the two classes of $G$ on $D$. Since $A$ and $B$ are distinct classes, they are the only classes.
\ipclaim{clm:ip-module-a}{For all $R\in\mathcal R''$, $a'\in A$ and $y\in X'\setminus A$, we have $R(a',y)$ if and only if $R(a,y)$.}
As in the proof of Claim~\ref{clm:ip-two}, we will construct a relation of the form $G\cup(S\times X')$ preserved by $f$. Fix a proper relation $R \in \mathcal R''$, and let $V := \{v\in U\mid \exists p\in A\colon R(v,p)\}$.

For $v\in U$, $p\in A$, we have that $f(v,p,b)$ is adjacent in $G$ to both $f(p,p,b)=p$ and $f(b,p,b)=b$ (recall that $(p,b) \in A\times B \subseteq K''$ by Claim~\ref{clm:ip-distinct} and that $f$ acts as majority on every pair in $K''$ by Claim~\ref{clm:ip-majority}). Hence, and since $f$ is conservative and $\neg G(p,b)$, $f(v,p,b) = v$, also with the arguments permuted.

Let $v, w \in V$ and $p, q \in A$ such that $R(v, p)$ and $R(w, q)$. Applying $f$ to $(v, p)$, $(q, w)$, $(b,b)$ gives $R(f(v, q, b), f(p, w, b))$; by the previous argument, $f(v, q, b) = v$ and $f(p, w, b) = w$, so $R(v, w)$. Hence, $V$ is an $R$-clique.

Fix an arbitrary $u\in V$ and let $J := (X'\setminus V)\cup\{u\}$. We want to show that the relation defined by
\begin{align*}
    \exists z\in J\;\bigl(R(x,z)\land G(z,y)\bigr)
\end{align*}
is again of the form $G\cup(S\times X')$, namely for $S := \{x\in D\mid \exists z\in J\cap U\colon R(x,z)\}$. This means we have to show for $x,y \in X'$ that
\begin{align*}
    \bigl(\exists z \in J\colon R(x,z)\land G(z,y)\bigr) \iff \bigl(G(x,y) \lor \exists z \in J \cap U\colon R(x,z)\bigr).
\end{align*}
If $x\in U$, the left-hand side holds for all $y\in X'$, with $z := u$ if $x \in V$ and $z := x$ if $x \in U\setminus V$, since $V$ is an $R$-clique and $u \in U$ is universal, and since $R$ is reflexive and $x \in U$ is universal, respectively. The right-hand side holds for all $y\in X'$ since $x \in U$ is universal and thus $G(x,y)$ holds.

Now suppose that $x\in D$. If the left-hand side holds with a witness $z \in D$, then $R(x,z)$ implies $G(x,z)$ since $R \subseteq G$. If $y \in D$, then $G(x,z)$ and $G(z,y)$ imply that $G(x,y)$ since $G$ is an equivalence relation on $D$; if $y \in U$, then $G(x,y)$ holds since $y$ is universal in this case. If the left-hand side holds with a witness $z \in U$, then the second disjunct of the right-hand side holds trivially. Hence, the left-hand side implies the right-hand side.

If $G(x,y)$ holds, then $z := x \in J$ satisfies the left-hand side since $D\subseteq J$ and $R$ is reflexive. If $R(x,z)$ for some $z \in J \cap U$, then $G(z, y)$ holds since $z \in U$ is universal. Thus, the right-hand side implies the left-hand side, which proves the equivalence.

Since $f$ preserves $R$ and $G$ and, by conservativity, also $J$, the relation $G\cup(S\times X')$ is preserved by $f$. Let $x \in A$, then if $R(x,z)$ for some $z \in J \cap U$, we have $z \in V$ by the definition of $V$ and thus $z = u$ since $J \cap V = \{u\}$. Conversely, if $R(x,u)$ holds, then $u\in J\cap U$ witnesses $x\in S$. Thus, $S \cap A = \{x \in A\mid R(x,u)\}$.

Since $u\in V$, there is some $a_0\in A$ with $R(u,a_0)$. By symmetry, $R(a_0,u)$ holds, so $a_0\in S\cap A$; in particular, $S\cap A \neq \varnothing$. If $S\subsetneq D$, Claim~\ref{clm:ip-maximality} implies that $S$ is a class of $G$ on $D$, so $S=A$ since $S\cap A \neq \varnothing$. If $S=D$, then $A\subseteq S$ as well. In both cases $S\cap A=A$, so $u$ is $R$-adjacent to every point of $A$.

Let $a' \in A$ be arbitrary. Since $u$ was an arbitrary element of $V$, we obtain that $R(v,a')$ for all $v \in V$. By definition of $V$, we get $\neg R(w,a')$ for every $w \in U\setminus V$. Moreover, since $R \subseteq G$ and $A$ and $B$ are distinct $G$-classes, we get $\neg R(a',b')$ for all $b' \in B$. By Claim~\ref{clm:ip-two}, $B\cup U=X'\setminus A$. This holds for all proper relations $R \in \mathcal R''$. For the full relation, every point outside $A$ is adjacent to all of $A$. Hence, for any $y \in X'\setminus A$, $R(a', y)$ if and only if $R(a,y)$.

\ipclaim{clm:ip-restrict}{Let $Y := (X'\setminus A)\cup\{a\}$. The pair $\{a,b\}$ is invertible in $\mathcal D(\mathcal R''|_Y)$.}
We will show that in each of the two paths chosen below in $\mathcal D(\mathcal R'')$, all entries from $A$ can be replaced by $a$.

By Claim~\ref{clm:ip-module-a} and Claim~\ref{clm:ip-outside} applied to $M=A$, $K''\cap A^2=\varnothing$. Take paths between $(a,b)$ and $(b,a)$ in both directions that change one coordinate at a time as in Claim~\ref{clm:ip-one-coordinate}. Let $\rho\colon X'\to Y$ be the map that maps every point of $A$ to $a$ and fixes every point outside $A$. Apply $\rho$ to both entries of each vertex on the two paths.

For any $R\in\mathcal R''$, if at most one of $s,t$ lies in $A$, then $R(\rho(s),\rho(t))$ holds exactly when $R(s,t)$ holds by Claim~\ref{clm:ip-module-a}. If both $s$ and $t$ lie in $A$, then $R(\rho(s),\rho(t))$ holds by reflexivity, since $\rho(s)=\rho(t)=a$. In particular, every pair in $R$ is mapped to a pair in $R$.

Suppose first that $R$ witnesses an edge $(x,y)\to(z,y)$. Then $R(x,z)$ and $\neg R(x,y)$ hold. The pair $(x,y)$ lies in $K''$, so it has at most one entry in $A$ since $K''\cap A^2=\varnothing$. Thus $R(\rho(x),\rho(z))$ and $\neg R(\rho(x),\rho(y))$ hold by Claim~\ref{clm:ip-module-a} and since $R$ is reflexive. If $\rho(x)\neq\rho(z)$, these conditions and $R(\rho(y), \rho(y))$ give the edge
\begin{align*}
    (\rho(x),\rho(y))\to(\rho(z),\rho(y)).
\end{align*}

Suppose instead that $R$ witnesses an edge $(x,y)\to(x,t)$. Then $R(y,t)$ and $\neg R(x,t)$ hold. The pair $(x,t)$ lies in $K''$, so it has at most one entry in $A$. Thus $R(\rho(y),\rho(t))$ and $\neg R(\rho(x),\rho(t))$ hold. If $\rho(y)\neq\rho(t)$, these conditions and $R(\rho(x), \rho(x))$ give the edge
\begin{align*}
    (\rho(x),\rho(y))\to(\rho(x),\rho(t)).
\end{align*}

After deleting consecutive repetitions, the resulting walks connect $(a,b)$ and $(b,a)$ in both directions in $\mathcal D(\mathcal R''|_Y)$, since $\rho$ fixes $a$ and $b$. Deleting closed subwalks gives paths in both directions. Hence $\{a,b\}$ is still invertible in this digraph.

\ipclaim{clm:ip-binary}{The binary operation $g(x,y) := f(x,y,a)$ on $Y$ is conservative, preserves $R|_Y$ for every $R\in\mathcal R''$, and satisfies $g(a,b)=g(b,a)=a$.}
Conservativity of $f$ gives $g(x,y)\in\{x,y,a\}\subseteq Y$ for $x,y\in Y$. On $Y$, the operation $g(x,y)=f(x,y,a)$ preserves the restrictions $R|_Y$ for all relations $R \in \mathcal R''$ since $R(a,a)$ by reflexivity.

If $x=a$ or $y=a$, then $g(x,y)\in\{x,y\}$ by conservativity of $f$. Otherwise, $x,y\in B\cup U$ by Claim~\ref{clm:ip-two}, so $G(x,b)$ and $G(y,b)$ hold. Applying $f$ to these two pairs and the loop $(a,a)$ yields
\begin{align*}
    G(f(x,y,a),f(b,b,a)),\qquad\text{i.e.,}\quad G(g(x,y),b),
\end{align*}
where $f(b,b,a)=b$ since $f$ acts as majority on $\{a,b\}$ (Claim~\ref{clm:ip-majority}). Since $\neg G(a,b)$, we get $g(x,y)\neq a$.

Conservativity of $f$ now gives $g(x,y)\in\{x,y\}$ for all $x,y \in Y$. Thus, $g$ is a conservative operation on $Y$. Since $f$ acts as majority on $\{a,b\}$, we get $g(a,b)=g(b,a)=a$. This contradicts Lemma~\ref{lem:pair-operation} by Claims~\ref{clm:ip-restrict} and~\ref{clm:ip-binary}, and Lemma~\ref{lem:projection-criterion} gives both conclusions.
\end{proof}

\section{The pair digraph on colours}\label{sect:normal-symmetric-dichotomy}

We will use the results of Sections~\ref{sect:pair-digraph} and~\ref{sect:nested-graphs} to characterise when path consistency solves $\CSP(\fB)$. For this, we replace the ternary relation $\Cy$ of $\fA_0$ by a family of symmetric binary relations on $A_0$ without changing the binary polymorphisms of $\fA_0$. Recall that for $x,y\in A_0$ we have $x\circ y=\{z\in A_0\mid (x,y,z)\in\Cy\}$.

\begin{definition}\label{def:binarisation}
For each $u\subseteq A_0$, let $R_u$ be the relation on $A_0$ given by
\begin{align*}
    R_u(x,y)\quad:\Longleftrightarrow\quad (x\circ y)\cap u\neq0
    \quad\Longleftrightarrow\quad
    \exists z\in A_0\ (z\leq u\ \,\land\,\ \Cy(x,y,z)).
\end{align*}
Let $\mathcal R_{\fB}:=\{R_u\mid u\subseteq A_0\}$. We call $\mathcal D(\mathcal R_{\fB})$ the \emph{pair digraph on the colours of $\fB$}. The \emph{binarisation} of $\fA_0$~\cite[Definition~4.11]{BodirskyKnaeuerDatalog26} is the structure
\begin{align*}
    \fA_0^{(2)} := (A_0; (R_u)_{u\subseteq A_0}; (U)_{U \subseteq A_0}).
\end{align*}
\end{definition}
In particular, for $x,y,z\in A_0$, we have $R_z(x,y)$ if and only if $(x,y,z)\in\Cy$. Since $\Cy$ is totally symmetric, this is also equivalent to $R_y(x,z)$ and to $R_x(y,z)$. It follows immediately that $R_{\id}=\Delta_{A_0}$ and $R_{u\cup v}=R_u\cup R_v$. For $X\subseteq A_0$, the induced structure $\fA_0^{(2)}|_X$ has a unary predicate for every subset of $X$ and the relations $R_u|_X := R_u\cap X^2$ for all $u\subseteq A_0$.

\begin{prop}[{\cite[proofs of Lemmas~4.12 and~4.13]{BodirskyKnaeuerDatalog26}}]\label{prop:binary-transfer}
Every polymorphism of $\fA_0$ is also a polymorphism of $\fA_0^{(2)}$, and for binary polymorphisms, also the reverse inclusion holds, i.e.,
\begin{align}\label{eq:binary-transfer}
\Pol(\fA_0)\subseteq\Pol(\fA_0^{(2)}),\qquad \Pol^{(2)}(\fA_0)=\Pol^{(2)}(\fA_0^{(2)}).
\end{align}
\end{prop}

We claim that $(a,b)\to(c,d)$ is an edge in $\mathcal D(\mathcal R_{\fB})$ if and only if
\begin{align}\label{eq:pair-edge-witnesses}
    a\circ c\not\leq a\circ d \qquad\text{and}\qquad b\circ d\not\leq a\circ d.
\end{align}
If $(a,b)\to(c,d)$ is an edge in $\mathcal D(\mathcal R_{\fB})$, then there is some $u\subseteq A_0$ such that $R_u(a,c)$, $R_u(b,d)$, and $\neg R_u(a,d)$, i.e., by definition, $u \cap (a \circ c) \neq 0$, $u \cap (b\circ d) \neq 0$, and $u \cap (a\circ d) = 0$.

Conversely, if~\eqref{eq:pair-edge-witnesses} holds, there are colours $p\leq a\circ c$ and $q\leq b\circ d$ such that $p \not\leq a\circ d$ and $q \not\leq a\circ d$. Hence, the relation $R_{p\cup q}$ witnesses the edge. (Thus, the family $(R_{p\cup q})_{p,q\in A_0}$ already gives $\mathcal D(\mathcal R_{\fB})$; we nevertheless keep the full binarisation to simplify the proof of Lemma~\ref{lem:identity-pairs}, where we use $R_{1\setminus\id}$.)

\begin{obs}\label{obs:root-colours}
Let $a,b\in A_0$ and $u\subseteq A_0$. Fix $r,x\in B$ with $\lambda(r,x)=a$. Then $R_u(a,b)$ holds if and only if there is a point $y\in B$ such that $\lambda(r,y)=b$ and $\lambda(x,y)\leq u$.
\end{obs}
\begin{proof}
Suppose $R_u(a,b)$ holds. By definition, there is a colour $c\leq u$ such that $(a,c,b)$ is allowed. By Observation~\ref{obs:realise-over}, we can realise this triple over the prescribed pair $(r,x)$, i.e., there exists a point $y \in B$ such that $\lambda(x,y)=c$ and $\lambda(r,y)=b$.

Conversely, given such a point $y \in B$, let $c := \lambda(x,y)$. Then $c\leq u$, and the points $r,x,y$ witness that $(a,c,b)$ is allowed; hence, $R_u(a,b)$ holds.
\end{proof}

We first consider invertible pairs of the form $\{\id,s\}$, where $s$ is a diversity colour. To apply Lemma~\ref{lem:two-point-nae}, we need a pp-formula defining the two endpoints of a given $s$-edge. The following lemma constructs such a formula from a path in $\mathcal D(\mathcal R_{\fB})$.

\begin{lemma}\label{lem:define-edge-endpoints}
Let $s$ be a diversity colour. If there is a path from $(s,\id)$ to $(\id,s)$ in $\mathcal D(\mathcal R_{\fB})$, then there is a pp-formula $\delta_s(o,d,r)$ over the signature of $\fB$ such that, for every pair $(o,d) \in s^{\fB}$ and every $r\in B$,
\begin{align*}
    \fB\models \delta_s(o,d,r)
    \quad\Longleftrightarrow\quad
    r=o \text{\quad or\quad} r=d.
\end{align*}
\end{lemma}
\begin{proof}
Choose a path
\begin{align*}
    (s,\id)=(a_0,b_0)\to(a_1,b_1)\to\cdots\to(a_m,b_m)=(\id,s).
\end{align*}
For each $0\leq i<m$, choose $u_i\subseteq A_0$ such that $R_{u_i}$ witnesses the edge $(a_i,b_i)\to(a_{i+1},b_{i+1})$. We claim that the pp-formula
\begin{align*}
    \delta_s(o,d,r) :=
    \exists z_1,\ldots,z_{m-1}\;
    \left(
        \bigwedge_{i=0}^{m}(a_i\cup b_i)(r,z_i)
        \;\land\;
        \bigwedge_{i=0}^{m-1}u_i(z_i,z_{i+1})
    \right),
\end{align*}
where we set $z_0 := o$ and $z_m := d$, defines the two endpoints of every $s$-edge $(o,d)$.

Suppose that $\delta_s(o,d,r)$ holds and $r\neq o$. The constraint $(a_0\cup b_0)(r,z_0)$ in $\delta_s$ gives $\lambda(r,o)\in\{a_0, b_0\} = \{s,\id\}$. Since $r\neq o$, we have $\lambda(r,z_0)=s=a_0$. We show that $\lambda(r,z_i)=a_i$ implies $\lambda(r,z_{i+1})=a_{i+1}$: Suppose towards a contradiction that $\lambda(r,z_{i+1})=b_{i+1}$; then $u_i(z_i,z_{i+1})$ and~Observation~\ref{obs:root-colours} would give $R_{u_i}(a_i,b_{i+1})$, contrary to the choice of $R_{u_i}$ as a witness of the edge $(a_i, b_i) \to (a_{i+1}, b_{i+1})$. Inductively, $\lambda(r,d)=a_m=\id$, so $r=d$.

Conversely, we have to show that $\delta_s(o,d,r)$ holds for $r \in \{o, d\}$. First, let $r=d$. Since $z_0=o$, we have $\lambda(r,z_0)=s=a_0$. Since $R_{u_i}(a_i,a_{i+1})$ holds at each step, Observation~\ref{obs:root-colours} lets us choose $z_{i+1}$ with $u_i(z_i,z_{i+1})$ and $\lambda(r,z_{i+1})=a_{i+1}$. The final point $z_m$ obtained by this construction satisfies $\lambda(r, z_m) = a_m = \id$, so indeed $z_m = r = d$, as required.

For $r=o$, start with $z_m=d$, so $\lambda(r,z_m)=s=b_m$. This time work backwards. By symmetry, $R_{u_i}(b_{i+1},b_i)$ holds, so~Observation~\ref{obs:root-colours} lets us choose $z_i$ with $u_i(z_{i+1},z_i)$ and $\lambda(r,z_i)=b_i$. Since $u_i^\fB$ is symmetric, the required constraint $u_i(z_i,z_{i+1})$ holds as well. The final point $z_0$ obtained by this construction satisfies $\lambda(r, z_0) = b_0 = \id$, so indeed $z_0 = r = o$, as required.
\end{proof}

\begin{lemma}\label{lem:identity-pairs}
Let $K$ be a strong component of $\mathcal D(\mathcal R_{\fB})$ such that $(\id,a), (a,\id) \in K$ for a diversity colour $a$. Suppose that $(a,a,a)$ is allowed or that $(a,u,v)$ is allowed for some distinct diversity colours $u,v$. Then $K$ contains an invertible pair of diversity colours such that the restriction of every polymorphism of $\fA_0^{(2)}$ to this pair is a projection, and $\fB$ pp-constructs $(\{0,1\}; \NAE)$.
\end{lemma}

\begin{proof}
The component $K$ is closed under exchanging coordinates (Section~\ref{sect:pair-digraph}). We first claim that there exists some diversity colour $b\neq a$ such that $(\id,b)\in K$. For this, first note that whenever $b\neq a$ is a diversity colour with $a\circ b\not\leq b$, we have
\begin{align*}
    (\id,a)\to(\id,b)\to(a,\id)
\end{align*}
by~\eqref{eq:pair-edge-witnesses}. Hence, since $(\id,a), (a, \id) \in K$, also $(\id, b) \in K$.

If $(a,u,v)$ is allowed for distinct diversity colours $u,v$, choose $b\in\{u,v\}$ different from $a$. Then $a\circ b$ contains the other colour from $\{u,v\}$, so $a\circ b\not\leq b$. By the observation above, this proves the claim in this case.

Next, suppose that $(a,a,a)$ is allowed and assume towards a contradiction that $(\id,a)$ is the only vertex in $K$ with first coordinate $\id$. Then $a\circ b\leq b$ for every diversity colour $b\neq a$ again by the preceding observation. Since $a\circ b\neq 0$ by Observation~\ref{obs:realise-over}, we obtain $a\circ b=b$, in particular $b \leq a \circ b$. Since also $a\leq a\circ a$, we get $d\leq a\circ d$ for every diversity colour $d$.

Now if $(a,\id)\to(c,d)$ for some $(c, d) \in K$, then $d\not\leq a\circ d$ by~\eqref{eq:pair-edge-witnesses}; hence $d=\id$ (since $d\leq a\circ d$ for every $d\neq \id$), so $(c, \id) \in K$. Since $K$ is closed under exchanging coordinates, also $(\id, c) \in K$, and thus $c = a$ since $(\id,a)$ is the only vertex in $K$ with first coordinate $\id$ by assumption. Thus $(c,d) = (a, \id)$, which means that no edge from $(a,\id)$ leads to a different vertex of $K$, contrary to the existence of a path from $(a,\id)$ to $(\id,a)$. This proves the claim that $(\id,b)\in K$ for some diversity colour $b \neq a$.

Fix a diversity colour $b\neq a$ with $(\id,b)\in K$. Since $a \neq b$, there exists a diversity colour $c$ such that $c\leq a\circ b$. If $c = b$, then $c \neq a$ since $a \neq b$. Since both $(\id,a)$ and $(\id,b)$ belong to $K$ and $c \leq b \circ a$ since $a\circ b=b\circ a$, we can interchange the roles of $a$ and $b$ if $c=b$. Thus, we can assume without loss of generality that $c\neq b$.

We claim that $\{a,b\}$ is invertible. By~\eqref{eq:pair-edge-witnesses},
\begin{align*}
    (\id,a)\to(a,b)\to(a,\id).
\end{align*}
For the first edge, $a \circ b \not\leq b$ since $c \leq a\circ b$ and $c\not\leq b$. For the second edge, $\id\leq a\circ a$ and $\id\not\leq a$, so $a \circ a \not\leq a$. Hence, since $(\id,a), (a, \id) \in K$, also $(a, b) \in K$, and $(b,a)\in K$ as well since $K$ is closed under exchanging coordinates.

We next show that $\fB$ pp-constructs $(\{0,1\}; \NAE)$. Since $K$ contains a path from $(a,\id)$ to $(\id,a)$, Lemma~\ref{lem:define-edge-endpoints} gives a pp-formula $\delta_a(o,d,x)$ such that for every $(o,d)\in a^{\fB}$ and every $x\in B$ we have
\begin{align*}
    \fB\models \delta_a(o,d,x)\quad\Longleftrightarrow\quad
    x=o \text{\quad or\quad} x=d.
\end{align*}
Since $(a,b,c)$ is allowed and $b\neq c$, the assumptions of Lemma~\ref{lem:two-point-nae} are satisfied (with $s = a$ and $b,c$ as the other two colours). Hence, $\fB$ pp-constructs $(\{0,1\}; \NAE)$.

It remains to show that every polymorphism of $\fA_0^{(2)}$ restricts to a projection on $\{a,b\}$. Since $(a,b),(\id,a)\in K$, it suffices by Lemma~\ref{lem:projection-criterion} to show that no ternary polymorphism of $\fA_0^{(2)}$ acts as majority or minority on $E:=\{\id,a\}$. In $\fA_0^{(2)}$ define the ternary relation $S$ by the pp-formula
\begin{align*}
    S(x,y,z)\quad:\Longleftrightarrow\quad
    \exists \gamma\;
    \bigl(R_{b\cup\id}(x,\gamma)\land R_{c\cup\id}(y,\gamma)
          \land R_{1\setminus\id}(z,\gamma)\bigr).
\end{align*}
We claim that
\begin{align*}
    E^3\setminus\{(\id,\id,\id),(a,a,a)\} \subseteq S \qquad\text{and}\qquad (\id,\id,\id) \notin S.
\end{align*}
For the first statement, let $x,y,z\in E$ be not all equal. If $x=y$, then $\{x,z\}=\{\id,a\}$, so $a \leq z \circ x$ and thus $R_a(z,x)$; in particular, $R_{1\setminus\id}(z,x)$. Since also $R_\id(x,x)$ holds, $\gamma := x$ witnesses that $S(x,y,z)$.

Now assume that $x\neq y$. If $(x,y)=(\id,a)$, take $\gamma := b$; then $R_b(\id,b)$ holds, and $R_c(a,b)$ holds since $(a,b,c)$ is allowed. Moreover, $R_b(\id, b)$ and $R_c(a, b)$ imply $R_{1\setminus\id}(z, b)$ since $z \in \{x,y\} = \{a, \id\}$ and $b,c \leq 1\setminus\id$. If $(x,y)=(a,\id)$, then an analogous argument shows that $\gamma := c$ witnesses $S(x,y,z)$. This proves the first inclusion.

Now suppose towards a contradiction that $(\id,\id,\id)\in S$, and let $\gamma$ be a witness. Since $R_\ell(\id,\gamma)$ holds exactly when $\gamma\leq\ell$, the first two conjuncts give $\gamma\leq(b\cup\id)\cap(c\cup\id)=\id$, whereas the third gives $\gamma\leq 1\setminus\id$, a contradiction.

So assume towards a contradiction that $f$ is a ternary polymorphism of $\fA_0^{(2)}$ that acts as majority or minority on $E$. Then $f$ preserves $S$ since $S$ has a pp-definition in $\fA_0^{(2)}$. If $f$ acts as minority on $E$, apply it to $(\id, a, a)$, $(a, \id, a)$, $(a, a, \id) \in S$, and if $f$ acts as majority on $E$, apply it to $(a, \id, \id)$, $(\id, a, \id)$, $(\id, \id, a) \in S$; in both cases, we get $S(\id, \id, \id)$, a contradiction.
\end{proof}

\subsection{Squares of colours and the minimum polymorphism}
We will show that if there is no invertible pair, then the minimum of some linear order on $A_0$ is a polymorphism of $\fA_0$. We first prove an auxiliary lemma under the weaker assumption that no invertible pair contains $\id$.

\begin{lemma}\label{lem:all-one-square-bound}
Suppose no invertible pair in $\mathcal D(\mathcal R_{\fB})$ contains $\id$. Then every monochromatic triple is allowed. Let $h$ be the operation from Lemma~\ref{lem:pair-operation}. For each colour $c$, both $h(c,-)$ and $h(-,c)$ preserve every $R_u$. For all colours $a,b$, we have
\begin{align}\label{eq:all-one-product-bound}
    a^2\cup b^2\cup(a\circ b)\leq h(a,b)^2.
\end{align}
In particular, the colour squares form a chain.
\end{lemma}
\begin{proof}
If $(a,a,a)$ were forbidden, then $R_a$ witnesses $(a, \id)\to(\id, a)$. Since $(\id, a)\to (a, \id)$ is trivially witnessed by $R_a$, we would obtain that $\{\id, a\}$ is invertible, contrary to our assumption.

By~\eqref{eq:binary-transfer}, $h$ preserves $\Cy$. Let $z$ be a diversity colour. Since $\{\id,z\}$ is not invertible, $h(\id,z)=h(z,\id)$ by Lemma~\ref{lem:pair-operation}. If $h(\id,z)=\id$, then applying $h$ to $(\id,z),(z,\id)\in R_z$ gives $(\id,\id)\in R_z$, a contradiction. Hence $h(\id,z)=h(z,\id)=z$ by conservativity. This also holds for $z=\id$.

Let $c$ be an arbitrary colour. If $R_z(x,y)$ for a colour $z$, apply $h$ to the allowed triples $(x,y,z)$ and $(c,c,\id)$ in either order. Since $h(z,\id)=h(\id,z)=z$, we get that $(h(x,c),h(y,c),z)$ and $(h(c,x),h(c,y),z)$ are allowed, so $R_z(h(x,c),h(y,c))$ and $R_z(h(c,x),h(c,y))$ hold. Hence, $h(-,c)$ and $h(c,-)$ preserve every $R_z$, and therefore also every $R_u$, since $R_u$ is the union of the sets $R_z$ over all colours $z\leq u$.

To prove~\eqref{eq:all-one-product-bound}, first suppose that $h(a,b)=a$. If $c,d\in A_0$ satisfy $c \leq b\circ b$ and $d \leq a \circ b$, then applying $h$ to $(\id, a, a)$, $(c,b,b)$ yields $(c,a,a)$ and applying $h$ to $(\id, a, a)$, $(d,a,b)$ yields $(d,a,a)$, since $h(\id,c)=c$ and $h(\id,d)=d$. Hence,
\begin{align*}
    b^2\cup(a\circ b)\leq a^2.
\end{align*}

Finally, suppose that $h(a,b) = b$. If $c,d\in A_0$ satisfy $c \leq a\circ a$ and $d \leq a \circ b$, then applying $h$ to $(c,a,a)$, $(\id, b, b)$ yields $(c,b,b)$ and applying $h$ to $(d,a,b)$, $(\id, b, b)$ yields $(d,b,b)$. Hence,
\begin{align*}
    a^2\cup(a\circ b)\leq b^2.
\end{align*}
Since $h$ is conservative, these two cases prove~\eqref{eq:all-one-product-bound}. In particular, either $b^2\leq a^2$ or $a^2\leq b^2$, so the squares of the colours form a chain.
\end{proof}

\begin{lemma}\label{lem:atom-min}
If $\fA_0$ has a commutative binary polymorphism $f$, then the minimum with respect to some linear order on $A_0$ is a polymorphism of $\fA_0$.
\end{lemma}
\begin{proof}
By~\eqref{eq:binary-transfer}, $f$ is also a commutative polymorphism of $\fA_0^{(2)}$; hence, by Lemma~\ref{lem:pair-operation}, there are no invertible pairs. The operation $h$ from that lemma is therefore commutative.

For every $u\subseteq A_0$, the relation $R_{\id\cup u}$ is reflexive, symmetric, and preserved by $h$. By Lemma~\ref{lem:common-min-tolerances}, there is a linear order on $A_0$ whose minimum $m$ preserves all these relations and respects the order of the strong components of the tournament of $h$.

For every edge $p\to q$ of the tournament corresponding to $h$, we have $h(p,q)=p$, so~\eqref{eq:all-one-product-bound} gives $q^2\leq p^2$. Thus the squares can only decrease along a directed path. If $b^2<a^2$, then $a \to b$, and there is no directed path from $b$ to $a$. Hence $a$ and $b$ lie in distinct strong components. By Lemma~\ref{lem:common-min-tolerances}, the chosen order respects the edge $a\to b$, so $m(a,b)=a$. By~\eqref{eq:all-one-product-bound}, we have that $b^2 < a^2$ implies $h(a,b)^2 = a^2$, i.e., $h$ selects the colour with larger square whenever the squares differ. Thus
\begin{align*}
    m(a,b)^2=h(a,b)^2
\end{align*}
for all colours $a,b$. Indeed, if $a^2 \neq b^2$, both operations select the colour with the larger square, and if $a^2 = b^2$, the equality follows from conservativity.

It remains to show that $m$ preserves $R_u$ for every $u\subseteq A_0$. Let $(a,b),(c,d)\in R_u$; then in particular $(a,b),(c,d)\in R_{u \cup \id}$, so applying $m$ coordinatewise gives $(m(a,c), m(b,d)) \in R_{u\cup\id}$, since $m$ preserves $R_{u\cup\id}$. Since $m$ is symmetric, we can interchange $(a,b)$ and $(c,d)$ if necessary, so assume without loss of generality that $m(a,c)=a$. If $m(a,c) \neq m(b,d)$, then $(m(a,c), m(b,d)) \in R_u$ and we are done.

So suppose that $m(b,d)=m(a,c)=a$, i.e., $a$ is the minimum of $\{b,d\}$; then, in particular, $a$ is the minimum of $\{a,b\}$, i.e., $m(a,b)=a$. So~\eqref{eq:all-one-product-bound} gives
\begin{align*}
    a\circ b\leq h(a,b)^2=m(a,b)^2=a^2.
\end{align*}
Hence $0\neq u\cap(a\circ b)\leq u\cap a^2$, so $(a,a)\in R_u$. Thus $m\in\Pol^{(2)}(\fA_0^{(2)})=\Pol^{(2)}(\fA_0)$.
\end{proof}

\subsection{Invertible pairs of colours with the same square}
Throughout this subsection, we assume that no invertible pair contains $\id$. Recall from Lemma~\ref{lem:all-one-square-bound} that every monochromatic triple is then allowed, i.e., $p\leq p^2$ for every colour $p$. We will show that if there is an invertible pair, then $\fB$ pp-constructs $(\{0,1\};\NAE)$.

\begin{lemma}\label{lem:square-level-projections}
Suppose that no invertible pair contains $\id$, and let $K$ be a strong component of $\mathcal D(\mathcal R_{\fB})$ containing an invertible pair. Then there is an $s\subseteq A_0$ such that $a^2=b^2=s$ for every $(a,b)\in K$. Let $X := \{x\in A_0\mid x^2=s\}$. For every $(x,y)\in K$, each polymorphism of $\fA_0^{(2)}|_X$ restricts to a projection on $\{x,y\}$, and $\fA_0^{(2)}|_X$ pp-defines $\NAE_{\{x,y\}}$.
\end{lemma}
\begin{proof}
Let $h$ be the operation from Lemma~\ref{lem:pair-operation}. By Section~\ref{sect:pair-digraph}, $\{a,b\}$ is invertible for every $(a,b)\in K$, so $h(a,b)=b$ and $h(b,a)=a$. Applying~\eqref{eq:all-one-product-bound} in both orders gives $a^2=b^2$.

Let $(a,b)\to(c,d)$ be an edge in $K$. Then there exists some $u\subseteq A_0$ such that $R_u(b,d)$ and $\neg R_u(a,d)$. By Lemma~\ref{lem:all-one-square-bound}, $h(-,a)$ preserves $R_u$; since $h(b,a)=a$, applying $h(-,a)$ to $(b,d)$ gives $R_u(a,h(d,a))$. Hence, since $\neg R_u(a,d)$ and $h$ is conservative, $h(d,a)=a$. Thus, $d^2\leq a^2$ by~\eqref{eq:all-one-product-bound}, so $c^2=d^2\leq a^2=b^2$ for each edge $(a,b)\to(c,d)$ in $K$. Inductively, this also holds whenever $(a,b)\rightsquigarrow (c,d)$, and since $K$ is strongly connected, there is an $s\subseteq A_0$ such that $a^2=b^2=s$ for every $(a,b)\in K$. Let $X := \{x\in A_0\mid x^2=s\}$.

Consider the family $\mathcal C := \{R_p|_X\colon p\in A_0,\ p^2<s\}$. For all $p\in A_0$ with $p^2<s$ and all $x\in X$, it holds that $p\leq p^2<s=x^2$ and thus $R_p(x,x)$; hence, every relation in $\mathcal C$ is reflexive. We claim that $\mathcal C$ is a chain. Let $p,q$ be colours with $p^2,q^2<s$. Since $h(p,q)\in\{p,q\}$, it suffices to show that
\begin{align*}
    R_p|_X\cup R_q|_X=R_{h(p,q)}|_X.
\end{align*}
Let $x,y\in X$. By~\eqref{eq:binary-transfer}, $h$ preserves the set of allowed triples. If $R_p(x,y)$ holds, apply $h$ to the allowed triples $(p,x,y)$ and $(q,q,q)$; if $R_q(x,y)$ holds, apply $h$ to $(p,p,p)$ and $(q,x,y)$. By~\eqref{eq:all-one-product-bound} and since $p^2, q^2 < s = x^2$, we get $h(x,q)=h(p,x)=x$ and $h(y,q)=h(p,y)=y$. Both applications therefore give $(h(p,q),x,y)$ and hence $R_{h(p,q)}(x,y)$, which proves the claim.

If every edge in $K$ is also an edge in $\mathcal D(\mathcal C)$, choose any $(x,y)\in K$. Then the paths between $(x,y)$ and $(y,x)$ are present in that digraph, and hence $\{x,y\}$ is invertible in $\mathcal D(\mathcal C)$. Since $\mathcal C$ is a chain, Proposition~\ref{prop:inverse-projects} gives both assertions for $\{x,y\}$, since $\fA_0^{(2)}|_X$ contains $\mathcal C$ and all unary relations on $X$.

Otherwise choose an edge $(a,b)\to(c,d)$ in $K$ which is not an edge in $\mathcal D(\mathcal C)$, and let $R_u$ be the witness of the edge in $\mathcal D(\mathcal R_{\fB})$. Since $x^2 = y^2 = s$ for all $x,y\in X$, it follows from~\eqref{eq:all-one-product-bound} that $x\circ y\leq s$. Thus, for all $u' \leq u$, if $u' \leq x \circ y$, then $u' \leq s$, so $R_u(x,y)$ implies $R_{u \cap s}(x,y)$. Conversely, $R_{u \cap s}(x,y)$ implies $R_u(x,y)$ trivially, so we can assume without loss of generality that $u \leq s$ (replace $u$ by $u\cap s$ otherwise).

Now $0<u\leq s = x^2$ and thus $R_u(x,x)$ for all $x \in X$, so $R_u|_X$ is reflexive. Since $R_u(a,c)$, $R_u(b,d)$, and $\neg R_u(a,d)$, the loops $(a,a)$ and $(d,d)$ give
\begin{align*}
    (a,b)\to(a,d)\to(c,d)
\end{align*}
in $\mathcal D(\mathcal R_{\fB})$, omitting repeated vertices; since $K$ is a strong component, this implies $(a,d)\in K$.

If every colour $w\leq u$ satisfied $w^2<s$, then $R_w|_X$ would belong to $\mathcal C$ for every colour $w \leq u$, so $R_u|_X$ would be the union of a nonempty subfamily of $\mathcal C$. Since $\mathcal C$ is a chain, this would imply $R_u|_X = R_{w^*}|_X$ for some colour $w^* \leq u$, and hence $R_{w^*}|_X$ would witness the edge $(a,b)\to (c,d)$ in $\mathcal D(\mathcal C)$, contradicting our assumption.

Thus there is a colour $w\leq u$ with $w^2\not<s$. Since $w\leq u\leq s=d^2$, the triple $(d,d,w)$ is allowed. Since $d\leq d^2=s=a^2$, the triple $(a,d,a)$ is also allowed. On the other hand, $\neg R_u(a,d)$ gives $u\cap(a\circ d)=0$. From $w\leq u$, it follows that also $w\cap(a\circ d)=0$; hence, $(a,d,w)$ is forbidden.

Since $(a,d)\in K$, we have $h(d,a)=a$. By~\eqref{eq:binary-transfer}, $h$ preserves $\Cy$. Applying $h$ coordinatewise to $(d,d,w)$ and $(a,d,a)$ therefore gives $(h(d,a),h(d,d),h(w,a))=(a,d,h(w,a))\in\Cy$. Since $(a,d,w)$ is forbidden, this implies $h(w,a)\neq w$, so $h(w,a)=a$ by conservativity. Hence,~\eqref{eq:all-one-product-bound} gives
\begin{align*}
    w^2\leq h(w,a)^2=a^2=s.
\end{align*}
Since $w^2\not<s$, this implies $w^2=s$, so $w\in X$.

For all $i,j\in \{a,d,w\}$ we have $j\leq s=i^2$, so every triple in $\{a,d,w\}^3$ with a repeated entry is allowed. Since $(a,d,w)$ is forbidden, the colours $a,d,w$ are pairwise distinct. By symmetry of $\Cy$, every permutation of $(a,d,w)$ is forbidden. Thus, for $x,y,z\in\{a,d,w\}$, we have
\begin{align}\label{eq:R_zxy_for_adw}
    R_z(x,y) \iff x=y \lor x=z \lor y=z.
\end{align}

Suppose that a ternary polymorphism $f$ of $\fA_0^{(2)}|_X$ acts as majority or minority on $\{a,d\}$, and let $v := (a,d,w)$. By conservativity, $f(v)\in\{a,d,w\}$. By~\eqref{eq:R_zxy_for_adw}, the tuple $v$ is coordinatewise $R_w$-related to both $(a,d,a)$ and $(a,d,d)$. Regardless of whether $f$ acts as majority or minority on $\{a,d\}$, the images of $(a,d,a)$ and $(a,d,d)$ under $f$ are $a$ and $d$ in some order; hence, $R_w(f(v),a)$ and $R_w(f(v), d)$, and therefore $f(v)=w$ again by~\eqref{eq:R_zxy_for_adw}.

By~\eqref{eq:R_zxy_for_adw}, the tuple $v$ is also coordinatewise $R_d$-related to both $(a,a,d)$ and $(a,d,d)$. Again, either $f(a,a,d) = a$ or $f(a,d,d) = a$; thus, in each case, $R_d(f(v),a)$, so $R_d(w,a)$, contrary to~\eqref{eq:R_zxy_for_adw}.

Now let $(x,y)\in K$ be arbitrary. Since $(x,y)$, $(y,x)$, and $(a,d)$ belong to $K$, each of these pairs can reach the other two by paths in $K$. Every edge in $K$ witnessed by $R_u$ is still witnessed by $R_u|_X$, since all entries of pairs in $K$ lie in $X$. Hence, these three pairs still lie in the same strong component of $\mathcal D(\mathcal R_{\fB}|_X)$. In particular, $\{x,y\}$ is invertible in this digraph.

Apply Lemma~\ref{lem:projection-criterion} to the family $\mathcal R_{\fB}|_X$ on $X$ and the pair $\{x,y\}$. By its first assertion, a ternary polymorphism of $\fA_0^{(2)}|_X$ acting as majority on $\{x,y\}$ would also act as majority on $\{a,d\}$, and the same holds for minority. Since we have excluded both possibilities on $\{a,d\}$, no ternary polymorphism of $\fA_0^{(2)}|_X$ acts as majority or minority on $\{x,y\}$. The second assertion of the lemma therefore gives that every polymorphism of $\fA_0^{(2)}|_X$ restricts to a projection on $\{x,y\}$ and that $\fA_0^{(2)}|_X$ pp-defines $\NAE_{\{x,y\}}$.
\end{proof}

\begin{lemma}\label{lem:square-level-pp}
Suppose no invertible pair in $\mathcal D(\mathcal R_{\fB})$ contains $\id$. Let $X\subseteq A_0$ contain at least two colours, and suppose that there is an $s\subseteq A_0$ such that $r^2=s$ for every $r\in X$. Then $\fB$ pp-constructs $\fA_0^{(2)}|_X$.
\end{lemma}
\begin{proof}
Fix a point $o\in B$. For each $r\in X$, let $Y_r := \{x\in B\mid\lambda(o,x)=r\}$; each $Y_r$ is nonempty by Observation~\ref{obs:realise-over}. We will represent $r$ by a pair $(o,x_r)$ with $x_r\in Y_r$.

Let $h$ be the operation from Lemma~\ref{lem:pair-operation}. For $r,t\in X$,~\eqref{eq:all-one-product-bound} gives $r\circ t\leq h(r,t)^2$. Since $h$ is conservative and $r^2=t^2=s$, we have $h(r,t)^2=s$, so $r\circ t\leq s$. In particular, if $x\in Y_r$ and $y\in Y_t$, then $\lambda(x,y) \leq s$ since $\lambda(x,y) \in r \circ t$. Also, $\id\leq s$ since $\id\leq r^2$ for every colour $r$. Since $r\leq r^2=s$ for every $r\in X$ and $|X|\geq 2$, we have $s>\id$, in particular $\id\notin X$.

\smallskip
\noindent\emph{Choosing the representatives.} To choose a point $x_r\in Y_r$ for each $r\in X$, we first construct an edge-coloured forest on $X$. Choose a linear order on the colours in $A_0$ such that $p$ precedes $q$ whenever $p^2<q^2$; such an order exists by Lemma~\ref{lem:all-one-square-bound}. Initially, the forest has no edges. For each colour $p$ in this order, consider all unordered pairs of distinct $r,t\in X$ with $R_p(r,t)$. When considering a pair $\{r,t\}$, add the edge $\{r,t\}$ of colour $p$ if $r$ and $t$ lie in different components of the current forest.

If $R_p(r,t)$ holds, then the forest obtained at this stage contains a path from $r$ to $t$. Every edge on this path was added for $p$ or for an earlier colour $q$, so every edge colour $q$ on the path satisfies $q^2\leq p^2$.

The final forest is a tree: For any distinct $r,t\in X$, we have $r\circ t\neq 0$, so there exists a colour $q$ such that $R_q(r,t)$; thus, $r$ and $t$ are connected after the edges for $q$ have been added. Choose a root of this tree and consider its vertices in order of increasing distance from the root. If $r$ is the root, choose $x_r\in Y_r$ arbitrarily. Otherwise, let $t$ be the parent of $r$ and let $q$ be the colour of $\{t,r\}$. Since $x_t$ has already been chosen and $R_q(t,r)$ holds, applying Observation~\ref{obs:root-colours} to $(o,x_t)$ gives a point $x_r\in Y_r$ with $\lambda(x_t,x_r)=q$.

\smallskip
\noindent\emph{The pp-power.} We define a structure $\mathfrak P$ on $B^2$ with the same signature as $\fA_0^{(2)}|_X$.

For each unary predicate $L\subseteq X$, define the corresponding unary predicate $L'$ of $\mathfrak P$ by
\begin{align*}
    (p,x)\in L'
    \quad:\Longleftrightarrow\quad \lambda(p,x)\in L
    \quad\Longleftrightarrow\quad L(p,x).
\end{align*}
Since $L\subseteq X\subseteq A_0$, $L(p,x)$ is an atomic formula in the signature of $\fB$, so $\fB$ pp-defines $L'$.

For each $u\subseteq A_0$, we now define the binary relation $R'_u$ of $\mathfrak P$ corresponding to $R_u|_X$. Let $N := 2|X|+2$. For each $c\in X$, let
\begin{align*}
    I_c := \{c\}\cup\{e\in X\mid \neg R_u(c,e)\}.
\end{align*}
We write $\varphi_{u,c}(p,x,y)$ for the following pp-formula, where $z_0 := x$ and $z_N := y$:
\begin{align*}
    \varphi_{u,c}(p,x,y) := \exists z_1,\ldots,z_{N-1}\;
    \biggl(
        \bigwedge_{i=1}^{N} u(z_{i-1},z_i)
        \;\land\;
        \bigwedge_{i=1}^{N-1} \bigl(\lambda(p,z_i)\in I_c\bigr)
    \biggr).
\end{align*}
In other words, $\varphi_{u,c}(p,x,y)$ requires a $u$-walk from $x$ to $y$ of length $N$ whose internal vertices have colours in $I_c$ to $p$. For fixed $u$ and $c$, the set $I_c$ is a subset of $X$, so the condition $\lambda(p,z_i)\in I_c$ is expressed by the atomic formula $I_c(p,z_i)$ in the signature of $\fB$.

For $(p,x),(p',y)\in B^2$, define
\begin{align*}
    R'_u\bigl((p,x),(p',y)\bigr)
    \quad:\Longleftrightarrow\quad
    p=p' \;\land\; \lambda(p,x)\in X
          \;\land\; \lambda(p,y)\in X
    \;\land\; \bigwedge_{c\in X}\varphi_{u,c}(p,x,y).
\end{align*}
Renaming bound variables and putting the quantifiers to the front gives a pp-definition of $R'_u$ in $\fB$.

\smallskip
\noindent\emph{A homomorphism from the pp-power to $\fA_0^{(2)}|_X$.} Choose an arbitrary element $x_0 \in X$ and define $\pi\colon B^2\to X$ by
\begin{align*}
    \pi(p, x) :=
    \begin{cases}
        \lambda(p,x) \quad&\text{if }\lambda(p,x) \in X,\\
        x_0 \quad&\text{else}.
    \end{cases}
\end{align*}
If $(p,x)\in L'$, then $\pi(p,x)=\lambda(p,x)\in L$, so $\pi$ maps $L'$ into $L$ for every $L\subseteq X$.

To show that $\pi$ maps every pair in $R'_u$ to a pair in $R_u|_X$, suppose that $R'_u((p,x),(p',y))$. Then $p=p'$, and both $\lambda(p,x)$ and $\lambda(p,y)$ are elements of $X$. Consider elements $z_0,\ldots,z_N$ witnessing $\varphi_{u,c}(p,x,y)$ for $c := \lambda(p,x)$. We inductively show that $\lambda(p,z_i)=c$ for $i \in \{0, \ldots, {N-1}\}$: For $i=0$, this holds since $z_0=x$. If $\lambda(p,z_{i-1})=c$ and $1\leq i<N$, then $\lambda(p,z_i)$ belongs to $I_c$. From $u(z_{i-1},z_i)$ we get $R_u(c,\lambda(p,z_i))$, and thus $\lambda(p,z_i)=c$ by the definition of $I_c$. Therefore, since $u(z_{N-1},y)$, we obtain $R_u(c,\lambda(p,y))$. Because $c=\pi(p,x)$ and $\lambda(p,y)=\pi(p',y)$, this means $R_u(\pi(p,x), \pi(p',y))$, as required.

\smallskip
\noindent\emph{A homomorphism from $\fA_0^{(2)}|_X$ to the pp-power.} Define $\iota\colon X\to B^2$ by
\begin{align*}
    \iota(r) := (o,x_r),
\end{align*}
using the representatives $x_r$ for $r \in X$ chosen above. For every $r\in L\subseteq X$, we have $\lambda(o,x_r)=r\in L$, so $\iota(r)\in L'$.

Let $r,t \in X$ be such that $(r,t) \in R_u|_X$; we have to show $R_u'((o, x_r), (o, x_t))$. Since the pairs $(o, x_r)$ and $(o, x_t)$ have the same first coordinate, and their colours $\lambda(o, x_r) = r$ and $\lambda(o, x_t) = t$ are contained in $X$, it suffices to show that $\varphi_{u,c}(o, x_r, x_t)$ holds for every $c \in X$. So fix a colour $c \in X$.

Since $R_u(r,t)$ and $r \circ t \leq s$, there exists a colour $b$ such that $b \leq u \cap (r\circ t) \leq s$. Hence, for every $e \in X$, we get $b \leq u \cap e^2$ since $s = e^2$; in particular, $R_u(e,e)$ holds for every $e \in X$.

We claim that there exists a colour $w\in I_c$ such that $R_u(r,w)$ and $R_u(w,t)$: If $r \in I_c$, then $w := r$ is a suitable choice since $R_u(r,r)$ and $R_u(r,t)$ hold; likewise, if $t \in I_c$, we can take $w := t$. If, however, $r, t \notin I_c$, then $R_u(r,c)$ and $R_u(c,t)$ hold by the definition of $I_c$ and the symmetry of $R_u$, so we can take $w := c$ in this case, which proves the claim.

By Observation~\ref{obs:root-colours}, there exists a point $y \in Y_w$ such that $u(x_r, y)$, since $\lambda(o, x_r) = r$ and $R_u(r,w)$ hold. Similarly, we get a point $z \in Y_w$ such that $u(z, x_t)$, because $\lambda(o, x_t) = t$ and $R_u(w, t)$ hold.

Since $R_b(r,t)$ holds, the forest obtained after adding the edges for $b$ contains a path from $r$ to $t$ on which every edge colour $q$ satisfies $q^2\leq b^2$, and thus $q \leq b^2$ (recall that $q \leq q^2$ by Lemma~\ref{lem:all-one-square-bound}). The length $\ell$ of this path is at most $|X|-1$. (For $r=t$ take the path of length zero.) By the choice of the representatives, the same edge colours occur on the corresponding path from $x_r$ to $x_t$.

Consider the walk from $y$ to $z$ that first takes the $u$-step from $y$ to $x_r$, then follows the path from $x_r$ to $x_t$, and finally takes the $u$-step from $x_t$ to $z$. Let $D$ be the set of vertices of this walk. We want to obtain a walk from $y$ to $z$ whose vertices lie in $Y_w$.

The endpoints $y,z$ lie in $Y_w$ with $w\in X$, and each vertex on the path from $x_r$ to $x_t$ is a representative $x_e\in Y_e$ for some $e\in X$. Thus, for any $v,v'\in D$, for $e := \lambda(o,v)$ and $e' := \lambda(o,v')$, we have $\lambda(v,v')\leq e\circ e'\leq s=w^2$.

Extend the colouring induced by $\fB$ on $D$ to $D\cup\{o'\}$, where $o'$ is a new vertex, by colouring each edge from $o'$ to a vertex of $D$ by $w$. Every triangle containing $o'$ is allowed since the colour of its third edge lies below $w^2$; hence, by Observation~\ref{obs:realise-over}, we can embed this colouring in $\fB$ while sending $o'$ to $o$ and fixing $y$ and $z$, since $\lambda(o,y)=\lambda(o,z)=w$; denote this embedding by $f$. The image of the walk lies in $Y_w$, and its first and last steps still belong to $u^{\fB}$.

We now replace each of the remaining $\ell$ steps by two steps of colour $b$. Let $v_0,v_2$ be the endpoints of one of these $\ell$ steps, and let $q := \lambda(v_0,v_2)$; we claim that there exists a point $v_1\in Y_w$ such that $\lambda(v_0,v_1)=\lambda(v_1,v_2)=b$. The triangles on $o,v_0,v_1$ and $o,v_2,v_1$ are allowed since $v_0,v_2\in Y_w$ and $b\leq s=w^2$, and the triangle on $v_0,v_1,v_2$ is allowed since $\lambda(v_0,v_2)=q\leq b^2$; hence, a point $v_1$ as claimed exists by Observation~\ref{obs:realise-over}. Since $b\leq u$, replacing each of the $\ell$ steps in this way gives a $u$-walk in $Y_w$ from $y$ to $z$ with length $2\ell+2$.

Adding the original steps from $x_r$ to $y$ and from $z$ to $x_t$ now gives a $u$-walk
\begin{align*}
    x_r &\xrightarrow{u} y
         \xrightarrow{u} f(x_r)
         \mathrel{\overset{2\ell\text{ steps of colour }b}{\leadsto}} f(x_t)
         \xrightarrow{u} z
         \xrightarrow{u} x_t
\end{align*}
of length $2\ell+4$ whose internal vertices all lie in $Y_w$. Since $2\ell+4\leq N=2|X|+2$ and both lengths are even, we can traverse an edge between two internal vertices back and forth until the walk has length exactly $N$. As $w\in I_c$, this walk witnesses $\varphi_{u,c}(o,x_r,x_t)$. This holds for every $c\in X$, so $R'_u((o,x_r),(o,x_t))$, which finishes the proof.
\end{proof}

\subsection{The algebraic dichotomy}\label{sect:main-proof}
We will now prove that if two distinct diversity colours form an invertible pair, then $\fB$ pp-constructs $(\{0,1\};\NAE)$, and that otherwise path consistency solves $\CSP(\fB)$. We analyse the complexity of $\CSP(\fB)$ in the latter case in greater detail in the next section.

\begin{thm}[Algebraic form of the dichotomy]\label{thm:main}
Let $\fB$ be $3$-bounded and $3$-homogeneous on a nonempty domain $B$. Suppose that its basic relations are precisely the unions of a finite partition of $B^2$ into symmetric binary relations, one of which is equality. Let $\fA_0$ be the colour structure of $\fB$. Then exactly one of the following holds.
\begin{enumerate}
    \item There is an invertible pair $E$ of distinct diversity colours in $\mathcal D(\mathcal R_{\fB})$ such that every polymorphism of $\fA_0$ restricts to a projection on $E$. The structure $\fB$ pp-constructs $(\{0,1\}; \NAE)$, and $\CSP(\fB)$ is $\NP$-complete.
    \item No two distinct diversity colours form an invertible pair in $\mathcal D(\mathcal R_{\fB})$. Path consistency solves $\CSP(\fB)$, and $\fA_0$ has a symmetric ternary WNU polymorphism. If $\fB$ is countable and homogeneous, it admits a ternary pseudo weak near-unanimity polymorphism.
\end{enumerate}
\end{thm}
\begin{proof}
We have $\CSP(\fB)\in\NP$ by Lemma~\ref{lem:atomic-refinement}. Whenever $\fB$ pp-constructs $(\{0,1\}; \NAE)$, Proposition~\ref{prop:pp-interpretation-implies-logspace-reducible} implies that $\CSP(\fB)$ is $\NP$-complete. We distinguish two cases.

\emph{Case~1: No invertible pair contains $\id$.} If there is no invertible pair at all, then Lemma~\ref{lem:pair-operation} applied to $\mathcal R_{\fB}$ gives a commutative binary polymorphism $h$ of the binarisation $\fA_0^{(2)}$. By~\eqref{eq:binary-transfer}, $h$ is also a polymorphism of $\fA_0$. Hence, by Lemma~\ref{lem:atom-min}, the minimum $m$ of some linear order on $A_0$ is a polymorphism of $\fA_0$, so path consistency solves $\CSP(\fB)$ by Lemma~\ref{lem:min-pc}. The ternary minimum operation $(x,y,z)\mapsto m(m(x,y),z)$ is a symmetric ternary WNU polymorphism of $\fA_0$.

If there exists, however, an invertible pair $E=\{a,b\}$, then $a$ and $b$ are distinct diversity colours. Lemma~\ref{lem:square-level-projections}, applied to the strong component of $(a,b)$ in $\mathcal D(\mathcal R_{\fB})$, gives a set $X\supseteq E$ of colours with the same square. Every polymorphism of $\fA_0^{(2)}|_X$ restricts to a projection on $E$. Let $f\in\Pol(\fA_0)$. By~\eqref{eq:binary-transfer} and conservativity, $f|_X$ is a polymorphism of $\fA_0^{(2)}|_X$; hence, $f|_E$ is a projection. Moreover, $\fA_0^{(2)}|_X$ pp-defines the relation $\NAE_E$ and hence pp-constructs $(E; \NAE_E)$, which is isomorphic to $(\{0,1\}; \NAE)$. By Lemma~\ref{lem:square-level-pp}, $\fB$ pp-constructs $\fA_0^{(2)}|_X$, so it pp-constructs $(\{0,1\}; \NAE)$ by the transitivity of pp-constructions.

\emph{Case~2: There exists an invertible pair that contains $\id$.} We distinguish two subcases. First, suppose that there exists an invertible pair $\{\id,a\}$ such that either $(a,a,a)$ is allowed or $(a,u,v)$ is allowed for some distinct diversity colours $u,v$. By Lemma~\ref{lem:identity-pairs}, applied to the strong component containing $(\id,a)$ and $(a,\id)$, we get that $\fB$ pp-constructs $(\{0,1\}; \NAE)$, and an invertible pair $E$ of distinct diversity colours such that every polymorphism of $\fA_0^{(2)}$ restricts to a projection on $E$. By~\eqref{eq:binary-transfer}, every polymorphism of $\fA_0$ restricts to a projection on $E$.

It remains to consider the case in which no invertible pair containing $\id$ satisfies these hypotheses. Let $\{\id,a\}$ be an invertible pair. Then $(a,a,a)$ is forbidden, and $u=v$ for every allowed triple $(a,u,v)$ with $u,v\neq\id$. Let $e:=(\id\cup a)^\fB$. By Lemma~\ref{lem:matching-lift}\,(i), the quotient $\fC:=\fB/e$ is $3$-bounded and $3$-homogeneous, and $\fB$ pp-constructs $\fC$.

Let $\fC_0$ be the colour structure of $\fC$; its domain is $C_0:=A_0\setminus\{a\}$. By Lemma~\ref{lem:matching-lift}\,(i), we have $\Cy^{\fC_0}=\Cy^{\fA_0} {\cap C_0^3}$. Since every polymorphism of $\fA_0$ is conservative and preserves $\Cy^{\fA_0}$, its restriction to $C_0$ is a polymorphism of $\fC_0$.

Moreover, for each $u\subseteq C_0$, the binary relation of $\fC_0^{(2)}$ corresponding to $u$ is $R_u|_{C_0}$, so $\mathcal R_{\fC}=\{R_u|_{C_0}\colon u\subseteq C_0\}$. Thus, if $R_u|_{C_0}$ witnesses an edge in $\mathcal D(\mathcal R_{\fC})$, then $R_u$ witnesses the same edge in $\mathcal D(\mathcal R_{\fB})$. In particular, every pair of colours that is invertible in $\mathcal D(\mathcal R_{\fC})$ is also invertible in $\mathcal D(\mathcal R_{\fB})$.

Note that no invertible pair in $\mathcal D(\mathcal R_{\fC})$ contains $\id$: If $\{\id,b\}$ were invertible in $\mathcal D(\mathcal R_{\fC})$, then it would also be invertible in $\mathcal D(\mathcal R_{\fB})$; by Lemma~\ref{lem:matching-lift}\,(i), $(b,b,a)$ is allowed in $\fB$, i.e., $(b,u,v)$ is allowed for the distinct diversity colours $u=b$ and $v=a$, contrary to our assumption. Thus, Case~1 applies to $\fC$.

If $\mathcal D(\mathcal R_{\fC})$ has an invertible pair, Case~1 gives an invertible pair $E$ of distinct diversity colours on which every polymorphism of $\fC_0$ restricts to a projection. Then $E$ is also invertible in $\mathcal D(\mathcal R_{\fB})$. Since the restriction of every polymorphism of $\fA_0$ to $C_0$ is a polymorphism of $\fC_0$, also every polymorphism of $\fA_0$ restricts to a projection on $E$. Moreover, $\fB$ pp-constructs $\fC$, which in turn pp-constructs $(\{0,1\}; \NAE)$ by Case~1.

If $\mathcal D(\mathcal R_{\fC})$ has no invertible pair, Case~1 gives a linear order on $C_0$ whose minimum is a polymorphism of $\fC_0$. By Lemma~\ref{lem:matching-lift}\,(ii), path consistency solves $\CSP(\fB)$ and $\fA_0$ has a symmetric ternary WNU polymorphism $w$ such that $w(b,b,c)=w(c,c,b)$ for all distinct diversity colours $b,c$. Thus the binary polymorphism $g$ of $\fA_0$ given by $g(x,y):=w(x,x,y)$ is commutative on each such pair. By~\eqref{eq:binary-transfer}, $g$ preserves $R_u$ for every $u\subseteq A_0$; hence, by Lemma~\ref{lem:pair-operation}, there is no invertible pair of distinct diversity colours in $\mathcal D(\mathcal R_{\fB})$.

If~(2) holds and every monochromatic triple is allowed, then Lemma~\ref{lem:identity-pairs} rules out invertible pairs containing $\id$, so Case~1 gives a linear order on $A_0$ whose minimum is a polymorphism of $\fA_0$. We prove the assertion about the ternary pseudo weak near-unanimity polymorphism at the end of Section~\ref{sect:logspace}. It remains to show that path consistency cannot solve $\CSP(\fB)$ in the first alternative of the theorem. This follows since path consistency can be implemented by a Datalog program. If path consistency solved $\CSP(\fB)$, then $\CSP(\fB)$ would therefore be solvable in Datalog. Since $\fB$ pp-constructs $(\{0,1\}; \NAE)$ and hence every nonempty finite structure, it would follow from~\cite[Theorem~8.7.7]{BookCSP} that every finite-domain CSP with finite signature is solvable in Datalog, contradicting~\cite[Theorem~8.6.11]{BookCSP}.
\end{proof}

\begin{remark}
The existence of an invertible pair alone does not imply that $\fB$ pp-constructs $(\{0,1\};\NAE)$. For example, suppose that $A_0=\{\id,a\}$ and that $(a,a,a)$ is forbidden. Then $R_a$ witnesses both $(\id,a)\to(a,\id)$ and $(a,\id)\to(\id,a)$, so $\{\id,a\}$ is invertible. However, path consistency solves $\CSP(\fB)$ by Lemma~\ref{lem:matching-lift}\,(ii). 
\end{remark}

\section{The tractable cases in logspace and polynomial time}\label{sect:logspace}

We now prove the complexity statements in Theorem~\ref{thm:trichotomy}\,(2). For the two hardness proofs we use the structures
\begin{align*}
    \mathfrak H := (\{0,1\};H,\{0\},\{1\})
    \qquad\text{and}\qquad
    \mathfrak E := (\{0,1\};{=},\{0\},\{1\}),
\end{align*}
where $H := \{0,1\}^3\setminus\{(1,1,0)\}$. The problem $\CSP(\mathfrak H)$ is $\Ptime$-complete under first-order many-one reductions~\cite[proof of Theorem~4.1]{LaroseTesson2009}. An instance of $\CSP(\mathfrak E)$ is unsatisfiable exactly when a variable required to be $0$ and a variable required to be $1$ lie in the same connected component of the graph of equality constraints. Undirected $s$--$t$ non-reachability reduces to $\CSP(\mathfrak E)$ by imposing equality on every edge and requiring $s$ to be $0$ and $t$ to be $1$, so $\CSP(\mathfrak E)$ is $\Logspace$-hard under first-order reductions~\cite[Section~2.3]{Kazda2018}.

\begin{thm}\label{thm:logspace-refinement}
Let $\fB$ be as in Theorem~\ref{thm:main}. Suppose that there is at least one diversity colour and that no two distinct diversity colours form an invertible pair in $\mathcal D(\mathcal R_{\fB})$.
\begin{enumerate}
    \item If there are distinct diversity colours $r,b$ such that both $(r,r,b)$ and $(r,b,b)$ are allowed, then $\fB$ pp-constructs $\mathfrak H$ and $\CSP(\fB)$ is $\Ptime$-complete under first-order many-one reductions.
    \item Otherwise, $\fB$ pp-constructs $\mathfrak E$ and $\CSP(\fB)$ is $\Logspace$-complete under first-order many-one reductions.
\end{enumerate}
\end{thm}
\begin{proof}
By Theorem~\ref{thm:main}, path consistency solves $\CSP(\fB)$, so $\CSP(\fB)\in\Ptime$.

\smallskip
\noindent\emph{The pp-construction of $\mathfrak E$.} Let $r$ be any diversity colour. On $B^2$, for the relations corresponding to $=$, $\{0\}$, and $\{1\}$, take
\begin{align*}
    U_= &:= \{((x,y), (x,y)) \mid (x,y) \in B^2\},\\
    U_0 &:= \{(x,y)\in B^2 \mid r(x,y)\}, \text{ and}\\
    U_1 &:= \{(x,x)\in B^2 \mid x \in B\},
\end{align*}
respectively. These relations are obviously pp-definable in $\fB$. A homomorphism $g\colon (B^2;\allowbreak U_=,\allowbreak U_0, U_1) \to \mathfrak E$ is given by $g(x,y) = 0$ if $r(x,y)$ and $g(x,y) = 1$ otherwise. For a homomorphism $\iota$ in the other direction, let $o,d\in B$ with $\lambda(o,d)=r$ and set $\iota(0):=(o,d)$ and $\iota(1):=(o,o)$. Thus, $\fB$ pp-constructs $\mathfrak E$, and since equality is a basic relation of $\fB$, Proposition~\ref{prop:pp-interpretation-implies-logspace-reducible} implies that $\CSP(\fB)$ is $\Logspace$-hard under first-order reductions.

\smallskip
\noindent\emph{The pp-construction of $\mathfrak H$.} To show that $\fB$ pp-constructs $\mathfrak H$ in~(1), we again construct a $2$-dimensional pp-power of $\fB$. Let $r,b$ be distinct diversity colours such that $(r,r,b)$ and $(r,b,b)$ are allowed. For this choice of $r$, let $U_0$ and $U_1$ be as above. For $u,v,t\in B$, let
\begin{align*}
    C(u,v,t) := (\id\cup r)(u,t) \land (\id\cup b)(v,t).
\end{align*}
Since $r\neq b$, we have $C(u,u,t)$ if and only if $u=t$. Let $H'$ consist of the triples $((p,x),(p,y),(p,z))$ with the same first coordinate $p$ for which there are $q_1,q_2,q_3\in B$ such that
\begin{align*}
    C(p,y,q_1),\qquad
    C(x,q_1,q_2),\qquad
    C(q_2,p,q_3),\qquad
    C(p,q_3,z).
\end{align*}
This gives a pp-definition of $H'$ in $\fB$. Define $g_H\colon B^2\to\{0,1\}$ by $g_H(p,x):=1$ if $p=x$ and $g_H(p,x):=0$ otherwise. This map obviously preserves the two unary relations. If $((p,x),(p,y),(p,z))\in H'$ and $x=y=p$, the four conditions give successively $q_1=p$, $q_2=p$, $q_3=p$, and $z=p$. Hence $g_H$ is a homomorphism to $\mathfrak H$.

For the homomorphism in the other direction, choose $o,d\in B$ with $\lambda(o,d)=r$ and define $\iota\colon\{0,1\}\to B^2$ by $\iota(0):=(o,d)$ and $\iota(1):=(o,o)$. Then $\iota(0)\in U_0$ and $\iota(1)\in U_1$. Consider the pentagon in Figure~\ref{fig:horn-pentagon}: Each of its triangles has colours $(r,r,b)$ or $(r,b,b)$ up to permutation; since $\lambda(o,d) = r$, Observation~\ref{obs:realise-over} gives an embedding into $\fB$.

\begin{figure}[htbp]
    \centering
    \begin{tikzpicture}[baseline=(current bounding box.center), every node/.style={inner sep=2pt, outer sep=0pt}]
        \node (o)  at (126:1.24cm) {$o$};
        \node (d)  at (54:1.24cm)  {$d$};
        \node (dp) at (-18:1.24cm) {$d'$};
        \node (s)  at (-90:1.24cm) {$s$};
        \node (op) at (198:1.24cm) {$o'$};
        \path[draw,thin] (o) edge (d) (d) edge (dp) (dp) edge (s) (s) edge (op) (op) edge (o);
        \path[draw,thin,dashed] (o) edge (dp) (dp) edge (op) (op) edge (d) (d) edge (s) (s) edge (o);
    \end{tikzpicture}
    \hspace{1.25cm}
        $\begin{array}{c|c|ccc}
        (x,y) & z & q_1 & q_2 & q_3 \\
        \hline
        \text{any pair in }\{o,d\}^2 & o & y  & y  & o \\
        (o,d) & d & o' & o' & s \\
        (d,o) & d & o  & d' & s \\
        (d,d) & d & o' & d' & s
    \end{array}$
    \caption{Witnesses for $H'((o,x),(o,y),(o,z))$ in the pentagon with sides of colour $r$ and diagonals of colour $b$.}
    \label{fig:horn-pentagon}
\end{figure}

For all $x,y,z\in\{o,d\}$ with $z=o$ whenever $x=y=o$, the table gives witnesses $q_1, q_2, q_3$ for $H'((o,x),(o,y),(o,z))$. Hence, $\iota$ is a homomorphism from $\mathfrak H$ to the pp-power, so $\fB$ pp-constructs $\mathfrak H$. Proposition~\ref{prop:pp-interpretation-implies-logspace-reducible} now implies that $\CSP(\fB)$ is $\Ptime$-hard under first-order reductions, which proves~(1).

It remains to prove the logarithmic space bound in~(2). Suppose there are no distinct diversity colours $r$ and $b$ such that $(r,r,b)$ and $(r,b,b)$ are allowed. We first treat the case where all monochromatic triples are allowed, i.e., where $c\leq c^2$ for every colour $c$.

\smallskip
\noindent\emph{An order on the colours.} We claim that we can order the colours of $\fB$ as $a_0,a_1,\ldots,a_k$ with $a_0=\id$ such that a triple is allowed if and only if its largest colour occurs at least twice. More precisely,
\begin{align*}
    \text{for }i\leq j\leq l,\qquad
    (a_i,a_j,a_l)\text{ is allowed}\quad\Longleftrightarrow\quad j=l.
\end{align*}
If $\{\id,c\}$ were invertible for some diversity colour $c$, then, since $(c,c,c)$ is allowed, Lemma~\ref{lem:identity-pairs} would give an invertible pair of distinct diversity colours, contrary to the hypothesis of the theorem. Hence no invertible pair contains $\id$, and Lemma~\ref{lem:all-one-square-bound} implies that the squares of the colours in $\fB$ form a chain.

Index the colours so that $a_0^2\leq\cdots\leq a_k^2$; then $a_0=\id$ since $\id^2=\id\leq c^2$ and $c\leq c^2$ for every $c$. For $i\leq j$, we have $a_i\leq a_i^2\leq a_j^2$, so $(a_i,a_j,a_j)$ is allowed. Conversely, for $i<j$, the triple $(a_i,a_i,a_j)$ is forbidden by assumption if $i>0$, and by $a_0^2=\id$ if $i=0$. Suppose that $i\leq j<l$ and assume towards a contradiction that $(a_i, a_j, a_l)$ is allowed; then $a_l \leq a_i \circ a_j \leq a_j^2$, where the latter inequality holds by Lemma~\ref{lem:all-one-square-bound}. But $(a_j, a_j, a_l)$ is forbidden since $j < l$, contradiction.

\smallskip
\noindent\emph{The logspace algorithm.} Let $(V,f)$ be an input network. By Lemma~\ref{lem:atomic-refinement}, it suffices to decide whether there is a consistent atomic refinement of $(V,f)$. We first intersect $f(x,y)$ with $f(y,x)$, as well as $f(x,x)$ with $\id$ for all $x, y \in V$, and then run the following algorithm:

\smallskip
\noindent\begin{tabular}{@{}l@{}}
$\mathsf{Test}(V,f,j)$:\\
\quad\textbf{if} $j=0$:\\
\quad\quad\textbf{return} $f(x,y) = \id$ for all $x,y \in V$\\
\quad$G_j:={}$ the graph on $V$ with edges $\{x,y\}$ for $x\neq y$ and $a_j\not\leq f(x,y)$\\
\quad\textbf{for each} connected component $C$ of $G_j$:\\
\quad\quad$f_C(x,y):=f(x,y)\setminus a_j$ for $x,y\in C$\\
\quad\quad\textbf{if not} $\mathsf{Test}(C,f_C,j-1)$:\\
\quad\quad\quad\textbf{return} \texttt{false}\\
\quad\textbf{return} \texttt{true}
\end{tabular}
\smallskip

We prove the correctness of the algorithm $\mathsf{Test}(V,f,k)$ by induction on $k$ (note that the same rule for allowed triples holds on every initial segment of the order). If $k=0$, then $f(x,y) \leq a_0 = \id$ for all $x,y$, so the network is satisfiable if and only if $f(x,y) = \id$ for all $x,y \in V$.

So suppose that $k\geq 1$. The idea is to first consider the largest colour $a_k$ in the order of the colours defined above. By the choice of the order of the colours, no triangle in a consistent atomic refinement of $(V,f)$ has exactly one edge of colour $a_k$; it follows that if $a_k\not\leq f(x,y)$ and $a_k\not\leq f(y,z)$, then $a_k$ can also be removed from $f(x,z)$.

Let $G_k$ be the undirected graph on $V$ in which distinct $x,y$ are adjacent if $a_k\not\leq f(x,y)$ at the start of the call. Define an equivalence relation $\sim_k$ on $V$ by setting $x\sim_k y$ if $y$ is reachable from $x$ in $G_k$. Its classes are the connected components of $G_k$. If $x\sim_k y$, then applying the preceding argument along a path from $x$ to $y$ shows that every consistent atomic refinement assigns to $(x,y)$ a colour smaller than $a_k$. Thus we can remove $a_k$ from $f(x,y)$ whenever $x\sim_k y$.

On each component $C$, we recursively call $\mathsf{Test}(C,f_C,k-1)$, where $f_C(x,y):=f(x,y)\setminus a_k$ for $x,y\in C$. If one of the recursive calls returns \texttt{false}, then the whole instance is unsatisfiable by the induction hypothesis, since any consistent atomic refinement of $f$ would restrict to one of $f_C$. Conversely, if all recursive calls return \texttt{true}, there exists a consistent atomic refinement $g_C$ of $f_C$ for every component $C$ again by the induction hypothesis; we claim that
\begin{align*}
    g(x,y):=
    \begin{cases}
        g_C(x,y) & \text{if $x,y\in C$ for some component $C$,}\\
        a_k      & \text{otherwise}
    \end{cases}
\end{align*}
is a consistent atomic refinement of $f$. If $x$ and $y$ lie in different components, then $a_k\leq f(x,y)$; hence, $g$ is a refinement of $f$. Every triangle within a component corresponds to an allowed triple by the choice of $g_C$. For a triangle whose vertices do not lie in a single component, either two or all three edges have colour $a_k$; since $a_k$ is its largest colour and it occurs at least twice, the corresponding triple is allowed as well, which proves the claim.

\smallskip
\noindent\emph{The logarithmic space bound.} It remains to show that the algorithm can be implemented using only logarithmic space. For each level $j\geq 1$, consider the graphs on the subnetworks at that level together as a single graph $G_j$ on $V$. Write $\mathsf{REACH}(G,x,y)$ for the test whether $y$ is reachable from $x$ in $G$.

At level $0$, the algorithm rejects if and only if there are $x,y\in V$ such that
\begin{align*}
    \mathsf{REACH}(G_1,x,y) \;\land\; \id\not\leq f(x,y).
\end{align*}
To test $\mathsf{REACH}(G_1,x,y)$, we use Reingold's algorithm~\cite{Reingold2008}. Suppose $k>1$. The algorithm computes the entries of the adjacency matrix of $G_1$ as needed. To compute the entry $G_1(v,w)$ for some $v,w \in V$, it tests whether $v\neq w$, $a_1 \not\leq f(v,w)$ and $\mathsf{REACH}(G_2,v,w)$. If $k>2$, the subroutine $\mathsf{REACH}(G_2,v,w)$ in turn computes the entries of the adjacency matrix of $G_2$ in the same way, using subroutines of the form $\mathsf{REACH}(G_3,v',w')$, etc. More generally, for $1\leq j<k$, we have
\begin{align*}
    \{v,w\}\in E(G_j)
    \quad\Longleftrightarrow\quad
    v\neq w \;\land\; a_j\not\leq f(v,w)
    \;\land\; \mathsf{REACH}(G_{j+1},v,w).
\end{align*}
At level $k$, the graph is on the whole input network, so its adjacency matrix is given by
\begin{align*}
    \{v,w\}\in E(G_k)
    \quad\Longleftrightarrow\quad
    v\neq w \;\land\; a_k\not\leq f(v,w).
\end{align*}

Each call uses logarithmic space for its own computation, and at most $k$ calls are active at once. Since $k$ is fixed by $\fB$, the algorithm uses logarithmic space.

\smallskip
\noindent\emph{The order on the colours in the case with a forbidden monochromatic triple.} Suppose that $(a,a,a)$ is forbidden for some diversity colour $a$. Since $R_a$ witnesses both edges between $(\id,a)$ and $(a,\id)$ and no two distinct diversity colours form an invertible pair, $e:=(\id\cup a)^\fB$ is an equivalence relation by Lemmas~\ref{lem:identity-pairs} and~\ref{lem:matching-lift}\,(i). For $\fC:=\fB/e$, we showed in Case~2 of the proof of Theorem~\ref{thm:main} that no invertible pair in $\mathcal D(\mathcal R_{\fC})$ contains $\id$; hence, all monochromatic triples in $\fC$ are allowed by Lemma~\ref{lem:all-one-square-bound}. By Lemma~\ref{lem:matching-lift}\,(i), its allowed triples are exactly the allowed triples of $\fB$ without $a$. The preceding argument therefore gives an order $a_0=\id,a_1,\ldots,a_k$ on the remaining colours.

Up to permutation, $(\id,a,a)$ and $(a,b,b)$ for every diversity colour $b\neq a$ are exactly the allowed triples containing $a$. Hence, in the order $a_0,a,a_1,\ldots,a_k$ on the colours of $\fB$, a triple different from $(a,a,a)$ is allowed if and only if its largest colour occurs at least twice.

\smallskip
\noindent\emph{The algorithm in the case with a forbidden monochromatic triple.} If $(a,a,a)$ is forbidden, we use $\mathsf{Test}(V,f,j)$ for $j \geq 1$ as before; the proof of the induction step applies without changes, since every triple with largest colour $a_j$ is allowed if and only if $a_j$ occurs at least twice.

For $j=0$, we proceed as follows: We have $f(x,y)\leq\id\cup a$ for all vertices $x,y$ in the instance considered at this stage. If $f(x,y)=0$ for some $x,y$, return \texttt{false}. Otherwise, construct a graph $G$, where an unordered pair $\{x,y\}$ of distinct vertices is an edge if $f(x,y)=a$; for distinct $x,y$ with $f(x,y) = \id$, we add a path of length two from $x$ to $y$ with a new internal vertex $z$, i.e., $ \{x,z\}$ and $\{y,z\}$ are edges in $G$. Return \texttt{true} if and only if $G$ is bipartite.

It is easy to see that a network $(V,f)$ with $0 \neq f(x,y) \leq \id \cup a$ for all $x,y \in V$ is satisfiable in $\fB$ if and only if the graph $G$ constructed above is bipartite: If it is satisfiable, there has to be a solution of $(V,f)$ mapping each variable to one of the vertices of a single $a$-edge, since $(a,a,a)$ is forbidden; if it is bipartite, then mapping the two classes of this bipartite graph to the vertices of an arbitrary $a$-edge provides a solution to $(V,f)$.

The adjacency matrix of $G$ can be computed in logarithmic space as above, and bipartiteness can be tested in logarithmic space by~\cite[Lemma~2.2\,(ii)]{GurjarKorwarMessnerThierauf2017}.
\end{proof}

If there is no diversity colour, $B$ has one element and an instance is satisfiable if and only if it has no empty constraint. Together with Theorems~\ref{thm:main} and~\ref{thm:logspace-refinement}, this proves all but the last assertion of Theorem~\ref{thm:trichotomy}.

Suppose now that $\fB$ is countable and homogeneous. Let $w$ be a $k$-ary polymorphism of $\fA_0$. For all $\bar x,\bar y\in B^k$, let
\begin{align*}
    g(\bar x,\bar y):=w(\lambda(x_1,y_1),\ldots,\lambda(x_k,y_k)).
\end{align*}
We show that $w$ is induced by a polymorphism $F$ of $\fB$, i.e., that there is some $k$-ary polymorphism $F$ of $\fB$ such that $\lambda(F(\bar x),F(\bar y))=g(\bar x,\bar y)$ for all $\bar x,\bar y\in B^k$ (cf.~\cite[Proposition~4.3]{BodirskyKnaeJAIR}).

Since $w$ preserves $\Cy$ and $w(\id,\ldots,\id)=\id$, for every finite $V\subseteq B^k$ the network $(V,g|_{V^2})$ is consistent and atomic and hence has a solution by Lemma~\ref{lem:atomic-refinement}. Let $V\subseteq W\subseteq B^k$ be finite and let $f$ and $h$ be solutions of $(V,g|_{V^2})$ and $(W,g|_{W^2})$, respectively. For all $\bar x,\bar y\in V$ we have
\begin{align*}
    \lambda(h(\bar x),h(\bar y))=g(\bar x,\bar y)=\lambda(f(\bar x),f(\bar y)).
\end{align*}
Since $\id^\fB$ is equality, we have $h(\bar x)=h(\bar y)$ if and only if $f(\bar x)=f(\bar y)$ for all $\bar x,\bar y\in V$; hence, the map $h(\bar x)\mapsto f(\bar x)$ for $\bar x\in V$ is well-defined and injective. It preserves all colours, so by homogeneity it extends to an automorphism $\alpha$ of $\fB$. Thus $\alpha\circ h$ is a solution of $(W,g|_{W^2})$ extending $f$. Enumerating $B^k$ and extending the solution by one tuple at a time, we obtain a function $F\colon B^k\to B$ with $\lambda(F(\bar x),F(\bar y))=g(\bar x,\bar y)$ for all $\bar x,\bar y\in B^k$. Since $w$ is conservative, $F$ preserves $u^\fB$ for every $u\subseteq A_0$.

Suppose that we are in case~(2) of Theorem~\ref{thm:trichotomy}. If every monochromatic triple is allowed, the minimum obtained in the proof of Theorem~\ref{thm:main} is therefore induced by a binary polymorphism of $\fB$. For any polymorphism $F$ inducing a symmetric ternary WNU polymorphism $w$ of $\fA_0$, the operations $F_1(x,y):=F(y,x,x)$, $F_2(x,y):=F(x,y,x)$ and $F_3(x,y):=F(x,x,y)$ all induce $(a,b)\mapsto w(a,a,b)$ since $w$ satisfies the WNU identities. Hence, for every finite $U\subseteq B$ and every $i\in\{2,3\}$, homogeneity gives an $\alpha_i\in\Aut(\fB)$ such that $\alpha_i\circ F_i=F_1$ on $U^2$. Applying~\cite[Corollary~10.1.6]{BookCSP} simultaneously to $(F_2,F_1)$ and $(F_3,F_1)$ gives~\eqref{eq:point-pwnu}.

Conversely, suppose that $\Pol(\fB)$ satisfies~\eqref{eq:point-pwnu}. The equations~\eqref{eq:point-pwnu} form a stable pseudo-minor condition in the sense of~\cite[Section~10.1.3]{BookCSP}, since each of $e_1,e_2,e_3$ is applied only to $F$. This condition is non-trivial since the only unary projection is the identity and no ternary projection satisfies the WNU identities. Every endomorphism of $\fB$ preserves $a^\fB$ for all $a\in A_0$ and hence is an embedding, so $\fB$ is a model-complete core by homogeneity. By~\cite[Theorem~10.2.1 and Corollary~10.3.6]{BookCSP}, $\fB$ cannot pp-construct all nonempty finite structures, which rules out case~(1) of Theorem~\ref{thm:trichotomy}.

\section*{Use of generative AI}
We started working on the problems considered in this paper more than two years before the publication of the first version of this manuscript. 
In the course of this work, we discussed our approach to the proof of the trichotomy with ChatGPT (versions 5.6, 6 and 6.2). In an iterative process, we used ChatGPT to develop individual arguments, simplify proofs and revise the exposition. In particular, ChatGPT proposed Proposition~\ref{prop:inverse-projects} on chains of reflexive symmetric relations and developed its proof. All the proofs have then been written by the authors, incorporating formulations and revisions suggested by ChatGPT.

\clearpage
\appendix

\section{Relation algebras and network satisfaction}\label{app:relation-algebras}
In Section~\ref{ra:sec:correspondence} we show that the normal representations of finite symmetric relation algebras on nonempty domains are precisely the expansions of $3$-bounded homogeneous $n$-graphs by all unions of colours. In Sections~\ref{ra:sec:hardness} and~\ref{ra:sec:cliques} we give sufficient conditions for $\NP$-hardness of $\NSP(\bA)$ without assuming that $\bA$ has a normal representation.

A \emph{relation algebra} is an algebra $\bA$ with domain $A$ and signature
\begin{align*}
    \{\cup,\bar{\phantom{o}},0,1,\id,\breve{\phantom{o}},\circ\}
\end{align*}
satisfying the axioms in~\cite{Maddux2006-dp}. Throughout this appendix $\bA$ is finite. Here $\circ$ denotes composition and $\breve a$ denotes the converse of $a$.

If $\bA$ is a relation algebra with elements $a$ and $b$, then we write $a\leq b$ if $a\cap b=a$ holds in $\bA$. Clearly, $\leq$ defines a partial order on $A$. An element $b\in A\setminus\{0\}$ is called an \emph{atom} if there is no element $a\in A\setminus\{0,b\}$ with $a\leq b$. The set of all atoms is denoted by $A_0$. If $a\in A_0$ satisfies $a\leq\id$, it is called an \emph{identity atom} and otherwise a \emph{diversity atom}. An element $x\in A$ is called a \emph{diversity element} if $x\leq\overline{\id}$.

An element $a\in A$ is called
\begin{itemize}
    \item \emph{symmetric} if $\breve a=a$;
    \item \emph{transitive} if $a^2\leq a$;
    \item \emph{reflexive} if $\id\leq a$;
    \item an \emph{equivalence relation} if $a$ is reflexive, symmetric and transitive.
\end{itemize}
A relation algebra $\bA$ is called
\begin{itemize}
    \item \emph{symmetric} if all $a\in A$ are symmetric;
    \item \emph{integral} if $0\neq 1$ and $x\circ y=0$ implies $x=0$ or $y=0$, or, equivalently, if $\id$ is an atom (see~\cite{Maddux2006}).
\end{itemize}

For $x,y,z\in A_0$ it holds that
\begin{align*}
    z\leq x\circ y \iff y\leq\breve x\circ z \iff x\leq z\circ\breve y
    \iff \breve y\leq\breve z\circ x \iff \breve x\leq y\circ\breve z \iff \breve z\leq\breve y\circ\breve x
\end{align*}
(the \emph{cycle law}, see~\cite[Theorem~294]{Maddux2006-dp}).

The \hypertarget{def:atom-structure}{\emph{atom structure}} of $\bA$~\cite[Definition~15]{BodirskyKnaeuerICALP2023} is the finite relational structure $\fA_0$ with domain $A_0$ and the following relations.
\begin{itemize}
    \item For every $b\in A$ the unary relation $b^{\fA_0}:=\{a\in A_0\mid a\leq b\}$,
    \item the binary relation $\mathrm{Conv}^{\fA_0}:=\{(a_1,a_2)\in A_0^2\mid\breve{a_1}=a_2\}$, and
    \item the ternary relation $\Cy^{\fA_0}:=\{(x,y,z)\in A_0^3\mid z\leq x\circ y\}$.
\end{itemize}
A triple in $\Cy^{\fA_0}$ is called an \emph{allowed triple} of $\bA$; all other triples of atoms are called \emph{forbidden}.

For symmetric relation algebras, the cycle law is equivalent to the fact that the set of allowed triples is closed under all permutations.

Let $\bA$ be a relation algebra. A \emph{representation} of $\bA$ is a relational structure $\fB$ with domain $B$ and signature $A$ (each $a\in A$ is a binary relation symbol) such that the map $a \mapsto a^\fB$ is injective and, for all $a,b \in A$,
\begin{align*}
    0^\fB &= \varnothing,                         & (\overline{a})^\fB &= 1^\fB \setminus a^\fB,\\
    \id^\fB &= \{(x,x)\mid x \in B\},          & (\breve{a})^\fB &= \{(x,y) \mid (y,x) \in a^\fB\},\\
    (a \cup b)^\fB &= a^\fB \cup b^\fB,            & (a \circ b)^\fB &= a^\fB \circ b^\fB.
\end{align*}
Here, the composition on the right-hand side is the usual composition of binary relations. The relation $1^\fB$ is an equivalence relation.

If $\bA$ is a relation algebra, then an \emph{$\bA$-network} $(V,f)$ consists of a finite set of variables $V$ and a function $f \colon V^2 \to A$ (see, e.g.,~\cite[Section~1.5.3]{BookCSP}). An $\bA$-network $(V,f)$ is called
\begin{itemize}
    \item \emph{atomic} if for all $x,y\in V$ we have that $f(x,y)$ is an atom in $\bA$;
    \item \emph{consistent} (also: \emph{path-consistent}) if for all $x,y,z\in V$ we have
    \begin{align*}
        f(x,x)\leq\id,\qquad \breve{f(x,y)}=f(y,x),\qquad f(x,y)\leq f(x,z)\circ f(z,y);
    \end{align*}
    \item \emph{satisfiable} if there exists a representation $\fB$ of $\bA$ and a function $s\colon V\to B$ such that for all $x,y\in V$ we have $(s(x),s(y))\in f(x,y)^\fB$.
\end{itemize}

The \emph{network satisfaction problem} for a fixed finite relation algebra $\bA$ is the following computational problem, denoted by $\NSP(\bA)$. The input consists of an $\bA$-network $N$. The task is to decide whether $N$ is satisfiable.

A representation $\fB$ of $\bA$ is called \emph{square} if $1^\fB=B^2$, \emph{fully universal} if every consistent atomic $\bA$-network is satisfiable in $\fB$, and \emph{normal} if it is square, fully universal, and homogeneous~\cite{Hirsch}.

If $N=(V,f)$ and $N'=(V,g)$ are $\bA$-networks, then $N'$ is a \emph{refinement} of $N$ if $g(x,y)\leq f(x,y)$ for all $x,y\in V$. It is an \emph{atomic refinement} if it is atomic.

If $\bA$ has a fully universal representation, then an $\bA$-network is satisfiable if and only if it has a consistent atomic refinement. In particular, $\NSP(\bA)$ is in $\NP$.

\subsection{The correspondence with binary structures}\label{ra:sec:correspondence}
Let $\bA$ be a non-trivial (i.e., $0\neq 1$) symmetric relation algebra with a square representation $\fB$. We first show that $\bA$ is integral. Assume $0<e\leq\id$ for some $e\in A$. We have to show that $e=\id$. We have
\begin{align*}
    e^\fB\subseteq\id^\fB=\{(x,x)\mid x\in B\},
\end{align*}
hence there is some set $S\subseteq B$ such that $e^\fB=\{(s,s)\mid s\in S\}$. Note that $S\neq\varnothing$ since $0<e$. Since $\fB$ is a square representation, $1^\fB=B^2$. It follows that
\begin{align*}
    e^\fB\circ 1^\fB=S\times B\qquad\text{and}\qquad 1^\fB\circ e^\fB=B\times S.
\end{align*}
Since $\bA$ is symmetric, we get $e^\fB\circ 1^\fB=1^\fB\circ e^\fB$, so $S\times B=B\times S$, and hence, since $S\neq\varnothing$, $S=B$. So $e^\fB=\id^\fB$ and hence $e=\id$.

Thus the relations $a^\fB$ for $a\in A_0$ form a partition of $B^2$ into symmetric binary relations, one of which is equality. The colours of $\fB$ are precisely the atoms of $\bA$. We identify each $u\in A$ with $\{a\in A_0\mid a\leq u\}$. For $a,b,c\in A_0$, the triple $(a,b,c)$ is allowed in $\bA$ if and only if it is allowed in $\fB$, since $(a\circ b)^\fB=a^\fB\circ b^\fB$ and $c$ is an atom. The atom structure of $\bA$ is the expansion of the colour structure of $\fB$ by equality, so the two structures have the same polymorphisms. We denote both structures by $\fA_0$.

It follows from the definitions that $\fB$ is fully universal if and only if it is $3$-bounded. For the other direction of the correspondence, let $\fB$ satisfy the standing assumptions in Section~\ref{sec:colours}. As shown in that section, $(u\circ v)^\fB=u^\fB\circ v^\fB$ for all $u,v\subseteq A_0$. Thus the Boolean algebra $\mathcal P(A_0)$ with this product, identity element $\id$ and $\breve u:=u$ for every $u\subseteq A_0$ is an integral symmetric relation algebra of which $\fB$ is a square, fully universal, $3$-homogeneous representation. If $\fB$ is homogeneous, this representation is normal.

Assume now that $\fB$ is a fully universal, $3$-homogeneous square representation of a non-trivial finite symmetric relation algebra $\bA$. Then $\NSP(\bA)$ and $\CSP(\fB)$ are the same problem up to the encoding of instances described in Section~\ref{sect:PC}. Moreover, there is a polynomial-time reduction from $\NSP(\bA)$ to $\CSP(\fA_0)$~\cite[Proposition~4.2]{BodirskyKnaeJAIR}.

A $4$-ary polymorphism $s$ is called a \emph{Siggers polymorphism} if for all $a,r,e$ in its domain we have
\begin{align*}
    s(a,r,e,a)=s(r,a,r,e).
\end{align*}
For finite structures, the existence of such a polymorphism is equivalent to the existence of a $6$-ary Siggers polymorphism~\cite[Section~6.9]{BookCSP}. In particular, $\bA$ admits a \emph{Siggers behaviour} in the sense of~\cite[Definition~27]{BodirskyKnaeuerICALP2023} if and only if $\fA_0$ has a Siggers polymorphism.

If $\NSP(\bA)$ is $\NP$-complete, then so is $\CSP(\fA_0)$ by the reduction above. In the path-consistency case, the symmetric ternary WNU polymorphism constructed in the proof of Theorem~\ref{thm:main} implies that $\CSP(\fA_0)$ is in $\Ptime$ by~\cite[Theorem~19]{BodirskyKnaeuerICALP2023}. Hence, $\CSP(\fB)$ and $\CSP(\fA_0)$ are polynomial-time many-one equivalent.

Following~\cite[Section~2.5]{BodirskyKnaeuerICALP2023}, by $k$-consistency we mean the $(k,k+1)$-consistency procedure. A CSP has \emph{bounded width} if $k$-consistency solves it for some fixed $k$. It may happen that exactly one of $\CSP(\fB)$ and $\CSP(\fA_0)$ has bounded width~\cite[Example~44]{BodirskyKnaeuerICALP2023}.

\begin{cor}[{\cite[Conjecture~43]{BodirskyKnaeuerICALP2023}}]\label{cor:bk-consistency}
Let $\bA$ be a finite symmetric relation algebra with a normal representation $\fB$. Then the following are equivalent.
\begin{enumerate}
    \item[(i)] The atom structure $\fA_0$ of $\bA$ has a Siggers polymorphism.
    \item[(ii)] Path consistency solves $\NSP(\bA)$.
    \item[(iii)] There exists a $k\geq 1$ such that $k$-consistency solves $\NSP(\bA)$.
\end{enumerate}
\end{cor}
\begin{proof}
Since path consistency is $2$-consistency, (ii) implies~(iii).

If $0=1$, the unique $4$-ary operation on the empty atom set is a Siggers polymorphism, and path consistency rejects precisely the networks with at least one variable. Hence, all three assertions hold. So suppose now that $0\neq 1$. By the correspondence above, we can apply Theorem~\ref{thm:main} to $\fB$.

In case~(2), path consistency solves $\NSP(\bA)$ and $\fA_0$ has a symmetric ternary polymorphism $f$. Then $s(x_1,x_2,x_3,x_4):=f(x_2,x_3,x_4)$ is a Siggers polymorphism of $\fA_0$, since for all $a,r,e\in A_0$ we have
\begin{align*}
    s(a,r,e,a)=f(r,e,a)=f(a,r,e)=s(r,a,r,e).
\end{align*}
Thus, all three assertions hold.

In case~(1), there are distinct atoms $p,q\in A_0$ such that every polymorphism of $\fA_0$ restricts to a projection on $\{p,q\}$. If $s$ were a Siggers polymorphism of $\fA_0$, then $s(p,q,p,p)=s(q,p,q,p)$, so $s$ would restrict to the fourth projection on $\{p,q\}$. But then
\begin{align*}
    p=s(p,p,q,p)=s(p,p,p,q)=q,
\end{align*}
a contradiction.

Moreover, $\fB$ pp-constructs $(\{0,1\};\NAE)$, so $\CSP(\fB)$ is not solvable in Datalog, as shown at the end of the proof of Theorem~\ref{thm:main}. Since for every fixed $k$ a Datalog program can perform $k$-consistency, (iii) does not hold either.
\end{proof}

\subsection{Cycle products}
We will show that every finite symmetric relation algebra with a normal representation and an untwisted matching is isomorphic to a $2$-cycle product whose first factor is the algebra $1_2$ of equality and disequality on two points.

\begin{definition}
Let $\bA$ be a relation algebra. An element $c \in A\setminus\{\id\}$ is called a \emph{matching} if $c \circ c = \id$. A matching $c$ is called \emph{twisted} if $c\circ a\neq a$ for some $a\in A_0\setminus\{\id,c\}$, and \emph{untwisted} otherwise.
\end{definition}

\begin{lemma}\label{ra:lem:c_circ_c_equals_id_implies_c_is_atom}
Let $\bA$ be an integral relation algebra and let $c \in A$ be a matching. Then $c$ is an atom.
\end{lemma}
\begin{proof}
Let $0 < u \leq c$. Since $\bA$ is integral, we have $0 < c \circ u \leq c \circ c = \id$. Since $\id$ is an atom, it follows that $c \circ u = \id$. Therefore, $u = \id \circ\,u = (c \circ c) \circ u = c \circ (c \circ u) = c \circ \id = c$. Hence, $c$ is an atom.
\end{proof}

\begin{definition}\label{ra:def:2cycl}
Let $\bA$ and $\bC$ be two finite integral relation algebras such that $A_0 \cap C_0 = \{\id\}$. The \emph{2-cycle product} $\bA[\bC]$ is defined to be the (up to isomorphism unique) relation algebra $\bD$ such that $D_0 = A_0 \cup C_0$ and
\begin{align*}
    \Cy^{\fD_0} = \Cy^{\fA_0} \,\cup\, \Cy^{\fC_0} \,\cup\, \bigl \{(a,b,b), (\breve b,a,\breve b), (b,\breve b,a) \mid a \in A_0 \setminus \{\id\}, b \in C_0 \setminus \{\id\} \bigr \}.
\end{align*}
\end{definition}

We recall the natural representation of a cycle product (see~\cite[Theorem~5]{Maddux2006}). Let $\mathfrak U$ and $\mathfrak X$ be square representations of $\bA$ and $\bC$, respectively. Then $\bA[\bC]$ has a representation $\mathfrak X[\mathfrak U]$ on the domain $X\times U$, where $\id^{\mathfrak X[\mathfrak U]}$ is the equality relation on $X\times U$, and, for $a\in A_0\setminus\{\id\}$ and $b\in C_0\setminus\{\id\}$,
\begin{align*}
    a^{\mathfrak X[\mathfrak U]}&:=\{((x,u),(x,v))\in(X\times U)^2\mid (u,v)\in a^{\mathfrak U}\},\\
    b^{\mathfrak X[\mathfrak U]}&:=\{((x,u),(y,v))\in(X\times U)^2\mid (x,y)\in b^{\mathfrak X}\}.
\end{align*}
Intuitively, every element of $\mathfrak X$ is replaced by a copy of $\mathfrak U$. If $\mathfrak U$ and $\mathfrak X$ are fully universal, respectively normal, then so is $\mathfrak X[\mathfrak U]$~\cite[Lemma~4.5]{Bodirsky2025RA}.

\begin{lemma}\label{ra:lem:untwisted_equivalence_isomorphic_to_cycle_product}
Let $\bD$ be a finite integral symmetric relation algebra and let $e \in D$ be an equivalence relation such that $e \circ b = b$ for all $b \in D_0$ with $b \leq \overline{e}$. Then there exist symmetric integral relation algebras $\bA$ and $\bC$ such that $\bD \cong \bA[\bC]$. Moreover, if $\bD$ has a normal representation, then $\bA$ and $\bC$ have a normal representation.
\end{lemma}
\begin{proof}
Let $\bA$ be the relativisation of $\bD$ to the elements $\{x \in D \mid x \leq e\}$, i.e., $1_\bA := e$, the Boolean complement is given by $x \mapsto e \cap \overline{x}$ and the remaining operations are inherited from $\bD$. Note that $\bA$ is well-defined: Since $e$ is an equivalence relation, we have $\id \leq e$, $\breve{e} = e$ and $e \circ e = e$; hence, for $x, y \leq e$, we obtain $x \circ y \leq e \circ e = e$, and $\breve{x} \leq \breve{e} = e$.

Let $X := \{b \in D_0 \mid b \leq \overline{e}\}$ and let $\bC$ be the Boolean subalgebra generated by $\{e\} \cup X$, with composition and converse inherited from $\bD$, and with identity element $e$. To show that $\bC$ is a well-defined relation algebra, it remains to verify closure under converse and composition and that $e$ acts as an identity. By assumption, $e \circ b = b$ for all $b \in X$. Let $a \leq e$ be an atom, then it follows from integrality that $0 \neq a \circ b \leq e \circ b = b$, hence $a \circ b = b$. For $b, b' \in X$, the cycle law yields $a \leq b \circ b' \iff b' \leq a \circ b = b \iff b = b'$. Hence,
\begin{align*}
    (b \circ b') \cap e =
    \begin{cases}
        e & \text{if } b=b',\\
        0 & \text{otherwise},
    \end{cases}
\end{align*}
so $\bC$ is closed under composition. It is also closed under converse, and $e$ acts as an identity by assumption. Thus, $\bC$ is a well-defined symmetric relation algebra.

For the product $\bA[\bC]$, we identify the identity atom $e$ of $\bC$ with $\id$. To show that $\bD \cong \bA[\bC]$, observe that, for atoms $a \leq e$ and $b,b' \leq \overline{e}$, we have
\begin{align*}
    (b,b',a)\in\Cy^{\fD_0} \iff a\leq b\circ b' \iff b=b'.
\end{align*}
Moreover, no triple with two atoms below $e$ and one atom below $\overline{e}$ is allowed, since $e \circ e = e$. By symmetry, this accounts for all mixed triples.

Now assume that $\bD$ has a normal representation $\fB$; it remains to show that also $\bA$ and $\bC$ have a normal representation. Fix an arbitrary equivalence class $E$ of $e^\fB$ and let $\mathfrak E$ be the substructure induced in $\fB$ by $E$, restricted to the binary relation symbols $r\leq e$. Consider another equivalence class $E'$ of $e^\fB$ and let $x\in E$, $y\in E'$. Since $\bD$ is integral and $\fB$ is homogeneous, there is an automorphism $\alpha\in\Aut(\fB)$ such that $\alpha(x)=y$. For an arbitrary $z\in B$, it holds that
\begin{align*}
    z\in E \iff e^\fB(x,z) \iff e^\fB(\alpha(x),\alpha(z)) \iff e^\fB(y,\alpha(z)) \iff \alpha(z)\in E';
\end{align*}
hence $\alpha(E)=E'$, i.e., any two equivalence classes of $e^\fB$ are isomorphic.

Every atom $a\leq e$ is realised in some equivalence class of $e^\fB$ and thus also in $E$, and composition is preserved, since witnesses for compositions of relations below $e$ remain in the same equivalence class. Thus, $\mathfrak E$ is a square representation of $\bA$. Moreover, every partial automorphism of $\mathfrak E$ with nonempty finite domain is also a partial automorphism of $\fB$, since $r^\fB=(r\cap e)^\fB$ on $E$; hence, it can be extended to an automorphism of $\fB$. The restriction of this extension to $E$ is an automorphism of $\mathfrak E$, so $\mathfrak E$ is homogeneous.

Moreover, every consistent atomic $\bA$-network $(V,f)$ is also a consistent atomic $\bD$-network with $f(x,y)\leq e$ for all $x,y\in V$. Therefore, it has to be realised in some equivalence class of $e^\fB$, and therefore also realised in $E$ since all equivalence classes are isomorphic. So $\mathfrak E$ is also fully universal and therefore a normal representation of $\bA$.

Finally, it is straightforward to verify that $\fB/e^\fB$, with the relations induced by $b^\fB$ for all elements $b$ of $\bC$, is a normal representation of $\bC$.
\end{proof}

Let $\bA$ be a symmetric relation algebra with a normal representation and an untwisted matching $c$. Then there is a symmetric relation algebra $\bC$ with a normal representation such that $\bA\cong 1_2[\bC]$, where $1_2$ is the algebra of equality and disequality on two points. To see this, apply Lemma~\ref{ra:lem:untwisted_equivalence_isomorphic_to_cycle_product} to the equivalence relation $e:=c\cup\id$.

\subsection{Hardness criteria for arbitrary representations}\label{ra:sec:hardness}
The following is a generalisation of~\cite[Theorem~29]{BodirskyKnaeRamics}; it turns out that the assumption of primitivity there can be significantly weakened. The case where $a$ is a twisted matching also generalises~\cite[Propositions~5.19 and~5.20]{Bodirsky2025RA}. Note that we do not have to assume that the respective algebra is symmetric or that it has a normal representation.

\begin{prop}[Forbidden monochromatic triple]\label{ra:prop:h1}
Let $\bA$ be a finite representable integral relation algebra. Suppose that a symmetric diversity atom $a$ satisfies $a\not\leq a^2$ and is not an untwisted matching. Then every representation $\fB$ of $\bA$ pp-constructs $(\{0,1\}; \NAE)$ and $\NSP(\bA)$ is $\NP$-hard. If $a$ is a matching, the pp-power can be taken to be one-dimensional. If $\bA$ has a fully universal representation, then $\NSP(\bA)$ is $\NP$-complete.
\end{prop}
\begin{proof}
Let $\fB$ be an arbitrary representation of $\bA$. We first show that there are distinct diversity atoms $u,v$ such that $a\leq u\circ\breve v$. If $a^2\neq\id$, then $\id<a^2$ since $a$ is symmetric and $\bA$ is integral. Let $u:=a$ and let $v\leq a^2$ be a diversity atom. Since $a\not\leq a^2$, we have $v\neq u$. If $a^2=\id$, then $a$ is a twisted matching, so there exists an atom $u\in A_0\setminus\{\id,a\}$ with $a\circ u\neq u$. Since $0\neq a\circ u$ and $\id\not\leq a\circ u$, there exists a diversity atom $v\neq u$ with $v\leq a\circ u$. In both cases, $v\leq a\circ u$, so $a=\breve a\leq u\circ\breve v$ by the cycle law.

For every $(o,d)\in a^\fB$, the formula $\delta(o,d,x):=(\id\cup a)(o,x)\land(\id\cup a)(d,x)$ defines $\{o,d\}$ as in the proof of Proposition~\ref{prop:h1}. In the proof of Lemma~\ref{lem:two-point-nae}, take $s=a$ and $u,v$ as the other two atoms, and replace $z\neq w$ in~\eqref{eq:two-point-T} by $(1\setminus\id)(z,w)$.

Let $(o,d)\in a^\fB$ and $x,y,z\in\{o,d\}$. If $x=y$ and $z\neq x$, we may choose $w=x$, so $(z,w)\in a^\fB$. If $x\neq y$, then $(x,y)\in a^\fB$. Since $a\leq u\circ\breve v$, there exists $w\in B$ such that $u^\fB(x,w)$ and $v^\fB(y,w)$. Moreover, $w$ is distinct from both $x$ and $y$, and hence also from $z\in\{x,y\}$. Thus $(z,w)\in(1\setminus\id)^\fB$ in both cases. The rest of the proof of Lemma~\ref{lem:two-point-nae} applies without changes. If $a^2=\id$, the one-dimensional construction at the end of the proof of Proposition~\ref{prop:h1} applies as well.

We reduce $\CSP(\{0,1\}; \NAE)$ to $\NSP(\bA)$. Let $\varphi$ be an instance with variable set $V$. For the corresponding $\bA$-network $(V',f)$, introduce two fresh variables $o,d$ and impose $a(o,d)$ and $\delta(o,d,x)$ for every $x\in V$. For every clause $C=\NAE(x,y,z)$, introduce a fresh vertex $w_C$ and impose the three constraints involving $w_C$ in the definition of $T(x,y,z)$. If several constraints are imposed on the same pair, take their intersection. Set $f(x,y):=1$ for all remaining pairs $(x,y)$.

Let $s$ be a solution of the resulting network in some representation of $\bA$. For every $x\in V$, we have $s(x)\in\{s(o),s(d)\}$ by the definition of $\delta$. Hence, assigning $0$ to $x$ if $s(x)=s(o)$ and $1$ otherwise gives a satisfying assignment for $\varphi$ by the characterisation of $T$.

Conversely, suppose that $\varphi$ has a satisfying assignment $s\colon V\to\{0,1\}$. Choose $(p_0,p_1)\in a^\fB$ and map $o$ to $p_0$, $d$ to $p_1$ and each $x\in V$ to $p_{s(x)}$. For each clause, the characterisation of $T$ provides a witness for its fresh vertex $w_C$. These witnesses can be chosen independently. All chosen points lie in the same equivalence class of $1^\fB$, so the remaining constraints are satisfied as well. If $\bA$ additionally has a fully universal representation, then $\NSP(\bA)$ is in $\NP$ and thus $\NP$-complete.
\end{proof}

\subsection{Induced atom structures and bounded cliques}\label{ra:sec:cliques}
For finite integral symmetric relation algebras $\bA$ and $\bC$ with fully universal representations, we first give a sufficient condition for $\NSP(\bA)\leq_p\NSP(\bC)$ in terms of their allowed triples.

\begin{definition}
Let $\bA$ and $\bC$ be finite integral symmetric relation algebras with atom structures $\fA_0$ and $\fC_0$. We say that $\fA_0$ is an \emph{induced atom structure of $\fC_0$} if there exists an injective map $\iota\colon A_0\to C_0$ with $\iota(\id)=\id$ such that, for all $a,b,c\in A_0$,
\begin{align*}
    (a,b,c)\in \Cy^{\fA_0}
    \quad\Longleftrightarrow\quad
    (\iota(a),\iota(b),\iota(c))\in \Cy^{\fC_0}.
\end{align*}
A product $\iota(a)\circ\iota(b)$ in $\bC$ may also contain atoms outside $\iota(A_0)$.
\end{definition}

\begin{lemma}\label{ra:lem:induced-atom-core-complexity-transfer}
Let $\bA$, $\bC$ be finite integral symmetric relation algebras with fully universal representations. Suppose that $\fA_0$ is an induced atom structure of $\fC_0$. Then $\NSP(\bA) \leq_p \NSP(\bC)$.
\end{lemma}
\begin{proof}
Assume without loss of generality that $\iota$ is the inclusion map, and let $N = (V, f)$ be an $\bA$-network. Since $A_0\subseteq C_0$, we may also view $N$ as a $\bC$-network. Since $\fA_0$ is an induced atom structure of $\fC_0$, the same triples with elements from $A_0$ are allowed in $\bA$ and in $\bC$. Hence, $N$ has a consistent atomic refinement as an $\bA$-network if and only if it has a consistent atomic refinement as a $\bC$-network. Since both algebras have a fully universal representation, this proves the correctness of the reduction.
\end{proof}

\begin{definition}
Let $\bA$ be a relation algebra and $u \in A$ be symmetric. A \emph{$u$-clique} is an $\bA$-network $N = (V, f)$ such that $f(x, y) = u$ if $x \neq y$ and $f(x, x) = \id$ for all $x, y \in V$.
\end{definition}

\begin{lemma}\label{ra:lem:maximal_clique_ramsey_hardness}
Let $\bA$ be a finite representable relation algebra and let $u \in A\setminus\{\id\}$ be a symmetric diversity element of $\bA$, i.e., $u \leq \overline{\id}$. Suppose that, for some $m \geq 3$, the $u$-clique on $m$ vertices is a satisfiable $\bA$-network, but the $u$-clique on $m+1$ vertices is not satisfiable. Then $\NSP(\bA)$ is $\NP$-hard.
\end{lemma}
\begin{proof}
We reduce $3$-colouring to $\NSP(\bA)$. Let $G = (V; E)$ be a graph; we construct an instance $N := (V', f)$ of $\NSP(\bA)$. Let $p_1, \ldots, p_m$ be new variables and set $V' := V \cup \{p_1, \ldots, p_m\}$. We impose the constraint $f(p_i, p_j) = u$ for $1 \leq i < j \leq m$. For every $x \in V$, let $f(x, p_i) := u \cup \id$ for $i \in \{1,2,3\}$ and $f(x, p_j) := u$ for $j \in \{4, \ldots, m\}$. Finally, if $E(x,y)$ for $x,y\in V$, we set $f(x,y)=u$. Set $f(x,x):=\id$ for all $x\in V'$ and $f(x,y):=1$ for all remaining pairs.

Let $\fB$ be a representation of $\bA$ such that the $u$-clique on $m$ vertices is satisfiable in $\fB$. This means that there are elements $w_1, \ldots, w_m \in B$ such that $(w_i, w_j) \in u^\fB$ for all $i \neq j$. If $G$ is $3$-colourable, then there is a mapping $c\colon V \to \{1, 2, 3\}$ witnessing its $3$-colourability. Now $s\colon x \mapsto w_{c(x)}$ if $x \in V$ and $p_i \mapsto w_i$ for $i \in \{1, \ldots, m\}$ satisfies $N$ in $\fB$ by the construction of $N$.

On the other hand, if $N$ has a solution $s$, then every $x \in V$ must be mapped to one of $s(p_1)$, $s(p_2)$, $s(p_3)$ since otherwise a $u$-clique of at least $m+1$ vertices would be satisfiable, contrary to our assumption. Now $s$ induces a $3$-colouring $c\colon V \to \{1,2,3\}$ of $G$ by $c(x) := i$ if $s(x) = s(p_i)$.
\end{proof}

The following is a generalisation of~\cite[Proposition~5.26]{Bodirsky2025RA} from two symmetric diversity atoms to an arbitrary finite set of diversity atoms whose union is symmetric.
\begin{cor}\label{ra:cor:ramsey_hardness}
Let $\bA$ be a finite representable relation algebra and let $u \in A$ be a symmetric element of $\bA$ that is the union of finitely many diversity atoms $a_1, \ldots, a_k$. Suppose that $(a_i, a_i, a_i)$ is a forbidden triple for all $i \in \{1, \ldots, k\}$ and that the $u$-clique on $3$ vertices is satisfiable. Then $\NSP(\bA)$ is $\NP$-hard.
\end{cor}
\begin{proof}
Since $(a_i, a_i, a_i)$ is a forbidden triple for all $i \in \{1, \ldots, k\}$, Ramsey's theorem implies that there is some $m \in \N$ such that the $u$-clique on $m+1$ vertices is not a satisfiable $\bA$-network; choose the least $m$ with this property. Since $m \geq 3$ by assumption, the claim follows from Lemma~\ref{ra:lem:maximal_clique_ramsey_hardness}.
\end{proof}


\begin{thebibliography}{10}

\bibitem{AtseriasBulatovDawar2009}
Albert Atserias, Andrei~A. Bulatov, and Anuj Dawar.
\newblock Affine systems of equations and counting infinitary logic.
\newblock {\em Theoretical Computer Science}, 410(18):1666--1683, 2009.
\newblock \href {https://doi.org/10.1016/j.tcs.2008.12.049}
  {\path{doi:10.1016/j.tcs.2008.12.049}}.

\bibitem{Barto2016}
Libor Barto.
\newblock The collapse of the bounded width hierarchy.
\newblock {\em Journal of Logic and Computation}, 26(3):923--943, 2016.
\newblock \href {https://doi.org/10.1093/logcom/exu070}
  {\path{doi:10.1093/logcom/exu070}}.

\bibitem{BartoOprsalPinsker2018}
Libor Barto, Jakub Opr{\v{s}}al, and Michael Pinsker.
\newblock The wonderland of reflections.
\newblock {\em Israel Journal of Mathematics}, 223(1):363--398, 2018.
\newblock \href {https://doi.org/10.1007/s11856-017-1621-9}
  {\path{doi:10.1007/s11856-017-1621-9}}.

\bibitem{BookCSP}
Manuel Bodirsky.
\newblock {\em Complexity of Infinite-Domain Constraint Satisfaction},
  volume~52 of {\em Lecture Notes in Logic}.
\newblock Cambridge University Press, Cambridge, United Kingdom; New York, NY,
  2021.
\newblock \href {https://doi.org/10.1017/9781107337534}
  {\path{doi:10.1017/9781107337534}}.

\bibitem{BodirskyBodorMarimon}
Manuel Bodirsky, Bertalan Bodor, and Paolo Marimon.
\newblock Taking model-complete cores.
\newblock arXiv:2512.21278v2, 2026.
\newblock URL: \url{https://arxiv.org/abs/2512.21278v2}.

\bibitem{BBHS26}
Manuel Bodirsky, David Bradley-Williams, Ehud Hrushovski, and Christoph Spiess.
\newblock A non-dichotomy for {CSPs} of stable $\omega$-categorical structures.
\newblock arXiv:2610.19940, 2026.
\newblock URL: \url{https://arxiv.org/abs/2610.19940}.

\bibitem{BodirskyGrohe}
Manuel Bodirsky and Martin Grohe.
\newblock Non-dichotomies in constraint satisfaction complexity.
\newblock In {\em Automata, Languages and Programming ({ICALP} 2008), Part II},
  volume 5126 of {\em Lecture Notes in Computer Science}, pages 184--196, 2008.
\newblock \href {https://doi.org/10.1007/978-3-540-70583-3_16}
  {\path{doi:10.1007/978-3-540-70583-3_16}}.

\bibitem{Bodirsky2025RA}
Manuel Bodirsky, Moritz Jahn, Simon Kn{\"a}uer, Mat{\v e}j Kone{\v c}n{\'y},
  and Paul Winkler.
\newblock Network satisfaction over four-atom relation algebras: Complexity and
  representations.
\newblock arXiv:2507.09324v3, 2026.
\newblock Revised and expanded version. Extended abstract in {ICALP} 2026,
  Article~168, \url{https://doi.org/10.4230/LIPIcs.ICALP.2026.168}.
\newblock URL: \url{https://arxiv.org/abs/2507.09324v3}.

\bibitem{BodirskyKnaeRamics}
Manuel Bodirsky and Simon Kn\"{a}uer.
\newblock Hardness of network satisfaction for relation algebras with normal
  representations.
\newblock In Uli Fahrenberg, Peter Jipsen, and Michael Winter, editors, {\em
  Relational and Algebraic Methods in Computer Science ({RAMiCS} 2020)}, volume
  12062 of {\em Lecture Notes in Computer Science}, pages 31--46. Springer
  International Publishing, 2020.
\newblock \href {https://doi.org/10.1007/978-3-030-43520-2_3}
  {\path{doi:10.1007/978-3-030-43520-2_3}}.

\bibitem{BodirskyKnaeJAIR}
Manuel Bodirsky and Simon Kn{\"{a}}uer.
\newblock The complexity of network satisfaction problems for symmetric
  relation algebras with a flexible atom.
\newblock {\em Journal of Artificial Intelligence Research}, 75:1701--1744,
  2022.
\newblock \href {https://doi.org/10.1613/jair.1.14195}
  {\path{doi:10.1613/jair.1.14195}}.

\bibitem{BodirskyKnaeuerICALP2023}
Manuel Bodirsky and Simon Kn{\"a}uer.
\newblock Network satisfaction problems solved by $k$-consistency.
\newblock In {\em 50th International Colloquium on Automata, Languages, and
  Programming (ICALP 2023)}, volume 261 of {\em Leibniz International
  Proceedings in Informatics}, pages 116:1--116:20, 2023.
\newblock \href {https://doi.org/10.4230/LIPIcs.ICALP.2023.116}
  {\path{doi:10.4230/LIPIcs.ICALP.2023.116}}.

\bibitem{BodirskyKnaeuerDatalog26}
Manuel Bodirsky and Simon Kn{\"a}uer.
\newblock Network satisfaction problems solved by $k$-consistency.
\newblock {\em International Journal of Algebra and Computation},
  36(2):121--152, 2026.
\newblock Numbering follows the full version, arXiv:2304.12871v2.
\newblock URL: \url{https://arxiv.org/abs/2304.12871v2}, \href
  {https://doi.org/10.1142/S0218196726500013}
  {\path{doi:10.1142/S0218196726500013}}.

\bibitem{BPP-projective-homomorphisms}
Manuel Bodirsky, Michael Pinsker, and Andr\'{a}s Pongr\'acz.
\newblock Projective clone homomorphisms.
\newblock {\em Journal of Symbolic Logic}, 86(1):148--161, 2021.
\newblock \href {https://doi.org/10.1017/jsl.2019.23}
  {\path{doi:10.1017/jsl.2019.23}}.

\bibitem{Bulatov2003}
Andrei~A. Bulatov.
\newblock Tractable conservative constraint satisfaction problems.
\newblock In {\em 18th Annual IEEE Symposium on Logic in Computer Science (LICS
  2003)}, pages 321--330. IEEE Computer Society, 2003.
\newblock \href {https://doi.org/10.1109/LICS.2003.1210072}
  {\path{doi:10.1109/LICS.2003.1210072}}.

\bibitem{Bulatov}
Andrei~A. Bulatov.
\newblock A dichotomy theorem for nonuniform {CSPs}.
\newblock In {\em 58th IEEE Annual Symposium on Foundations of Computer Science
  (FOCS 2017)}, pages 319--330, 2017.
\newblock \href {https://doi.org/10.1109/FOCS.2017.37}
  {\path{doi:10.1109/FOCS.2017.37}}.

\bibitem{Cherlin1998}
Gregory~L. Cherlin.
\newblock The classification of countable homogeneous directed graphs and
  countable homogeneous $n$-tournaments.
\newblock {\em Memoirs of the American Mathematical Society}, 131(621), 1998.
\newblock \href {https://doi.org/10.1090/memo/0621}
  {\path{doi:10.1090/memo/0621}}.

\bibitem{HirschCristiani}
Matteo Cristani and Robin Hirsch.
\newblock The complexity of constraint satisfaction problems for small relation
  algebras.
\newblock {\em Artificial Intelligence}, 156(2):177--196, 2004.
\newblock \href {https://doi.org/10.1016/j.artint.2004.02.003}
  {\path{doi:10.1016/j.artint.2004.02.003}}.

\bibitem{FederHellHuangRafiey2012}
Tom{\'a}s Feder, Pavol Hell, Jing Huang, and Arash Rafiey.
\newblock Interval graphs, adjusted interval digraphs, and reflexive list
  homomorphisms.
\newblock {\em Discrete Applied Mathematics}, 160:697--707, 2012.
\newblock \href {https://doi.org/10.1016/j.dam.2011.04.016}
  {\path{doi:10.1016/j.dam.2011.04.016}}.

\bibitem{GareyJohnson}
Michael~R. Garey and David~S. Johnson.
\newblock {\em Computers and Intractability: A Guide to the Theory of
  {NP}-Completeness}.
\newblock W.~H.~Freeman, San Francisco, 1979.

\bibitem{GurjarKorwarMessnerThierauf2017}
Rohit Gurjar, Arpita Korwar, Jochen Messner, and Thomas Thierauf.
\newblock Exact perfect matching in complete graphs.
\newblock {\em ACM Transactions on Computation Theory}, 9(2):8:1--8:20, 2017.
\newblock \href {https://doi.org/10.1145/3041402} {\path{doi:10.1145/3041402}}.

\bibitem{HellRafieySODA}
Pavol Hell and Arash Rafiey.
\newblock The dichotomy of list homomorphisms for digraphs.
\newblock In {\em Proceedings of the Twenty-Second Annual ACM-SIAM Symposium on
  Discrete Algorithms}, pages 1703--1713, 2011.
\newblock \href {https://doi.org/10.1137/1.9781611973082.131}
  {\path{doi:10.1137/1.9781611973082.131}}.

\bibitem{Hirsch}
Robin Hirsch.
\newblock Relation algebras of intervals.
\newblock {\em Artificial Intelligence}, 83(2):267--295, 1996.
\newblock \href {https://doi.org/10.1016/0004-3702(95)00042-9}
  {\path{doi:10.1016/0004-3702(95)00042-9}}.

\bibitem{Hirsch1999}
Robin Hirsch.
\newblock A finite relation algebra with undecidable network satisfaction
  problem.
\newblock {\em Logic Journal of the IGPL}, 7(4):547--554, 1999.
\newblock \href {https://doi.org/10.1093/jigpal/7.4.547}
  {\path{doi:10.1093/jigpal/7.4.547}}.

\bibitem{HirschJacksonKowalski2019}
Robin Hirsch, Marcel Jackson, and Tomasz Kowalski.
\newblock Algebraic foundations for qualitative calculi and networks.
\newblock {\em Theoretical Computer Science}, 768:99--116, 2019.
\newblock \href {https://doi.org/10.1016/j.tcs.2019.02.033}
  {\path{doi:10.1016/j.tcs.2019.02.033}}.

\bibitem{Kazda2018}
Alexandr Kazda.
\newblock {$n$}-permutability and linear {Datalog} implies symmetric {Datalog}.
\newblock {\em Logical Methods in Computer Science}, 14(2):1--24, 2018.
\newblock Article 3.
\newblock \href {https://doi.org/10.23638/LMCS-14(2:3)2018}
  {\path{doi:10.23638/LMCS-14(2:3)2018}}.

\bibitem{Kozik2021}
Marcin Kozik.
\newblock Solving {CSPs} using weak local consistency.
\newblock {\em SIAM Journal on Computing}, 50(4):1263--1286, 2021.
\newblock \href {https://doi.org/10.1137/18M117577X}
  {\path{doi:10.1137/18M117577X}}.

\bibitem{LadkinMaddux1994}
Peter~B. Ladkin and Roger~D. Maddux.
\newblock On binary constraint problems.
\newblock {\em Journal of the ACM}, 41(3):435--469, 1994.
\newblock \href {https://doi.org/10.1145/176584.176585}
  {\path{doi:10.1145/176584.176585}}.

\bibitem{LaroseTesson2009}
Beno{\^i}t Larose and Pascal Tesson.
\newblock Universal algebra and hardness results for constraint satisfaction
  problems.
\newblock {\em Theoretical Computer Science}, 410(18):1629--1647, 2009.
\newblock \href {https://doi.org/10.1016/j.tcs.2008.12.048}
  {\path{doi:10.1016/j.tcs.2008.12.048}}.

\bibitem{Mackworth1977}
Alan~K. Mackworth.
\newblock Consistency in networks of relations.
\newblock {\em Artificial Intelligence}, 8(1):99--118, 1977.
\newblock \href {https://doi.org/10.1016/0004-3702(77)90007-8}
  {\path{doi:10.1016/0004-3702(77)90007-8}}.

\bibitem{Maddux2006}
Roger~D. Maddux.
\newblock Finite symmetric integral relation algebras with no 3-cycles.
\newblock In Renate~A. Schmidt, editor, {\em Relations and Kleene Algebra in
  Computer Science, 9th International Conference on Relational Methods in
  Computer Science and 4th International Workshop on Applications of Kleene
  Algebra, RelMiCS/AKA 2006, Manchester, UK, August 29-September 2, 2006,
  Proceedings}, volume 4136 of {\em Lecture Notes in Computer Science}, pages
  2--29. Springer, 2006.
\newblock \href {https://doi.org/10.1007/11828563_3}
  {\path{doi:10.1007/11828563_3}}.

\bibitem{Maddux2006-dp}
Roger~Duncan Maddux.
\newblock {\em Relation Algebras}, volume 150 of {\em Studies in Logic and the
  Foundations of Mathematics}.
\newblock Elsevier Science, London, England, May 2006.

\bibitem{MohrHenderson1986}
Roger Mohr and Thomas~C. Henderson.
\newblock Arc and path consistency revisited.
\newblock {\em Artificial Intelligence}, 28(2):225--233, 1986.
\newblock \href {https://doi.org/10.1016/0004-3702(86)90083-4}
  {\path{doi:10.1016/0004-3702(86)90083-4}}.

\bibitem{Palfy2007}
P{\'e}ter~P. P{\'a}lfy.
\newblock Some functionally complete minimal clones.
\newblock {\em Acta Scientiarum Mathematicarum (Szeged)}, 73:487--495, 2007.
\newblock URL: \url{https://acta.hu/download.phtml?id=2952}.

\bibitem{PRSSW26}
Michael Pinsker, Jakub Rydval, Moritz Sch{\"o}bi, Christoph Spiess, and Paul
  Winkler.
\newblock Three fundamental questions in modern infinite-domain constraint
  satisfaction.
\newblock arXiv:2502.06621v4, 2026.
\newblock URL: \url{https://arxiv.org/abs/2502.06621v4}.

\bibitem{Reingold2008}
Omer Reingold.
\newblock Undirected connectivity in log-space.
\newblock {\em Journal of the ACM}, 55(4):17:1--17:24, 2008.
\newblock \href {https://doi.org/10.1145/1391289.1391291}
  {\path{doi:10.1145/1391289.1391291}}.

\bibitem{ZhukFVConjecture}
Dmitriy Zhuk.
\newblock A proof of {CSP} dichotomy conjecture.
\newblock In {\em 58th IEEE Annual Symposium on Foundations of Computer Science
  (FOCS 2017)}, pages 331--342, 2017.
\newblock \href {https://doi.org/10.1109/FOCS.2017.38}
  {\path{doi:10.1109/FOCS.2017.38}}.

\bibitem{Zhuk}
Dmitriy Zhuk.
\newblock A proof of the {CSP} dichotomy conjecture.
\newblock {\em Journal of the ACM}, 67(5):30:1--30:78, 2020.
\newblock \href {https://doi.org/10.1145/3402029} {\path{doi:10.1145/3402029}}.

\end{thebibliography}
\end{document}